\documentclass[11pt,reqno]{amsart}
\usepackage[a4paper,hmargin=23mm,vmargin=21.4mm,headheight=14pt,headsep=12pt]{geometry}
\usepackage[T1]{fontenc}
\usepackage{lmodern,amsmath,amssymb,mathtools}
\usepackage{xcolor,caption,tikz,graphicx}
\usepackage[expansion=false]{microtype}
\usetikzlibrary{arrows.meta,calc}
\definecolor{rowcol}{RGB}{0,105,112}
\definecolor{legcol}{RGB}{166,74,32}
\definecolor{ink}{RGB}{29,50,73}
\definecolor{grayline}{RGB}{153,168,176}
\tikzset{every picture/.style={font=\small},axis/.style={ink,thin,-{Stealth[length=4pt]}}}

\definecolor{link}{RGB}{12,73,97}
\usepackage[colorlinks=true,linkcolor=link,citecolor=link,urlcolor=link,bookmarksnumbered=true]{hyperref}
\hypersetup{pdftitle={Recovery of Thoma parameters from cycle values and Schur functors},pdfauthor={Guangzhen Ren}}
\newtheorem{theorem}{Theorem}[section]
\newtheorem{lemma}[theorem]{Lemma}
\newtheorem{proposition}[theorem]{Proposition}
\newtheorem{corollary}[theorem]{Corollary}
\numberwithin{equation}{section}
\newcommand{\R}{\mathbb R}
\newcommand{\Z}{\mathbb Z}
\newcommand{\Q}{\mathbb Q}
\newcommand{\E}{\mathbb E}
\newcommand{\GL}{\mathrm{GL}}
\newcommand{\D}{\mathop{}\!\mathrm{d}}
\newcommand{\eps}{\varepsilon}
\newcommand{\om}{\omega}
\newcommand{\oo}{\omega'}
\newcommand{\oml}{\omega_\lambda}
\newcommand{\diag}{\operatorname{diag}}
\newcommand{\rank}{\operatorname{rank}}
\newcommand{\sgn}{\operatorname{sgn}}
\newcommand{\supp}{\operatorname{supp}}
\newcommand{\Lip}{\operatorname{Lip}}
\allowdisplaybreaks[2]
\begin{document}

\title[Recovery of Thoma parameters]{Recovery of Thoma parameters from\\ cycle values and Schur functors}
\author{Guangzhen Ren}
\thanks{Department of Mathematics, Zhejiang International Studies University, Hangzhou, China.\newline\hspace*{\parindent}Email: \href{mailto:gzren@zisu.edu.cn}{\texttt{gzren@zisu.edu.cn}}}
\date{29 December 2026}

\begin{abstract}
The moments of a Thoma measure are cycle values of an extreme character of the infinite symmetric group. From the first $N$ exact moments we obtain the sharp $W_1$ recovery rate $N^{-2}$, compared with $N^{-1}$ for general laws on $[-1,1]$. With errors bounded by $\delta$, the deterministic minimax error has order
\[
 (N+1)^{-2}+\left(\frac{\log\log(1/\delta)}{\log(1/\delta)}\right)^2
\]
uniformly in $N$ as $\delta\downarrow0$, even for adaptively chosen cycle lengths. Sampling an entropy curve on any fixed nondegenerate subinterval of $[0,1/2]$ gives the same rate. With at most $r$ distinct nonzero positions, exact recovery from the curve requires $2r$ fixed or $r+1$ adaptive samples. Continuous dependence on past answers restores the threshold $2r$.

We derive the curve from Smith counts in Schur weight blocks over a discrete valuation ring. For fixed matrix size and partitions of $n$, an entropy maximum constrained by the valuations of minors approximates the normalized logarithm of each positive count within $O(\sqrt{\log(n+1)/n})$.

For mixtures of at most $k$ unit-variance Gaussians with means in $[-1,1]$, our moment bounds give the minimax $W_1$ rate $k^{-1/2}s^{-1/(4k-2)}$ for the mixing law from $s\ge(Ak)^{2k-1}$ observations, where $A$ is an absolute constant.
\end{abstract}
\maketitle
\section{Introduction}

How accurately can we recover a Thoma measure from $N$ cycle values? Its $j$th moment is the character value on a $(j+1)$-cycle. Each nonzero atom at $x$ has mass an integer multiple of $|x|$. Hence the distinct nonzero locations in decreasing order of modulus satisfy $|x_j|\le 1/j$.

This decay explains the gain from $N^{-1}$ to $N^{-2}$ in Wasserstein distance. We interpolate a smooth approximation of a Lipschitz test function at the locations of largest modulus, using each node twice. Integrating the Hermite remainder gives a one-sided moment bound without a minimum spacing assumption. For $k$-atomic measures, the factorial in the remainder yields the sharp prefactor of order $1/k$ at exponentially small moment errors (Theorem~\ref{th:finite}). To show that the rate $N^{-2}$ is optimal, we allow each cycle length to depend on all preceding answers.

The same inverse problem arises from a finite matrix calculation. Apply a Schur functor to a matrix acting on repeated copies of a free module, fix the input and output weights, and count the Smith factors visible at a given precision. The valuations of minors constrain which weights can contribute. For the lower bound we arrange the minors in nested families and extract a large scalar block over the valuation ring. Theorem~\ref{th:arith} gives the resulting entropy formula.

For suitable blocks, varying the precision alone traces an entropy curve in the limit. A dual transform converts local samples into approximate moments of a weighted measure. Theorem~\ref{th:global} gives the same recovery rate for cycle values and entropy samples, even with noise. Corollaries~\ref{cor:binary}--\ref{cor:double} specify when finite counts suffice.

How many samples of the limiting curve determine a spectrum with at most $r$ distinct nonzero positions? A fixed design requires $2r$. Yet $r$ distinct sample points in $(0,1/2]$ leave only countably many candidates. One more point chosen from the data distinguishes them. Continuous dependence on past answers raises the minimum back to $2r$ (Theorem~\ref{th:sampling}).

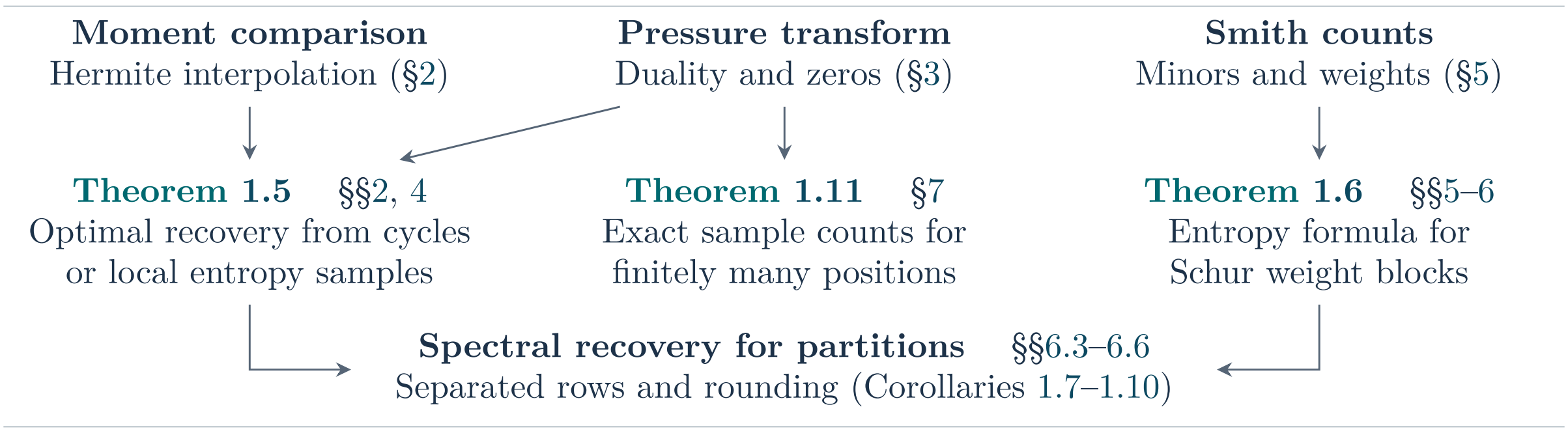
\begin{figure}[!ht]
\centering
\begin{tikzpicture}[x=1cm,y=1cm,
    route/.style={-{Stealth[length=4.4pt,width=4.2pt]},ink!75,line width=.55pt},
    every node/.style={font=\small,align=center,inner sep=1.5pt,text=ink}]
  \draw[grayline!65,line width=.4pt] (0,0)--(15.85,0);
  \node at (2.50,-.51) {\textbf{Moment comparison}\\Hermite interpolation (\S\ref{sec:mom})};
  \node at (7.93,-.51) {\textbf{Pressure transform}\\Duality and zeros (\S\ref{sec:pressure})};
  \node at (13.36,-.51) {\textbf{Smith counts}\\Minors and weights (\S\ref{sec:arith})};
  \draw[route] (2.50,-1.02)--(2.50,-1.56);
  \draw[route] (7.93,-1.02)--(7.93,-1.56);
  \draw[route] (6.26,-1.02)--(4.02,-1.56);
  \draw[route] (13.36,-1.02)--(13.36,-1.56);
  \node at (2.50,-2.31) {\textcolor{rowcol}{\textbf{Theorem~\ref{th:global}}} \quad \S\S\ref{sec:mom}, \ref{sec:infinite}\\Optimal recovery from cycles\\or local entropy samples};
  \node at (7.93,-2.31) {\textcolor{rowcol}{\textbf{Theorem~\ref{th:sampling}}} \quad \S\ref{sec:count}\\Exact sample counts for\\finitely many positions};
  \node at (13.36,-2.31) {\textcolor{rowcol}{\textbf{Theorem~\ref{th:arith}}} \quad \S\S\ref{sec:arith}--\ref{sec:dim}\\Entropy formula for\\Schur weight blocks};
  \draw[route] (2.50,-3.03)--(2.50,-3.69)--(3.53,-3.69);
  \draw[route] (13.36,-3.03)--(13.36,-3.69)--(12.32,-3.69);
  \node at (7.93,-3.69) {\textbf{Spectral recovery for partitions} \quad \S\S\ref{sec:short}--\ref{sec:all}\\Separated rows and rounding (Corollaries~\ref{cor:binary}--\ref{cor:double})};
  \draw[grayline!65,line width=.4pt] (0,-4.27)--(15.85,-4.27);
\end{tikzpicture}%
\caption{Dependence of the main results. }
\label{fig:guide}
\end{figure}

Here $n$ denotes the degree of a Schur functor and $N$ the number of queries. Subscripts on $\asymp$ indicate which parameters may affect the constants. Figure~\ref{fig:guide} outlines the proofs.

\newpage

\subsection{A one-sided moment bound}
Let $\mathcal P_d(\R)$ denote the probability laws with finite absolute moment of order $d$. Write $m_j(\mu)=\int x^j\D\mu(x)$ and set
\[
 \Delta_d(\mu,\nu):=\max_{1\le j\le d}|m_j(\mu)-m_j(\nu)|,\qquad
 W_1(\mu,\nu):=\sup_{\Lip(f)\le1,\,f(0)=0}\left|\int f\D(\mu-\nu)\right|.
\]
For $\supp\mu\subset[-1,1]$ put
\[
 B_n(\mu):=\min_{\substack{q\ {\rm real,\ monic}\\ \deg q=n}}
        \left(\int q^2\D\mu\right)^{1/(2n)}.
\]
Then $0\le B_n\le1$, with $B_n=0$ exactly for laws on at most $n$ points. Write $H_j=(m_{a+b}(\mu))_{a,b=0}^j$. If $H_{n-1}$ is nonsingular, its Schur complement in $H_n$ gives $B_n^{2n}=\det H_n/\det H_{n-1}$.

\begin{theorem}\label{th:res}
For $n\ge1$, $0\le\rho\le1$ and $0\le\eta\le e^{-2n}$,
\begin{equation}\label{eq:res}
 \sup_{\substack{\supp\mu\subset[-1,1],\, B_n(\mu)\le\rho\\
 \nu\in\mathcal P_{2n}(\R),\,\Delta_{2n}(\mu,\nu)\le\eta}}
 W_1(\mu,\nu)\asymp\frac{\rho+\eta^{1/(2n)}}{n}.
\end{equation}
\end{theorem}
The constants are absolute. Only the first law has a support constraint. Sharpness concerns the supremum over both laws. For example, if $\mu$ is a given point mass, the first two moments alone imply $W_1\le\sqrt{3\eta}$.

Let $\mathcal A_k$ consist of laws supported on at most $k$ points of $[-1,1]$. Let $D_m(\eta)$ be the supremum of $W_1$ subject to $\Delta_m\le\eta$ under the following support conditions.
\[
 \begin{array}{lll}
 m=2k-1 & \mu\in\mathcal A_k, &\nu\in\mathcal A_k,\\
 m=2k   & \mu\in\mathcal A_k, &\nu\in\mathcal P_{2k}(\R).
 \end{array}
\]
\begin{theorem}\label{th:finite}
For $k\ge1$ in both cases, $D_m(0)=0$ and
\begin{equation}\label{eq:finiteatoms}
 D_m(\eta)\asymp\frac{\eta^{1/m}}{\min\{m,\log(e/\eta)\}}
 \qquad(0<\eta\le1)
\end{equation}
with absolute constants.
\end{theorem}
Wu and Yang \cite[Propositions 1 and 2]{WY} proved upper bounds of order $k\eta^{1/m}$ with the optimal exponent for fixed $k$. They observed in \cite[following Proposition 6.3.2]{WYS} that the linear factor in $k$ might be suboptimal. For $\eta\le e^{-m}$, \eqref{eq:finiteatoms} gives the sharp prefactor of order $1/k$. For $\eta>e^{-m}$ the order is $1/\log(e/\eta)$. Corollary~\ref{cor:gauss} uses the factor $1/k$ to obtain the sharp dependence on the number of components in Gaussian location mixtures.

\subsection{Decaying support locations}\label{intro:dec}
Fix $\alpha>0$. Let $\mathcal U_\alpha$ consist of laws on $[-1,1]$ whose nonzero support can be listed without repetition in order of nonincreasing modulus as $x_1,x_2,\ldots$ (a finite list is allowed), with $|x_j|\le j^{-\alpha}$. Mass at zero is allowed. A smaller class is
\[
 \mathcal L_\alpha=\left\{\sum_{i=1}^M u_i\delta_{u_i^\alpha}:
 M<\infty,\quad u_i>0\ \text{distinct},\quad \sum_i u_i=1\right\}.
\]
Indeed the $j$th largest weight is at most $1/j$.

For a class $\mathcal C$ we allow $N$ queries of ordinary moments $m_j$, $j\ge1$. Each answer has absolute error at most $\delta$, chosen adversarially. Let $R_N^{\rm pre}(\mathcal C,\delta)$ be the infimum of the worst $W_1$ error over estimators in $\mathcal C$ using the first $N$ orders. For $R_N^{\rm ad}$ a deterministic procedure may choose each order from the previous history and stop at any time up to $N$ queries. There is no bound on the orders and no measurability requirement. Write
\[
 b(\delta)=\frac{\log\log(1/\delta)}{\log(1/\delta)}
 \quad(0<\delta<e^{-e}),\qquad b(0)=0 .
\]
\begin{theorem}\label{th:dec}
For every $\mathcal L_\alpha\subseteq\mathcal C\subseteq\mathcal U_\alpha$, every $N\ge1$ and sufficiently small $\delta\ge0$,
\begin{equation}\label{eq:dec}
 R_N^{\rm ad}(\mathcal C,\delta)\asymp_\alpha
 R_N^{\rm pre}(\mathcal C,\delta)\asymp_\alpha
 (N+1)^{-1-\alpha}+b(\delta)^{1+\alpha}.
\end{equation}
\end{theorem}
The upper bound allows arbitrary masses. In the lower bound each mass determines its own location. This distinction will allow us to apply the theorem to characters.

\subsection{The spectrum and its two observations}

Write $\Omega$ for the Thoma simplex of pairs $\om=(a,b)$ of nonincreasing nonnegative sequences with $\sum_i(a_i+b_i)\le1$. Give it the topology of coordinatewise convergence. Set
\[
 \gamma=1-\sum_i(a_i+b_i),\qquad
 \mu_\om=\gamma\delta_0+\sum_{a_i>0}a_i\delta_{a_i}
                   +\sum_{b_i>0}b_i\delta_{-b_i}.
\]
Repeated nonzero positions $x$ are counted with multiplicity $m_x$. Thus
$\mu_\om\{x\}=m_x|x|$. A row and a column of the same size give different positions. Write $\Omega_r$ for the subset with at most $r$ distinct nonzero positions. For a $k$-cycle, $k\ge2$, Thoma's formula reads
\begin{equation}\label{eq:cycle}
 \chi_\om((1\,\ldots\,k))=\int x^{k-1}\D\mu_\om(x).
\end{equation}

Extending \eqref{eq:cycle} multiplicatively to disjoint cycles gives all extreme normalized characters of the group of finite permutations \cite{BO,KOO,Thoma,VK}. Okounkov \cite[Theorems~1 and~2]{Oko} derives discreteness and the integrality of the nonzero multiplicities from a spectral model. For the measure formulation and the relation to cycle values, see Gohm and K\"ostler \cite[Definition~7.1, Theorem~7.2 and \S8]{GK}. Borodin and Olshanski \cite[\S3.4]{BOdiff} use the moments of $\mu_\om$ as coordinates on $\Omega$. M\'eliot and Nikeghbali \cite[Lemma~3]{MN} identify the topology on $\Omega$ with weak convergence of these measures. We estimate the $W_1$ diameter of the sets defined by noisy data. The mass $\gamma$ at zero is called dust. It need not vary continuously, since $n$ rows of size $1/n$ approach pure dust. Since $\sum_{x\in\supp\mu_\om}|x|\le1$, we have
\[
 \mathcal L_1\subseteq\{\mu_\om:\om\in\Omega\}\subseteq\mathcal U_1.
\]
To define the second observation, regard each row, column and the dust as a separate mass. Split a total amount $t$ among them so as to maximize a sum of entropies. For $0\le v\le1$ write
\[
 \phi_0(v)=-v\log v,\qquad
 \phi_\sigma(v)=\phi_0(v)+\sigma(1+\sigma v)\log(1+\sigma v)
 \quad(\sigma=\pm1),
\]
with $0\log0=0$. Form the list $(u_i,\sigma_i)$ of all positive rows with sign $+1$, all positive columns with sign $-1$, and one term $(\gamma,0)$. Set
\begin{align}
 G_\sigma(u,y)&:=\phi_\sigma(y)+\phi_\sigma(u-y)-\phi_\sigma(u),\notag\\
 F_\om(t)&:=\max_{\substack{0\le y_i\le u_i\\ \sum_i y_i=t}}
                   \sum_i G_{\sigma_i}(u_i,y_i),\qquad 0\le t\le1. \label{eq:curve}
\end{align}
Write $H(t):=-t\log t-(1-t)\log(1-t)$. Pure dust gives $F=H$ and a single column of mass one gives $F=2H$.

\begin{lemma}\label{lem:mod}
For $0\le d\le 1/2$,
\[
 \sup_{\om\in\Omega}\ \sup_{\substack{s,t\in[0,1]\\ |s-t|\le d}}
      |F_\om(t)-F_\om(s)|=2H(d).
\]
\end{lemma}
\begin{proof}
Put $B(y)=uH(y/u)$ for $0<u\le1$. For $0<y<u$,
\[
 0<-\partial_y^2G_\sigma(u,y)
 =\frac1{y(1+\sigma y)}+\frac1{(u-y)(1+\sigma(u-y))}
 \le -2B''(y).
\]
For $\sigma=-1$ the excess over $-B''$ is $1/(1-y)+1/(1-u+y)\le1/(u-y)+1/y$. The other signs are immediate. Both $G_\sigma$ and $2B-G_\sigma$ are concave with zero endpoints, so $0\le G_\sigma\le2B$. The series for the objective and the constraint converge uniformly since $\sum_i u_i=1$ and $H\le\log 2$. Compactness in the product topology gives attainment in \eqref{eq:curve}. Jensen's inequality gives $F_\om(t)\le2H(t)$.
Mixing allocations gives concavity of $F=F_\om$. Complementing them gives symmetry, and $F(0)=0$. For $s\le t$, concavity gives $F(s)+F(t-s)\ge F(t)$. Applying this also to $1-t,1-s$ yields $|F(t)-F(s)|\le F(t-s)$. Now $H$ increases on $[0,1/2]$, and the single column attains equality at $0,d$.
\end{proof}

\subsection{Optimal recovery on the full boundary}
Fix an interval $I\subset[0,1/2]$ of positive length. Use the deterministic observation model of Section~\ref{intro:dec} with queries $F_\om(t)$, $t\in I$, and estimates $\mu_{\widehat\om}$ for $\widehat\om\in\Omega$. Write $\mathcal R_N^{\rm ad}(I,\delta)$ and $\mathcal R_N^{\rm fix}(I,\delta)$ for the adaptive and predetermined risks. Write $\mathcal R_N^{\rm cyc}$ for the risk using cycles of lengths $2,\ldots,N+1$ and $\mathcal R_N^{\rm cyc,ad}$ for adaptive choices of arbitrary cycle lengths at least two. Put $\Psi(\delta)=b(\delta)^2$. All logarithms are natural and interval norms are pointwise suprema.
\begin{theorem}\label{th:global}
For $N\ge1$ and all sufficiently small $\delta\ge0$,
\begin{align}
 \mathcal R_N^{\rm ad}(I,\delta)
 \asymp_I\mathcal R_N^{\rm fix}(I,\delta)
 &\asymp_I (N+1)^{-2}+\Psi(\delta),\label{eq:global}\\
 \mathcal R_N^{\rm cyc,ad}(\delta)\asymp\mathcal R_N^{\rm cyc}(\delta)&\asymp (N+1)^{-2}+\Psi(\delta).\label{eq:mommain}
\end{align}
A single sequence of predetermined points, depending only on $I$, attains the upper bound in \eqref{eq:global} simultaneously for all $N$ and $\delta$. The lower bounds already hold for finitely many distinct rows, no columns and zero dust, with the number of rows allowed to vary.
\end{theorem}

The two terms in the lower bound have different origins. With exact data one can move many rows while preserving every answer. With noise one can hide two spectra even from the entire curve.

\subsection{The arithmetic observation}\label{sec:introarith}
Let $R$ be a discrete valuation ring with uniformizer $\pi$ and normalized valuation $v$, with $v(0)=\infty$. Fix $d\ge2$, $n\ge1$, $\lambda\vdash n$, and
\[
 V=S_\lambda(R^d\otimes R^n),\qquad
 M=\pi_\beta S_\lambda(B\otimes I_n)|_{V_\alpha},\qquad B\in\operatorname{Mat}_d(R).
\]
We use the integral Schur functor in which a row gives a symmetric power \cite{ABW}. The source and target weights $\alpha,\beta$ are arbitrary weak compositions of $n$ into $d$ parts for the diagonal torus in the first factor. The symbol $\pi_\beta$ denotes weight projection. Rectangular matrices are included by padding with zeros and using zero weights on the added coordinates. Define
\[
 \mathsf N(k)=\#\{\text{Smith factors of } M\text{ of valuation }\le k\},\qquad
 D_\lambda=s_\lambda(1^n)=\rank V_{(n,0,\ldots,0)} .
\]
Here $k$ is a nonnegative integer and only nonzero factors are counted. Equivalently $\mathsf N(k)$ is the minimum number of generators of the image modulo $\pi^{k+1}$.

For a real budget $k\ge0$, assign a real $x_{IJ}\ge0$ to each nonzero minor $B_{IJ}=\det B[I,J]$ of positive order. A feasible choice satisfies
\begin{equation}\label{eq:plan}
 \sum x_{IJ}\mathbf1_I=\beta,\qquad
 \sum x_{IJ}\mathbf1_J=\alpha,\qquad
 \sum x_{IJ}v(B_{IJ})\le k.
\end{equation}
Its decreasing vector $u$ has $u_a=\sum_{|I|\ge a}x_{IJ}$, so $\sum_a u_a=n$. Write $\mathcal U(k)$ for all such vectors. The associated entropy on the probability simplex is
\begin{equation}\label{eq:multi}
 F^{(d)}_\om(t)=\max_{\substack{y_{ia}\ge0,\ \sum_a y_{ia}=u_i^*\\ \sum_i y_{ia}=t_a}}
 \sum_i\left(\sum_{a=1}^d\phi_{\sigma_i}(y_{ia})-\phi_{\sigma_i}(u_i^*)\right),
\end{equation}
where $(u_i^*,\sigma_i)$ is the mass list of $\om$ from \eqref{eq:curve}. Thus $F^{(2)}_\om(1-t,t)=F_\om(t)$. Attainment follows by compactness since each summand is bounded in absolute value by $C_d u_i^*$ by expansion at zero. Following \cite[\S\S3.1, 3.3]{BOdiff}, write $\oml$ for the normalized modified Frobenius coordinates
\[
 a_i=(\lambda_i-i+\tfrac12)_+/n,\qquad b_i=(\lambda'_i-i+\tfrac12)_+/n .
\]

\begin{theorem}\label{th:arith}
For each integer precision $k\ge0$, the count $\mathsf N(k)$ is positive exactly when \eqref{eq:plan} is feasible. Whenever it is positive,
\begin{equation}\label{eq:rate}
 \left|\frac1n\log\frac{\mathsf N(k)}{D_\lambda}-
 \max_{u\in\mathcal U(k)}F^{(d)}_{\oml}(u/n)\right|
 \le C_d\sqrt{\frac{\log(n+1)}n}.
\end{equation}
The constant depends only on $d$. Up to polynomial factors in $n$, the count equals the largest weight dimension attainable by integral choices in \eqref{eq:plan}. Theorem~\ref{pr:smith} extends this comparison to a class of polynomial representations.
\end{theorem}

The number of minor variables in the outer optimization depends only on $d$. For $B=I_d$ feasibility requires $\alpha=\beta$ and the block is then the identity. For a matrix of rank one only single entries occur, so the only possible $u$ is $(n,0,\ldots,0)$. In general the valuations of the minors suffice at the scale of \eqref{eq:rate}. They need not determine individual Smith factors.

\subsection{When the arithmetic data recover the spectrum}\label{sec:read}
Use deterministic worst-case $W_1$ risks as in Theorem~\ref{th:global}, with estimates indexed by partitions of $n$. For varying blocks a reading at feasible precision $k$ is $n^{-1}\log(\mathsf N(k)/D_\lambda)$. For the fixed blocks in \eqref{eq:finite} and \eqref{eq:repeat} we use $\mathsf N(s)$ as the denominator instead. In both models the normalized log ratio is a single reading with absolute error at most $\delta$. Neither count is reported separately. A block supported on one input and one output letter has count $D_\lambda$ at sufficient precision whenever the corresponding entry is nonzero. Feasibility is known from the probe parameters. Call a reading binary if the submatrix on the supports of $\beta,\alpha$ has rank at most two. Put
\[
 j_* = \max\{\text{number of order-two minors in an integral feasible choice}\}.
\]
For a binary reading the attainable partition with most balanced parts is $(n-j_*,j_*)$. In Section~\ref{sec:binary} we prove
\begin{equation}\label{eq:bin}
 \log\mathsf N(k)=\log w_{j_*}+O_d(\log(n+1)),\qquad
 w_j=\rank V_{(n-j,j,0,\ldots,0)} .
\end{equation}

\begin{corollary}\label{cor:binary}
Fix a known matrix $B$ of rank at least two over the fraction field. Allow arbitrary binary readings by varying the weights and precision. With target $\mu_{\oml}$, $\lambda\vdash n$, the fixed and deterministic adaptive risks for $N\ge1$ are both of order
\begin{equation}\label{eq:window}
 (N+1)^{-2}+\Psi(\delta),\qquad
 C_d'\frac{\log(n+1)}{n}\le\delta\le\delta_0
\end{equation}
for sufficiently large $n$. Constants depend only on $d$. The lower bound permits a different matrix at each query for fixed $d$, provided the block is binary. For a nonzero rank-one matrix the risk stays bounded below by a positive constant throughout this window, for any number of readings.
\end{corollary}

\begin{corollary}\label{cor:all}
For the rank assumption $\rank B\ge2$, normalization and window \eqref{eq:window}, allow arbitrary weight blocks, including those supported on submatrices of rank higher than two. Then
\[
 R_N^{\rm fix}\asymp_d(N+1)^{-2}+\Psi(\delta),\qquad
 4^{-N}+\Psi(\delta)\ \lesssim_d R_N^{\rm ad}
 \ \lesssim_d (N+1)^{-2}+\Psi(\delta).
\]
In particular the noise term is sharp even for adaptive readings. The sharp dependence on $N$ for unrestricted adaptive blocks of rank greater than two remains open.
\end{corollary}

For a single $2\times2$ block write $\alpha=(n-h,h)$, $\beta=(n-l,l)$, $m=\min(h,l,n-h,n-l)$ and $B=\left(\begin{smallmatrix}a&b\\ c&f\end{smallmatrix}\right)$. Suppose $m>0$ and some reading is feasible. Put
\begin{align}
 T&=a^{(n-h-l)_+}b^{(h-l)_+}c^{(l-h)_+}f^{(h+l-n)_+},\qquad
 \tau=\min\{v(af),v(bc)\},\notag\\
 s&=v(T)+m\tau,\qquad e=v(\det B)-\tau .\label{eq:clock}
\end{align}
Then $s$ is the first visible precision. If $0<e<\infty$, one can keep both weights fixed and use
\begin{equation}\label{eq:finite}
 F_{\lambda,B}(t)=\frac1n\log\frac{\mathsf N(s+e\lfloor nt\rfloor)}{\mathsf N(s)}
 \qquad (0\le t\le1/2).
\end{equation}

\begin{corollary}\label{cor:window}
Uniformly over these blocks with $0<e<\infty$,
\begin{equation}\label{eq:clip}
 \sup_{0\le t\le1/2}|F_{\lambda,B}(t)-F_{\oml}(\min(t,m/n))|
 \le C\sqrt{\log(n+1)/n}.
\end{equation}
For every fixed interval $I\subset[0,1/2]$ of positive length with $\lfloor nt\rfloor\le m$ throughout $I$, the risks from \eqref{eq:finite} on $I$ have the order in \eqref{eq:window}, with constants allowed to depend on $I$. We do not know whether the lower endpoint of the noise range is necessary.
\end{corollary}

\begin{figure}[ht]
\centering\small
\begin{tikzpicture}[x=1cm,y=1cm]
\begin{scope}[shift={(0,0.15)},x=.60cm,y=.60cm]
 \foreach \j/\len in {0/4,1/2,2/1}{
  \foreach \i in {1,...,\len}{
   \ifnum\i>\numexpr\j+1\relax
     \fill[rowcol!24] (\i-1,-\j) rectangle (\i,-\j-1);
   \else
     \fill[legcol!25] (\i-1,-\j) rectangle (\i,-\j-1);
   \fi
   \ifnum\i=\numexpr\j+1\relax
    \fill[rowcol!24] (\i-1,-\j)--(\i,-\j)--(\i,-\j-1)--cycle;
    \draw[ink,thin] (\i-1,-\j)--(\i,-\j-1);
   \fi
   \draw[ink,line width=.45pt] (\i-1,-\j) rectangle (\i,-\j-1);
  }
 }
 \node[ink] at (2,.65) {$\lambda=(4,2,1)$};
\end{scope}
\draw[ink,-{Stealth[length=4pt]}] (2.9,-.7)--(4.5,-.7) node[midway,above,font=\footnotesize] {divide by $7$};
\begin{scope}[shift={(8.1,-1.55)},x=.507cm,y=.235cm]
 \draw[axis] (-6.4,0)--(8.3,0) node[right] {$14x$};
 \draw[grayline,densely dotted] (0,0)--(0,7.7);
 \node[below,ink] at (0,0) {$0$};
 \foreach \x/\y/\cc in {-5/5/legcol,-1/1/legcol,1/1/rowcol,7/7/rowcol}{
  \draw[\cc,line width=1.3pt] (\x,0)--(\x,\y);
  \fill[\cc] (\x,\y) circle[radius=2pt];
  \node[below,ink] at (\x,0) {$\x$};
  \node[above,\cc,font=\footnotesize,inner sep=2pt] at (\x,\y) {$\y/14$};
 }
 \node[anchor=west,ink,font=\small] at (-3.7,8.2) {Mass at each position};
\end{scope}
\end{tikzpicture}%
\caption{Splitting diagonal cells equally between arms and legs gives the positive and negative positions. The transposition value is $(7^2+1^2-5^2-1^2)/14^2=6/49$. }
\label{fig:spec}
\end{figure}
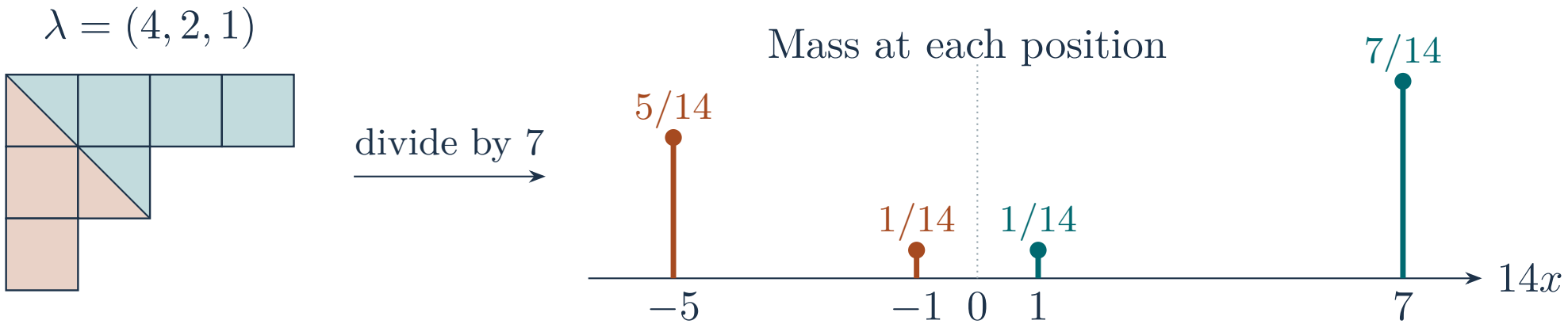

The balanced example takes $R=\Z_p$ (the $p$-adic integers), $h=l=\lfloor n/2\rfloor$ and $A_p=\left(\begin{smallmatrix}1&1\\1&1+p\end{smallmatrix}\right)$. For $n\ge2$ we have $s=0$ and $e=1$. The observations converge uniformly to $F_\om$ if $\oml\to\om$ by Lemmas~\ref{lem:mod} and \ref{lem:dual}. Figure~\ref{fig:spec} illustrates the target. To see the effect of cancellation take $n=2$, $\lambda=(2)$, $h=l=1$ and replace $1+p$ by $z$. The block is $zI$ plus the flip on $R^2\otimes R^2$. Its Smith factors are $1,z+1,z+1,z^2-1$ up to order and units. Over $\Z_2$, $z=3,7$ have identical minor valuations but give valuation lists $(0,2,2,3)$ and $(0,3,3,4)$.

The same recovery phenomenon occurs in high rank even when the matrix and both weights are fixed. For $d=2r$ and $0\le t\le1/2$, write
\[
 u(t)=\tfrac nr(\underbrace{1-t,\ldots,1-t}_{r},
                  \underbrace{t,\ldots,t}_{r}).
\]
Let $\mathcal D_r\om$ replace each row and column of mass $x$ by $r$ copies of mass $x/r$, leaving dust unchanged. Then $\mu_{\mathcal D_r\om}$ is the pushforward of $\mu_\om$ by $x\mapsto x/r$.

\begin{corollary}\label{cor:double}
Suppose there are integer row and column prices $p_i,q_i$ and an integer $e>0$ with $s=p\cdot\beta+q\cdot\alpha\ge0$ such that
\begin{equation}\label{eq:price}
 v(B_{IJ})-p(I)-q(J)\ge e(|I|-r)_+
\end{equation}
for all minors, where $p(I)=\sum_{i\in I}p_i$ and likewise for $q$. Suppose $u(0)$ and $u(T)$ are feasible in \eqref{eq:plan} at budgets $s$ and $s+enT$, respectively, for some $0<T\le1/2$. Then
\begin{equation}\label{eq:repeat}
 \sup_{0\le t\le T}\left|
 \frac1n\log\frac{\mathsf N(s+e\lfloor nt\rfloor)}{\mathsf N(s)}
 -F_{\mathcal D_r\oml}(t)\right|\le C_d\sqrt{\frac{\log(n+1)}n}.
\end{equation}
On any fixed positive-length interval $I\subset[0,T]$ both predetermined and adaptive risks for recovering $\mu_{\oml}$ from these normalized log ratios have the order in \eqref{eq:window}, with constants depending only on $d,I$.
\end{corollary}
The hypotheses are linear feasibility tests once the prices and $e$ are given. For instance take $B$ block diagonal with $r$ copies of $\left(\begin{smallmatrix}1&1\\1&1+\pi^e\end{smallmatrix}\right)$. Give each pair of letters total weight $n/r$ on each side, with every individual coordinate at least $nT/r$. This includes unequal input and output weights. Section~\ref{sec:double} gives a dense full-rank example over $\Z_7$ with unequal weights.

\subsection{A finite number of positions}
Here the advantage of adaptation can be counted exactly. We allow all positive integer multiplicities compatible with the mass constraint. Uniform consistency means that the worst-case $W_1$ error tends to zero with $\delta$ at a fixed number of observations.

\begin{theorem}\label{th:sampling}
For observations of the limiting curve $F_\om$ on $\Omega_r$, $r\ge1$, the minimum number of queries for exact recovery
is $2r$ for fixed designs and $r+1$ for arbitrary adaptive designs. The same minima apply to
uniform $W_1$ consistency as $\delta\downarrow0$. The queries may be confined
to any interval $I\subset[0,1/2]$ of positive length. The adaptive upper
bound uses a single Borel choice independent of $\delta$. If every next query is continuous on the set of histories where the rule continues,
both minima return to $2r$.
\end{theorem}

For $r=2$, two readings at distinct points of $(0,1/2]$ leave at most countably many candidates. A third point chosen from the data distinguishes them, while every fixed triple admits a collision.

\newpage
\subsection{Relation to earlier work}
\emph{Moment comparison.}
For laws on $[-1,1]$ the first $N$ exact moments give worst-case $W_1$ error of order $1/N$ \cite{KV,RW}. This accuracy can require exponentially small moment errors, even with all orders available \cite{Jin}. For the effect of the first discrepant moment see \cite[Lemmas~20 and~22]{Jin}. Rigollet and Weed \cite[Corollary~1]{RW} give the logarithmic upper bound in the larger-noise regime of Theorem~\ref{th:finite} for two laws on $[-1,1]$. Chebyshev moments are more stable \cite{MMRS}, but the degree-$j$ polynomial has leading coefficient $2^{j-1}$ for $j\ge1$. For interpolation without separation see \cite{FL,WY}. We integrate a Hermite remainder against $|\mu-\nu|$. Its factorial denominator gives the uniform $1/k$ prefactor for exponentially small errors.

\emph{Power sums and sampling.}
For row spectra of total mass one, cycle values are power sums on a probability simplex. The fixed-dimensional power-sum map and its image are studied in \cite{ABDR,MSW}. Gates \cite[Theorem~2]{Gates} constructs families with matching consecutive power sums and varying Shannon entropy. Allowing the number of rows to grow and taking the closure gives all row spectra with dust, since any residual mass can be divided into increasingly small equal parts. We bound the $W_1$ diameters of the fibers, even for adaptively chosen orders. Spectral decay also improves estimation from matrix-vector products \cite{BJMMR}. Our queries return scalars.

In the terminology of \cite{KNU}, the measurement family is prescribed. The simplex $\Omega$ is convex in sequence coordinates. Its image $\{\mu_\om:\om\in\Omega\}$ contains $\delta_0$ and $\delta_1$ but not their midpoint, since the mass at $1$ must be an integer. Krieg, Novak and Ullrich \cite{KNUvec} study adaptive measurements that are continuous in the unknown vector for each fixed history. For deterministic noise and entropy bounds in this setting, see \cite{KNPU}. We use Ullrich's adaptive Borsuk--Ulam theorem \cite{Ullrich} in Section~\ref{sec:all}. Theorem~\ref{th:sampling} shows how the minimum number of samples changes when we require continuous dependence on the previous answers. Sontag \cite[Theorem~2]{Sontag} gives a generic $2r+1$ identification result for analytic response maps with $r$ parameters. Our spectra admit countably many integer multiplicity lists, and we determine the exact thresholds for the entropy queries.

\emph{Restricted characters and weight asymptotics.}
The character of the repeated action is a Schur polynomial evaluated at repeated variables. For the plethystic substitution $X\mapsto nX$ see Baker \cite{Baker} and Brenti \cite{Brenti}, and for the Kronecker expansion see Fauser, Jarvis and King \cite[\S4.3]{FJK}. For determinant formulas see \cite{GM}. Tate and Zelditch \cite{TZ} study weight multiplicities in tensor powers of a fixed representation. In Lemma~\ref{lem:rotate}, the representation and its rank vary. We compare every highest weight multiplicity with the corresponding weight dimension up to polynomial factors, uniformly up to the chamber walls.

Gorin and Panova \cite{GP} study normalized Schur evaluations with a fixed number of free variables. In our specialization each of the $d$ variables occurs $n$ times. Its coefficients are sums of Kostka numbers with prescribed group totals. Ross and S\"u\ss{} \cite{RS} discuss these sums in connection with diagonalization of denormalized volume polynomials. Leake and Zhang \cite{LZ} use capacity bounds to approximate individual Kostka numbers. Belinschi, Guionnet and Huang \cite{BGH} give large deviation estimates for Kostka numbers on a quadratic scale, taking suprema over neighborhoods of a limiting weight profile. Guionnet and Huang \cite{GH} obtain variational limits for skew Jack polynomials on a quadratic scale. Here $|\lambda|=n$ and we estimate the normalized logarithm of each grouped coefficient on the scale $n$. For fixed row count and rectangular content, Chapuy \cite[Proposition~5]{Chapuy} gives a related saddle point estimate. Lemma~\ref{lem:short} allows the number of rows to grow and the color totals to approach the boundary.

\emph{Smith factors.}
Stanley \cite{Stanley} computes the Smith form of a specialized Jacobi--Trudi matrix. For the balanced block of $A_p$, each copy in auxiliary multidegree $(1,\ldots,1)$ has entries $(1+p)^{|S\cap T|}$ indexed by subsets of size $\lfloor n/2\rfloor$. This connects it to the intersection matrices studied by Ducey et al.~\cite{Ducey}. Section~\ref{sec:binary} shows that restricting to this multidegree can lose an exponential factor in the rank modulo $p$.

Sheshadri \cite[Corollary~3.7]{Shesh} describes the stabilized restriction spectrum of matrices. Over a discrete valuation ring, the spectral values of a matrix with finite Smith valuations $e_i$ are $\sum_i q^{e_i}$ for $0\le q\le1$, with $0^0=1$. For a fixed pair of diagonal matrices each having a unit entry, these sums determine the asymptotic relative cost \cite[Theorem~2.21]{Shesh}. Our observable $\mathsf N(k)$ counts the terms with $e_i\le k$. Theorem~\ref{th:arith} estimates this count from the minors of $B$. We use integral straightening \cite{DEP,Tange} for the upper bound and extract a scalar block using the nesting of optimal minors \cite{Murota} for the lower bound.

\section{Sharp comparison of ordinary moments}\label{sec:mom}
\subsection{Integrating the interpolation remainder}
For a polynomial $P$, denote the sum of the absolute values of its monomial coefficients by $\|P\|_{\rm c}$. Wu and Yang \cite[third proof of Proposition~6.3.5]{WYS} modify a Lipschitz test function on a finite support before interpolating it. Here we smooth the test function and integrate the interpolation error. This lets us choose the nodes even when neither law has finite support.
\begin{lemma}\label{l:master}
Let $\mu,\nu\in\mathcal P_d(\R)$ for an integer $d\ge1$, and let $Q$ be monic of degree $d$ with all its roots in $[-1,1]$, counted with multiplicity. If $\Delta_d(\mu,\nu)\le\eta\le e^{-d}$, then
\[
 W_1(\mu,\nu)\le\frac C d\left[
 \left(\int |Q|\D|\mu-\nu|\right)^{1/d}+\eta^{1/d}\right].
\]
Here $|\mu-\nu|$ is the total variation measure. Neither law has to be compactly supported.
\end{lemma}
\begin{proof}
For $M>0$ and any real $1$-Lipschitz $f$, choose a smooth $U$ with
\[
 \|U-f\|_\infty\le C/M,\qquad
 \|U^{(j)}\|_\infty\le (A M)^{j-1}\quad(j\ge1).
\]
Indeed take a nonnegative Schwartz probability density $K$ with compact Fourier support, obtained by squaring a nonzero real Schwartz function with compact Fourier support and normalizing. Write $g_M(x)=Mg(Mx)$ for dilations and set $U=f*K_M$. The first bound follows from the first absolute moment of $K$, and $\|U'\|_\infty\le1$. Choose a Schwartz function $\phi$ with $\widehat\phi=1$ on $\supp\widehat K$. Then $U'=U'*\phi_M$ by associativity applied to $f'\in L^\infty$. Since $U^{(j+1)}=U^{(j)}*\phi_M'$ for $j\ge1$, this gives the assertion with $A=\max(1,\|\phi'\|_1)$.

List the roots as $z_1,\ldots,z_d$, grouping repetitions together. Let $P$ interpolate $U$ there in the Hermite sense, with degree at most $d-1$. For $x$ off the nodes the Newton formula at one additional point gives $U(x)-P(x)=Q(x)[z_1,\ldots,z_d,x]U$. The formula extends to the nodes by continuity. The divided difference bound, including repeated arguments \cite[Proposition~32 and eq.~(44)]{deBoor}, gives
\[
 |U(x)-P(x)|\le\frac{(AM)^{d-1}}{d!}|Q(x)|,\qquad
 \sum_{j=1}^{d-1}|[x^j]P|\le\frac{1}{AM}\sum_{j=1}^{d-1}\frac{(2AM)^j}{j!}.
\]
Indeed each divided difference of positive order $j$ is bounded by $(AM)^{j-1}/j!$, including confluent nodes, and $\prod_{i\le j}(x-z_i)$ has coefficient norm at most $2^j$. These bounds do not involve any minimum spacing.

Put $u=(\int |Q|\D|\mu-\nu|)^{1/d}$, $r=u+\eta^{1/d}$ and $AM=c d/r$ for $c=1/(4e)$. If $r=0$, use any positive $r$ and pass to zero. By $d!\ge(d/e)^d$, the integrated remainder is at most $(AM)^{d-1}u^d/d!\le (AM)^{-1}(ec)^d$. Constants cancel between the laws. Since $\eta^{1/d}\le r$, the contribution of $P$, multiplied by $AM$, is at most
\[
 \sum_{j=1}^{d-1}\eta^{1-j/d}\frac{(2cd)^j}{j!}
 \le e^{-d}\exp(2ecd)\le1.
\]
Adding the two smoothing errors proves the claim.
\end{proof}

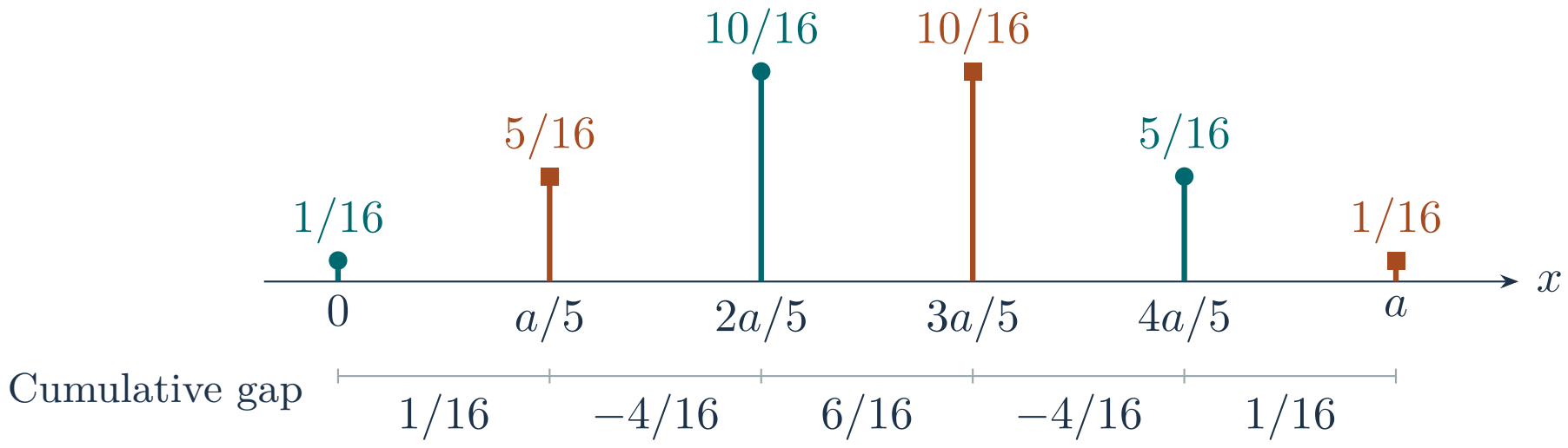
\begin{figure}[ht]
\centering
\begin{tikzpicture}[x=1.61cm,y=.16cm]
 \draw[axis] (-.35,0)--(5.58,0) node[right] {$x$};
 \foreach \i/\v/\col in {0/1/rowcol,1/5/legcol,2/10/rowcol,3/10/legcol,4/5/rowcol,5/1/legcol}{
  \draw[\col,very thick] (\i,0)--(\i,\v);
  \node[above,\col,inner sep=3.5pt] at (\i,\v) {$\v/16$};
  \node[below,ink,inner sep=3pt] at (\i,0) {\ifcase\i $0$\or $a/5$\or $2a/5$\or $3a/5$\or $4a/5$\or $a$\fi};
 }
 \foreach \i/\v in {0/1,2/10,4/5}{\fill[rowcol] (\i,\v) circle[radius=2pt];}
 \foreach \i/\v in {1/5,3/10,5/1}{\node[fill=legcol,inner sep=1.9pt] at (\i,\v) {};}
 \foreach \i/\v in {0/1,1/-4,2/6,3/-4,4/1}{
  \draw[grayline,thin] (\i,-4.15)--(\i,-4.85);
  \draw[grayline,thin] (\i,-4.5)--(\i+1,-4.5);
  \node[below,ink] at (\i+.5,-4.5) {$\v/16$};
 }
 \draw[grayline,thin] (5,-4.15)--(5,-4.85);
 \node[anchor=east,ink,font=\footnotesize] at (-.08,-5.25) {Cumulative gap};
\end{tikzpicture}%
\caption{For $D=5$ the two laws in \eqref{eq:difference} agree through degree four. The cumulative gaps give $W_1=(a/5)(1+4+6+4+1)/16=a/5$. }
\label{fig:diff}
\end{figure}

\begin{proof}[Proof of Theorem~\ref{th:res}]
A minimizer $q$ for $B_n$ can be chosen with all roots in $[-1,1]$. Projecting each complex root to its nearest point in this interval can only decrease the absolute value of the polynomial there. The space of projected root lists is compact. Put $Q=q^2$. Since $\|Q\|_{\rm c}\le4^n$,
\[
 \int q^2\D|\mu-\nu|\le\int q^2\D(\mu+\nu)
       \le 2B_n(\mu)^{2n}+4^n\eta .
\]
Lemma~\ref{l:master} with $d=2n$ proves the upper bound.

For the lower bounds let $D\ge1$, $0<a\le1$ and take the positive and negative parts of
\begin{equation}\label{eq:difference}
 \sigma_{D,a}=2^{1-D}\sum_{j=0}^D(-1)^j\binom Dj\delta_{aj/D}.
\end{equation}
They are probability laws, agree on all powers below $D$ by finite differences, and differ by at most $2a^D$ on every higher power. Their supports are separated by $a/D$. On successive gaps the absolute differences of the distribution functions are $2^{1-D}\binom{D-1}j$, $0\le j<D$. They sum to one. The one-dimensional formula for $W_1$ \cite{Vallender} therefore gives $W_1=a/D$ (Figure~\ref{fig:diff}).

Use $D=2n+1$ and $a=\rho$ for the first term, testing $B_n$ with $q(x)=x^n$. For the second take $D=2n$, $a=\eta^{1/(2n)}/2$ and let $\mu$ be the odd-index law. It has $n$ atoms and $B_n=0$. Omit a construction when its scale is zero. The larger lower bound controls the sum.
\end{proof}

\emph{Estimating the residual from data.}
For a law $\mu$ on $[-1,1]$ with moments observed to accuracy $\delta$ through degree $2n$, write $\widehat m_j$ for the observations and put $\widehat m_0=1$. The minimum of $\sum_{j=0}^{2n}([x^j]q^2)\widehat m_j$ over monic $q$ with $n$ roots in $[-1,1]$ differs from $B_n^{2n}$ by at most $4^n\delta$. This remains true for inconsistent observations since the objective changes uniformly by at most that amount.

\subsection{The finite-atom modulus}
\begin{proof}[Proof of Theorem~\ref{th:finite}]
Suppose first that $\eta\le e^{-m}$. For even $m$, apply Theorem~\ref{th:res} with $n=k$ and $\rho=0$. For odd $m$ the union of the supports has at most $m+1$ points. Choose a monic $Q$ of degree $m$ vanishing at all but at most one point of the union, padding with zero roots if needed. Consequently
\[
 \int |Q|\D|\mu-\nu|=\left|\int Q\D(\mu-\nu)\right|\le2^m\eta .
\]
Lemma~\ref{l:master} proves the upper bound, including exact matching.

Put $L=\log(1/\eta)$ for $\eta>0$. It remains to consider $L<m$, when $\eta^{1/m}>e^{-1}$. For $L\ge2$, Theorem~\ref{th:res} with $n=\lfloor L/2\rfloor$ and $\rho=1$ gives $C/L$. For $L<2$ the diameter bound suffices in the two-sided case. In the one-sided case use $\int|x|\D\nu\le(\int x^2\D\nu)^{1/2}\le\sqrt{1+\eta}$.

For the lower bound use $\sigma_{D,a}$ from \eqref{eq:difference} with
\[
 D=\min\{m,\max(1,\lceil L\rceil)\},\qquad a=\tfrac12\eta^{1/D}.
\]
The odd-index law has at most $k$ atoms and so does the other law when $m=2k-1$. All discrepancies up to order $m$ are at most $\eta$. For $D=m$ the separation is $\eta^{1/m}/(2m)$ and $1+L\ge m$. For $D<m$ one has $a\ge1/(2e)$ and $D\asymp1+L$. This proves both bounds.
\end{proof}

\subsection{Support decay and adaptive queries}\label{sec:decay}
If $\mu\in\mathcal U_\alpha$, take $q$ with roots at its $n$ largest nonzero locations in modulus, padding with zeros as necessary. On each remaining support point $x$ the product of the distances to these roots is at most $\prod_{j=1}^n(2j^{-\alpha})$. Thus
\begin{equation}\label{eq:loc}
 B_n(\mu)\le 2/(n!)^{\alpha/n}\le 2(e/n)^\alpha .
\end{equation}
Both lower bounds use the same box. Set $M=2(N+1)$ and
\begin{equation}\label{eq:box}
 v_i=\frac1M+\frac{i-(M+1)/2}{2M^2},\qquad
 a_M=\frac1{8M^2},\qquad
 K_M=\prod_{i=1}^M[v_i-a_M,v_i+a_M].
\end{equation}
The intervals are disjoint, contained in $[1/(2M),2/M]$, and $\sum_i v_i=1$.

\begin{lemma}\label{lem:box}
Let $E$ be a compact level set in $K_M$ containing $v$, defined by the trace equation $\sum_i u_i=1$ and $q\le N$ further equations. Suppose these equations admit local $C^1$ extensions at points of $E$, with every $q+1$ columns of their joint Jacobian independent. Then some $u\in E$ has at least $M/2$ coordinates at endpoints. For $\mu_u^\alpha=\sum_i u_i\delta_{u_i^\alpha}$,
\[
 W_1(\mu_u^\alpha,\mu_v^\alpha)\ge c_\alpha M^{-1-\alpha}.
\]
For $\alpha=1$ the distance is at least $a_M/4$.
\end{lemma}
\begin{proof}
Choose a point of $E$ with as many coordinates at endpoints as possible and fix these coordinates. If more than $q+1$ coordinates remain, maximize one of them on the resulting compact set. All the remaining coordinates are interior. The implicit function theorem then lets us increase the chosen coordinate by adjusting $q+1$ others, a contradiction.

Let $J$ index the endpoint coordinates. Then $|J|\ge M-q-1\ge M/2$ and $\sum_{i\in J}u_i\ge1/4$. The centers are $4a_M$ apart, so $|u_i-v_j|\ge a_M$ for $i\in J$ and every $j$. Testing by distance to $\supp\mu_v^\alpha$, normalized to vanish at zero, gives
\[
 W_1(\mu_u^\alpha,\mu_v^\alpha)
 \ge \sum_{i\in J}u_i\min_j|u_i^\alpha-v_j^\alpha|
 \ge \frac{a_M}{4}\min_{1/(2M)\le x\le2/M}\alpha x^{\alpha-1}.
\]
The minimum is of order $M^{1-\alpha}$ and equals one for $\alpha=1$.
\end{proof}

\begin{proof}[Proof of Theorem~\ref{th:dec}]
For positive noise set $\Lambda=\log(1/\delta)$ and take
\[
 n=\left\lfloor\min\left\{\frac N2,\frac{\Lambda-\log 2}{2(1+\alpha)\log\Lambda}\right\}\right\rfloor .
\]
For sufficiently large $\Lambda$ and $N\ge2$, $2\delta\le e^{-2n}$ and $(2\delta)^{1/(2n)}\le n^{-\alpha}$. For zero noise use $n=\lfloor N/2\rfloor$. Any two members of $\mathcal C$ fitting the same data have $\Delta_{2n}\le 2\delta$. By \eqref{eq:loc} and Theorem~\ref{th:res} their distance is $O_\alpha(n^{-1-\alpha})$. Choose any feasible member on each admissible history. For $N\ge2$ and $\delta>0$, $n$ is comparable, up to constants depending only on $\alpha$, to $\min(N,\Lambda/\log\Lambda)$. The diameter bound handles $N=1$.

For the converse, run a deterministic rule at $\mu_v^\alpha$ with exact answers. Keep the $q\le N$ distinct orders $j$ on this history and impose, in addition to the trace, the equations
\[
 \sum_i u_i^{1+\alpha j}=\sum_i v_i^{1+\alpha j}.
\]
The Jacobian rows are constant multiples of distinct powers $1,u_i^{\alpha j}$. Any nonzero combination of $q+1$ such powers has at most $q$ distinct positive zeros, by division by the least power and induction using Rolle's theorem. Lemma~\ref{lem:box} applies. Since the answers agree at the frozen orders, induction along the history gives the same next query and stopping decision, even for discontinuous rules. Half the separation bounds the risk from below.

For any integer $s\ge1$, applying Lemma~\ref{lem:box} to the first $s$ orders with $N=s$ gives two laws in $\mathcal L_\alpha$, each on $2(s+1)$ points, with
\begin{equation}\label{eq:smallpair}
 m_j(\mu)=m_j(\nu)\ (1\le j\le s),\quad
 \supp(\mu+\nu)\subset[0,C_\alpha s^{-\alpha}],\quad
 W_1(\mu,\nu)\ge c_\alpha s^{-1-\alpha}.
\end{equation}
For the noise bound take $s=\lceil(2/\alpha)\Lambda/\log\Lambda\rceil$. Every higher moment difference is at most $2(C_\alpha s^{-\alpha})^{s+1}=o(\delta)$, since $\alpha s\log s=(2+o(1))\Lambda$. Midpoint answers are now admissible at every order. The larger of the two lower bounds controls their sum.
\end{proof}

\subsection{Restrictions of extreme characters}
Equation~\eqref{eq:mommain} follows by applying Theorem~\ref{th:dec} at $\alpha=1$. The same small spectra also control the information in all permutations of a given size.
\begin{corollary}\label{cor:characters}
For $m\ge2$ and sufficiently small $\delta\ge0$,
\[
 \sup_{\|\chi_\om-\chi_{\oo}\|_{\infty,S_m}\le\delta}
 W_1(\mu_\om,\mu_{\oo})\asymp m^{-2}+\Psi(\delta).
\]
On $S_\infty$ the corresponding modulus has order $\Psi(\delta)$ for $\delta\downarrow0$.
\end{corollary}
\begin{proof}
If the character values differ by at most $\delta$, their midpoints are admissible reports for both spectra. Apply \eqref{eq:mommain} to cycles of lengths $2,\ldots,m$ and use the triangle inequality. For exact matching use the pair in \eqref{eq:smallpair} with $\alpha=1$, $s=m-1$. Multiplicativity gives equality on $S_m$. For positive noise put $\Lambda=\log(1/\delta)$ and use $s=\lceil2\Lambda/\log\Lambda\rceil$. Each nontrivial cycle value has magnitude at most $1/2$ for large $s$, and each difference is at most $\delta$. Telescoping over $l\ge1$ nontrivial cycles gives a difference at most $l2^{1-l}\delta\le\delta$ on the entire group. Let $m$ tend to infinity for the last upper bound.
\end{proof}
At zero noise this is the largest spectral diameter among extreme coherent systems with the same level-$m$ distribution. Indeed the coefficients of the normalized irreducible characters in the restriction give precisely this distribution \cite{BO}. The datum here is the entire distribution at that level.

\subsection{Gaussian location mixtures}\label{sec:gauss}
Let $X_1,\ldots,X_s$ be independent observations from $\nu*\mathcal N(0,1)$.
The mixing law $\nu$ is supported on at most $k$ points of $[-1,1]$. We impose no separation or minimum weight condition.
Its minimax risk is
\[
 R_{s,k}=\inf_{\widehat\nu}\sup_{\nu\in\mathcal A_k}\E_\nu W_1(\widehat\nu,\nu),
\]
where the infimum is over measurable estimators with values in $\mathcal P_1(\R)$.

\begin{corollary}\label{cor:gauss}
There is an absolute constant $A>1$ such that, uniformly for integers $s,k\ge1$,
\[
 R_{s,k}\asymp
 \begin{cases}
 k^{-1/2}s^{-1/(4k-2)},&s\ge(Ak)^{2k-1},\\[2pt]
 \log(eL)/L,&s<(Ak)^{2k-1},
 \end{cases}
 \qquad L=1+\log s .
\]
\end{corollary}
The first rate matches the lower bound of Wu and Yang \cite[Proposition~7]{WY} in both $s$ and $k$.
The second recovers their rate for mixtures of higher order \cite[Theorem~5 and Proposition~8]{WY}.

\begin{proof}
Let $J$ be the least positive integer with $s<(AJ)^{2J-1}$, where $A$ is a sufficiently
large absolute constant. Then $L\asymp J\log(eJ)$ and $J^{-1}\asymp\log(eL)/L$.

As in \cite{WY}, estimate the moments by Hermite polynomials. Write
\[
 e^{tx-t^2/2}=\sum_{j\ge0}\mathrm{He}_j(x)\frac{t^j}{j!},
 \qquad
 \widehat m_j=\frac1s\sum_{i=1}^s\mathrm{He}_j(X_i).
\]
For $Z\sim\mathcal N(0,1)$ and $|u|\le1$, translation and orthogonality give
\[
 \E\,\mathrm{He}_j(u+Z)=u^j,\qquad
 \E\,\mathrm{He}_j(u+Z)^2=\sum_{\ell=0}^j\binom j\ell^2\ell!\,u^{2(j-\ell)}
 \le 2^j j! .
\]
Minimize $\max_{1\le j\le m}|m_j(\mu)-\widehat m_j|$ over $\mu\in\mathcal A_k$ to within $s^{-1/2}$.
A measurable choice $\widehat\nu$ is obtained by taking the first such member of a fixed countable
dense subset. Since $\E_\nu\widehat m_j=m_j(\nu)$ and $\nu$ is feasible, $D=\Delta_m(\widehat\nu,\nu)$ satisfies
\[
 \E_\nu D\le 2\E_\nu\max_{1\le j\le m}|\widehat m_j-m_j(\nu)|+s^{-1/2}
 \le\frac{2(\sum_{j=1}^m2^j j!)^{1/2}+1}{\sqrt s}
 \le b_m:=\frac{(C\sqrt m)^m}{\sqrt s}.
\]
For $k<J$ take $m=2k-1$. Since $s\ge(Ak)^m$, choosing $A\ge 2e^4 C^2$ gives $b_m\le e^{-2m}$.
On $D\le e^{-m}$ apply Theorem~\ref{th:finite}, and otherwise use $W_1\le2$.
Jensen's and Markov's inequalities yield
\[
 \E_\nu W_1(\widehat\nu,\nu)
 \le C'\frac{b_m^{1/m}}m+2e^m b_m
 \lesssim\frac{b_m^{1/m}}m\asymp k^{-1/2}s^{-1/(4k-2)},
\]
since $m e^m b_m^{1-1/m}\le m e^{2-m}$.

For $k\ge J\ge3$ take $m=2(J-2)$.
By minimality of $J$, $s\ge(A(J-1))^{2J-3}$, so again $b_m\le e^{-2m}$.
On $D\le e^{-m}$ apply Theorem~\ref{th:res} with $n=m/2$ and $\rho=1$, since $B_{m/2}(\nu)\le1$.
This gives risk $O(1/m)+2e^m b_m=O(1/J)$. For $k\ge J$ and $J\le2$ use the diameter bound.

For the lower bound take $j=\min(k,J)$, $m=2j-1$ and
$a=c\min\{1,\sqrt m\,s^{-1/(2m)}\}$ with $c>0$ small.
Translate both parts of $\sigma_{m,a}$ in \eqref{eq:difference} by $-a/2$.
The resulting laws $\nu_+,\nu_-\in\mathcal A_j$ agree through degree $m-1$
and have distance $a/m$. Let $\xi=\nu_+-\nu_-$ and $p=\varphi*\nu_+$, $q=\varphi*\nu_-$ for the standard normal density $\varphi$.
Since $(\nu_++\nu_-)/2$ is centered, Jensen's inequality gives
$(p+q)/2\ge e^{-a^2/8}\varphi$. Completing the square and using $\supp\xi\subset[-a/2,a/2]$ gives
\[
 \int_{\R}\frac{(p-q)^2}{\varphi}
 =\iint e^{uv}\D\xi(u)\D\xi(v)
 =\sum_{\ell\ge m}\frac{\big(\int u^\ell\D\xi(u)\big)^2}{\ell!}
 \le 4e^{a^2/4}\frac{(a^2/4)^m}{m!}.
\]
Put $H^2(p,q)=\int(\sqrt p-\sqrt q)^2$. Use $(\sqrt p+\sqrt q)^2\ge p+q$ and $m!\ge(m/e)^m$.
Since the affinity $\int\sqrt{pq}$ multiplies under products, the total variation distance satisfies
\[
 \|p^{\otimes s}-q^{\otimes s}\|_{\rm TV}^2
 \le H^2(p^{\otimes s},q^{\otimes s})\le s H^2(p,q)
 \le Cs\left(\frac{ea^2}{4m}\right)^m\le\tfrac14
\]
for $c$ small enough. The common part of the two product laws thus has mass at least $1/2$.
Integrating the triangle inequality against it gives $R_{s,k}\ge a/(4m)$.
If $k<J$, then $a=c\sqrt m\,s^{-1/(2m)}$. If $k\ge J$, then $s<(AJ)^m$ and $a\ge c/\sqrt A$.
This proves both bounds.
\end{proof}

\section{A linear transform of the spectral measure}\label{sec:pressure}
The constraint $\sum y_i=t$ couples the masses in \eqref{eq:curve}. A single dual variable $s$ removes it. For a pair $\om,\oo$ put $\Delta F=F_\om-F_{\oo}$, $\eps_T=\|\Delta F\|_T$ and $\eps_*=\eps_{[0,1/2]}$. Set
\[
 P_\om(s)=\max_{0\le t\le1}\{F_\om(t)+st\},\qquad
 z=\tanh(s/2),\quad w=z^2,\quad X(x)=2x+x^2.
\]
We occasionally write the pressure as a function of $w$ on $s\le0$. In that parametrization $w=1$ corresponds to $s=-\infty$. Differences between two parameters are denoted by $\Delta$, in the order $\om,\oo$.

\begin{lemma}\label{lem:dual}
The pressure has $P'_\om(\R)=(0,1)$ and $0<P''_\om\le1/2$, with a positive lower bound uniform in $\om$ on each compact $s$-interval. For $0<t<1$ let $s_\om(t)$ solve $P'_\om(s)=t$. Then
\[
 F_\om(t)=P_\om(s_\om(t))-ts_\om(t),\qquad F'_\om(t)=-s_\om(t),
 \qquad \eps_*=\sup_{s\le0}|\Delta P(s)|.
\]
Moreover
\begin{equation}\label{eq:L}
 L_\om(w):=z(2P'_\om(s)-1)
 =\int\frac{(2+x)w}{1+\sqrt{1+X(x)w}}\D\mu_\om(x).
\end{equation}
The map $\om\mapsto F_\om$ is continuous in the uniform norm.
\end{lemma}
\begin{proof}
The maximization for the pressure separates over the terms of \eqref{eq:curve}. For mass $u>0$ the maximizer $0<y<u$ of $G_\sigma(u,y)+sy$ solves
\[
 \frac{y/(1+\sigma y)}{(u-y)/(1+\sigma(u-y))}=e^s .
\]
Setting $x=\sigma u$ and $v=2y/u-1$ gives $z=v/(1+x(1-v^2)/2)$ and hence
\[
 v=\frac{(2+x)z}{1+\sqrt{1+X(x)z^2}}.
\]
The derivative of the optimum in $s$ is $y$. Its second derivative is
\[
 y'=\left(\frac1{y(1+\sigma y)}
       +\frac1{(u-y)(1+\sigma(u-y))}\right)^{-1}\le u/2.
\]
The ratio $y'/u$ is continuous and positive in $(x,s)$ for $-1\le x\le1$ and finite $s$, including $x=0$. The bounds $y\le u$ and $y'\le u/2$ justify both termwise differentiations. Summing gives \eqref{eq:L}, and dominated convergence gives the limits $0,1$ of $P'$. At $t=P'(s)$ the separate optimizers have total $t$. Thus $F(t)=\inf_s(P(s)-st)$ in the interior and differentiation gives $F^\prime(t)=-s_\om(t)$. Taking suprema or infima does not increase uniform distance. Applying this to both transforms gives the asserted norm identity by symmetry, since $P(s)=s+P(-s)$ and both curves vanish at the endpoints.

Denote by $p_x(s)$ the optimum per unit mass, with $p_0(s)=\log(1+e^s)$. Then $P_\om(s)=\int p_x(s)\D\mu_\om(x)$. For $s<0$, the identities $\D w/\D s=z(1-w)$ and $p_x^\prime(s)=(1+v)/2$ give
\[
 \partial_w(p_x-p_0)=\frac{v-z}{2z(1-w)}
 =\frac{x}{2(\sqrt{1+X(x)w}+1+xw)} .
\]
Integrating from $s=-\infty$ and taking endpoint limits gives
\begin{equation}\label{eq:px}
 p_x(s)-p_0(s)=-\frac12\int_w^1
       \frac{x\D v}{\sqrt{1+X(x)v}+1+xv}.
\end{equation}
Indeed $G_\sigma(u,y)\le2uH(y/u)$ in the proof of Lemma~\ref{lem:mod} gives $0\le p_x(s)\le2\log(1+e^{s/2})$, uniformly vanishing at $-\infty$. Even at $x=-1$ the absolute integrand is bounded by $(1-v)^{-1/2}$ for $v<1$. Thus the integrals are jointly continuous in $(x,w)$ on the closed rectangle. Coordinatewise convergence implies weak convergence of $\mu_\om$ \cite[Lemma~3 and its proof]{MN}. Indeed, after subtracting the value of a continuous test function at zero, the tails beyond the first $M$ coordinates on either side contribute at most its modulus of continuity at $1/(M+1)$. Compactness of this family of test functions gives uniform convergence of the pressures on the negative half-line.
\end{proof}

There is a useful interpretation of \eqref{eq:L}. For $0<w<1$, differentiation under the integral on compact subintervals gives
\[
 2\sqrt w\,L'_\om(w)=\int\frac{2+x}{\sqrt{w^{-1}-1+(1+x)^2}}\,\D\mu_\om(x).
\]
In the variable $w^{-1}-1$ this is the generalized Stieltjes transform of order $1/2$ of the pushforward of $(2+x)\mu_\om$ by $x\mapsto(1+x)^2$. For the generalized Stieltjes transform and its inversion see \cite{Schwarz,Sokal}. Recovering the original measure from finitely many noisy readings requires control of the change of variable near $-1$, where its derivative vanishes. Section~\ref{sec:invert} gives this control.

\subsection{Two estimates for the pressure}
We first perturb a row or column and then the observation point. Put
\[
 g(x,w)=x(p_x(s)-p_0(s)),\qquad
 J(x,w)=\frac1x\log\frac{1+x+\sqrt{1+X(x)w}}{2(1+x)}.
\]
Thus $P_\om-p_0=\sum_i g(a_i,w)-\sum_i g(-b_i,w)$, with a minus sign for columns. Set $J(0,w)=(w-1)/2$ by continuity. For $-1<x\le1$ we have
\begin{equation}\label{eq:gx}
 g_x=xJ,\quad
 2(1-w)J_w=\frac{(1+x)/\sqrt{1+X(x)w}-1}{x}.
\end{equation}
At $x=0$ the quotient on the right has value $1-w$ by continuity. To check the first identity, put $D=\sqrt{1+X(x)w}$. For $0<w<1$, rationalizing \eqref{eq:px} gives
\[
 2w(1-w)g_w=D-1-xw,\qquad
 2(1-w)\partial_w g_x=(1+x)/D-1=2(1-w)\partial_w(xJ).
\]
Both $g_x$ and $xJ$ vanish at $w=1$. The chain rule $\D w/\D s=z(1-w)$ also gives $2w(1-w)\partial_w\Delta P=\Delta L$. The formula for $J$ gives $|J(x,w)|\le C(1+|\log(1+x)|)$ uniformly in $w$. Near zero, $g$ is analytic in $x$ with a common radius and bound for all $0\le w\le1$, and vanishes to order at least two. These facts follow from \eqref{eq:px} on a small complex disk in $x$.

If $s_j$ range over a compact interval, the derivatives $P'_\om(s_j)$ are jointly continuous in $(\om,s_j)$. The formula for $v$ gives uniform limits at $s=\pm\infty$. Consequently $s_\om(t)$ varies continuously with $(\om,t)$ and stays bounded when $t$ ranges over a compact subinterval of $(0,1)$.

\begin{lemma}\label{lem:analytic}
On any compact subinterval of $(0,1)$ the functions $F_\om$ extend holomorphically to a common complex neighborhood with a uniform bound. All their real derivatives there vary continuously in $\om$ on the original interval. The same assertions hold for the dual minima of convex combinations of two pressures, jointly in the parameters and mixing coefficient.
\end{lemma}
\begin{proof}
On the relevant compact real $s$-interval, $1+X(x)z^2\ge1-z^2\ge c_0>0$. The formula for $v$, with the square root positive on the real axis, gives a uniformly bounded holomorphic extension of $P'$ to a common neighborhood. On the real interval $P''\ge c>0$. For $s_0=s_\om(t_0)$, Cauchy's estimates give a uniform radius $r>0$ such that $|P''(s)-P''(s_0)|\le c/2$ on $|s-s_0|\le r$. For $|s-s_0|=r$ and $|t-t_0|<cr/2$,
\[
 |P'(s)-t-P''(s_0)(s-s_0)|
 \le |t-t_0|+cr/2 < |P''(s_0)(s-s_0)|.
\]
Rouch\'e's theorem gives a unique simple solution of $P'(s)=t$ in the disk. The local inverses agree on overlaps by uniqueness on the real axis. Integrating $F'=-s$ gives the bounded extension of $F$. The integral representation and implicit differentiation give joint continuity of all real derivatives. The same estimates hold for convex combinations of pressures.
\end{proof}

\subsection{A zero count used twice}
We use a Chebyshev system of reciprocal powers. For the general theory of such systems see \cite{KS}. We include the short zero-counting argument for the parameter range used here.
\begin{lemma}\label{lem:zeros}
Let $\alpha>0$ and $b_1,\ldots,b_d$ be distinct real numbers. On an interval where $1+b_i u>0$ for every $i$, any nontrivial linear combination of the functions $(1+b_i u)^{-\alpha}$ has at most $d-1$ distinct zeros.
\end{lemma}
\begin{proof}
Discard terms with zero coefficient. Multiply the combination by $(1+b_1u)^\alpha$ and differentiate. Up to the positive factor $\alpha(1+b_1u)^{\alpha-1}$ the result is
\[
 \sum_{i=2}^d c_i(b_1-b_i)(1+b_iu)^{-\alpha-1}.
\]
Induction from $d=1$ and Rolle's theorem prove the claim.
\end{proof}
We take $u=w$ and $\alpha=1/2$ in the lower bound for Theorem~\ref{th:global}. The proof of Theorem~\ref{th:sampling} interchanges the roles of $w$ and $X(x)$ and takes $\alpha=3/2$.

\section{Recovering the spectrum from local entropy data}\label{sec:infinite}
We prove the entropy assertion \eqref{eq:global} of Theorem~\ref{th:global}. First we show why the change of variable in the moment calculation preserves the required accuracy.

\subsection{Inverting a weighted change of variable}\label{sec:invert}
For $w$ in a fixed compact subinterval $J\subset(0,1)$ set
\[
 Y_w(x)=\frac{X(x)}{1+wX(x)},\quad
 a_w(x)=\frac{2+x}{\sqrt{1+wX(x)}},\quad
 \rho_\om=(Y_w)_*(a_w\mu_\om).
\]
Choose $R\ge1$ depending only on $J$ with $|Y_w(x)|\le R|x|$ on $[-1,1]$.
Put $M_\om=\rho_\om(\R)$ and $\kappa_\om=(y\mapsto y/R)_*(\rho_\om/M_\om)$.
Then $M_\om\asymp_J1$ and $\kappa_\om\in\mathcal U_1$, since the sum of the absolute values of its distinct positions is at most one.

\begin{lemma}\label{lem:pull}
Uniformly for $w\in J$,
\[
 W_1(\mu_\om,\mu_{\oo})
 \le C_J\big(W_1(\kappa_\om,\kappa_{\oo})+|M_\om-M_{\oo}|\big).
\]
\end{lemma}
\begin{proof}
The inverse of $Y_w$ has a square-root singularity at its left endpoint. The weight compensates for it. Indeed
\[
 Y_w'(x)=\frac{2(1+x)}{(1+wX(x))^2},\qquad
 a_w'(x)=\frac{1-w(2+x)}{(1+wX(x))^{3/2}}.
\]
Choose $0<h<1/4$ with $(1+2h)\max J<1$. Then $a_w'\ge c_J>0$ on $E=[-1,-1+2h]$. There are at most two points of the union of the supports in $E$, since each such point carries more than half the available mass in its own spectrum.

For a $1$-Lipschitz test $\varphi$ with $\varphi(0)=0$, choose $A,B$ so that
$\varphi(x)=A+B a_w(x)$ at these points. For two points the derivative bound gives $|B|\le1/c_J$ and $|A|\le C_J$. For one or zero points one can take $B=0$ and $|A|\le1$. On the union of the supports define
\[
 f(Y_w(x))=\frac{\varphi(x)-A}{a_w(x)}.
\]
This is constant on the exceptional points. It is uniformly Lipschitz in $y=Y_w(x)$ for $x\ge-1+h$ because $Y_w'$ is bounded below there. Any pair not covered by either estimate is separated in $y$ by at least $Y_w(-1+2h)-Y_w(-1+h)\ge3h^2$. Thus $\|f\|_\infty+\Lip(f)\le C_J$ on its domain. Extend it linearly across gaps and constantly at the ends. Because both original measures have mass one,
\[
 \int\varphi\D\Delta\mu=\int f\D\Delta\rho
 = M_\om\int f(Ru)\D\Delta\kappa(u)
       +\Delta M\int f(Ru)\D\kappa_{\oo}(u).
\]
Taking the supremum proves the estimate.
\end{proof}

\subsection{Shrinking grids in an arbitrary interval}
\begin{figure}[ht]
\centering\small
\begin{tikzpicture}[x=10.8cm,y=.64cm]
 \foreach \m/\y in {2/2,4/1,8/0}{
   \node[anchor=east,ink] at (-.023,\y) {$m=\m$};
   \draw[grayline,thin] (0,\y)--(1,\y);
   \draw[rowcol,line width=1.15pt] (0,\y)--({2/\m},\y);
   \foreach \i in {0,...,\m}{
     \fill[rowcol] ({2*\i/(\m*\m)},\y) circle[radius=1.85pt];
   }
 }
 \foreach \xx/\val in {0/{t_0},.25/{t_0+a/8},.5/{t_0+a/4},1/{t_0+a/2}}{
  \draw[grayline,densely dotted] (\xx,-.15)--(\xx,-.38);
  \node[below,ink,font=\footnotesize] at (\xx,-.32) {$\val$};
 }
\end{tikzpicture}%
\caption{Doubling $m$ halves the grid width and quarters the spacing. Shared points can be reused.}
\label{fig:grid}
\end{figure}
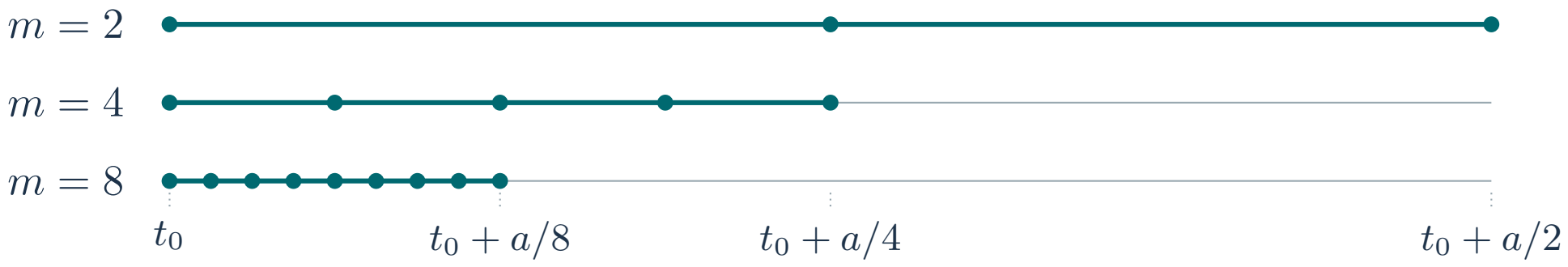

Fix $t_0=\inf I+|I|/4$ and $a=|I|/2$. Thus $[t_0,t_0+a]$ stays inside $I\cap(0,1/2)$ independently of the sample size. For a positive integer $m$ let
\[
 \mathcal G_m=\{t_0+ia/m^2:0\le i\le m\}.
\]
The width $a/m$ in Figure~\ref{fig:grid} makes the interpolation error small enough to use \eqref{eq:res} with $\eta^{1/(2n)}=O(1/n)$.

\begin{proposition}\label{pr:grid}
There are constants $C_I,m_I$ such that, for $m\ge m_I$,
\[
 \eps_{\mathcal G_m}\le m^{-2m}
 \quad\Longrightarrow\quad W_1(\mu_\om,\mu_{\oo})\le C_I m^{-2}.
\]
\end{proposition}
\begin{proof}
\emph{From values to a short interval of pressures.}
Let $I_m=[t_0,t_0+a/m]$. The sum of the absolute values of the Lagrange basis polynomials on $I_m$ is at most $\sum_{i=0}^m m^m/(i!(m-i)!)\le (2e)^m$. Cauchy's estimate in Lemma~\ref{lem:analytic} and the interpolation remainder with $m+1$ nodes give
\[
 \|\Delta F\|_{I_m}\le(2e)^m\eps_{\mathcal G_m}+(C_I/m)^{m+1}
 \le (C'_I/m)^m .
\]
On the middle half of $I_m$ take difference quotients with step $(C'_I/m)^{m/2}$, which is smaller than $a/(4m)$ for large $m$. The uniform second derivative bound gives
$|s_\om(t)-s_{\oo}(t)|\le C_I(C'_I/m)^{m/2}$.
Since $P'_\om(s_\om(t))=P'_{\oo}(s_{\oo}(t))=t$ and $P''\le1/2$, we have the same bound, up to constants, for $\Delta P'(s_\om(t))$. The image of this middle half under $s_\om$ has length at least $a/m$ in a fixed compact subset of $(-\infty,0)$. Its $w$-image therefore contains an interval $[w_0,w_0+h]$ in a fixed compact subset of $(0,1)$, with $h=c_I/m$. In particular
\begin{equation}\label{eq:localL}
 \sup_{0\le v\le1}|\Delta L(w_0+hv)|\le \exp(-m\log m/3)
\end{equation}
for large $m$. The algorithm never needs $w_0$. It serves only to compare the two spectra in this diameter estimate.

\emph{From pressures to moments.}
Use the measures from Section~\ref{sec:invert} with $w=w_0$, taking $J$ to be the fixed compact interval just obtained.
The Taylor coefficients satisfy, for every $k\ge1$,
\begin{equation}\label{eq:taylor}
 [v^k]L_\om(w_0+hv)=h^k\binom{1/2}{k}\int y^{k-1}\D\rho_\om(y).
\end{equation}
For $x\ne0$ this follows by writing the integrand of \eqref{eq:L} as $(\sqrt{1+Xw}-1)/x$. The removable value at zero includes the dust contribution for $k=1$.

The functions $L$ are bounded and holomorphic on a disk of fixed radius about $w_0$, by \eqref{eq:L}. The Taylor polynomial in $v$ of degree $m$ for $\Delta L(w_0+hv)$ thus has remainder at most $(C_I/m)^{m+1}$ on $[0,1]$. By \eqref{eq:localL} its supremum norm there is at most $2\exp(-m\log m/3)$. Its coefficients in the shifted Chebyshev basis are at most twice this norm. For $T_j(\cos\theta)=\cos(j\theta)$, the monomial coefficient norm of $T_j(2v-1)$ is $T_j(3)\le6^j$, since all its roots are positive and its coefficients alternate in sign. Since $|\binom{1/2}{k}|^{-1}=4^k(2k-1)/\binom{2k}k\le(2k+1)(2k-1)$, \eqref{eq:taylor} yields
\[
 \left|\int y^{k-1}\D\Delta\rho\right|
 \le C k^2(C_I m)^k 6^m \exp(-m\log m/3)
 \le \exp(-m\log m/8),\qquad 1\le k\le m/8
\]
for sufficiently large $m$. Indeed, extracting the moments costs at most $\tfrac18 m\log m+O_I(m)$ in the logarithm, leaving $\tfrac13-\tfrac18>\tfrac18$ in the exponent.

\emph{Returning to the spectrum.}
Put $\eta_m=\exp(-m\log m/8)$ and $n=\lfloor m/32\rfloor$. The case $k=1$ gives $|\Delta M|\le\eta_m$. For $1\le j\le2n$ we have $j+1\le\lfloor m/8\rfloor$ and
\[
 M_\om\big(m_j(\kappa_\om)-m_j(\kappa_{\oo})\big)
 =R^{-j}\int y^j\D\Delta\rho-\Delta M\,m_j(\kappa_{\oo}).
\]
Since $R\ge1$ and $M_\om\asymp_I1$, we obtain $\Delta_{2n}(\kappa_\om,\kappa_{\oo})\le C_I\eta_m\le e^{-2n}$ for large $m$, with $(C_I\eta_m)^{1/(2n)}=O_I(m^{-2})$ since $2n\le m/16$. By \eqref{eq:loc}, $B_n(\kappa_\om)\le 2e/n$. Thus Theorem~\ref{th:res} gives $W_1(\kappa_\om,\kappa_{\oo})\le C_I m^{-2}$. Apply Lemma~\ref{lem:pull}.
\end{proof}

For a fixed design choose a minimum-residual fit on the compact simplex. The fitted curve and the true curve differ by at most $2\delta$ at the observed points.
Concatenate the grids for $m=1,2,4,\ldots$, deleting repetitions and retaining the first occurrence. Completing the grid of order $m$ costs at most $4m$ queries in total. For noise $\delta>0$ take the largest dyadic $m$ with
$4m\le N$ and $2m\log m\le\log(1/(2\delta))$. At zero noise use only the first restriction. The residual fit to all $N$ points satisfies the proposition on that grid. Since $m$ is comparable to $\min(N,\Lambda/\log\Lambda)$ with $\Lambda=\log(1/\delta)$ at positive noise, this proves the upper bound of \eqref{eq:global}. A diameter bound handles bounded $m$ or $N<4$.

\subsection{The lower bound for an adaptive design}\label{sec:adlow}
We use only spectra with finitely many distinct positive rows summing to one. On this face a row of length $x$ contributes $g(x,w)$ to the pressure after subtraction of $p_0$. Write $\ell(x,w)=g_x(x,w)$.

\begin{lemma}\label{lem:trace}
Choose distinct $w_1,\ldots,w_q$ in $[0,1)$. At any $q+1$ distinct points of $[0,1]$ the evaluation matrix of $1$ and the $q$ functions $\ell(\cdot,w_i)$ is invertible.
\end{lemma}
\begin{proof}
If the matrix is singular, a nonzero combination $\mathcal D$ of the evaluations annihilates these functions. Then $h(w)=\mathcal D\ell(\cdot,w)$ vanishes at the $q$ points and at $1$. As $\mathcal D1=0$, \eqref{eq:gx} gives
\[
 2(1-w)h'(w)=\mathcal D\big((1+x)(1+X(x)w)^{-1/2}\big).
\]

At $w=1$ the right side vanishes since $\sqrt{1+X(x)}=1+x$. Rolle's theorem supplies $q$ further zeros in $(0,1)$. This contradicts Lemma~\ref{lem:zeros} with $b_i=X(x_i)$, $\alpha=1/2$, since the $q+1$ points $x_i$ are distinct and nonnegative.
\end{proof}

Take the box \eqref{eq:box} and interpret its coordinates on the trace face as distinct positive rows in reverse order. Run the deterministic procedure at $v$ with exact answers and freeze the $q\le N$ distinct positive queries $t_j$. Repetitions and queries at zero impose no additional conditions. Within the box impose
\[
 \sum_i u_i=1,\qquad F_u(t_j)=F_v(t_j)\quad(1\le j\le q).
\]
The level set is compact. To extend the equations off the trace face, use the pressure $p_0+\sum_i g(u_i,w)$, allowing the formal dust coefficient to change sign. Since $P''>0$ on the face, the implicit function theorem gives a smooth local critical point for each $t_j$. Its derivative cancels when we differentiate the critical value. Thus the Jacobian has columns
\[
 \big(1,\ell(u_i,w_1),\ldots,\ell(u_i,w_q)\big)^{\rm T},
 \qquad w_j=\tanh^2\!\big(s_u(t_j)/2\big).
\]
The $w_j$ are distinct since $s_u(t)$ is strictly increasing and nonpositive on this half of the curve. By Lemma~\ref{lem:trace} every $q+1$ columns are independent.

Lemma~\ref{lem:box} gives a second spectrum at distance at least $a_M/4$ with the same answers at the chosen points. Induction on the history forces the same next query or stopping decision, even after repeated queries. The risk is therefore at least $a_M/8=1/[256(N+1)^2]$.

\subsection{Noise on the whole curve}\label{sec:noiselow}
For $\delta>0$ set $\Lambda=\log(1/\delta)$. Use the pair in \eqref{eq:smallpair} with $\alpha=1$ and $s=\lceil2\Lambda/\log\Lambda\rceil$. Its two lists of $M=2(s+1)$ distinct rows have entries at most $C/s$. Equality through spectral moment $s$, together with the trace, gives equality of the row power sums through $s+1$. The Taylor coefficients of $g(x,w)$ in $x$ are bounded by $C_0 r^{-j}$ in degree $j$ for some $r>0$, uniformly on $0\le w\le1$, by \eqref{eq:px}. Thus
\[
 \eps_*=\sup_{0\le w\le1}|\Delta P|
 \le 2MC_0\sum_{j\ge s+2}(C/(rs))^j=o(\delta).
\]
Midpoint answers conceal this pair at every query, whereas its distance is at least $c\Psi(\delta)$. Taking the larger of the two lower bounds proves \eqref{eq:global} and completes Theorem~\ref{th:global}.

An explicit alternative for matching a prefix is to take the roots $y_i^\pm$ of $T_n(y)=\pm1/2$ and rows $(1+y_i^\pm/2)/n$, $n\ge3$. For earlier cosine constructions see \cite{DKS,Jin} and for power sums on Chebyshev fibers see \cite[Corollary 11.2]{PT}. The monic polynomials differ only in their constant terms. Newton's identities give equality through cycle length $n-1$ but a difference $2^{1-2n}n^{1-n}$ at length $n$. This illustrates why a fixed prefix pair alone does not suffice for arbitrary exact queries.

For a pair with $\eps_I\le\delta$, let $N\to\infty$ in the prefix diameter bound above. The same small rows give the reverse bound. At $\eps_I=0$ the measures coincide and each multiplicity is recovered as $\mu_\om\{x\}/|x|$ for $x\ne0$. Compactness of $\Omega$ and Lemma~\ref{lem:dual} then give the topological assertion below.
\begin{samepage}
\begin{corollary}\label{cor:local}
For every interval $I\subset[0,1/2]$ of positive length,
\[
 \sup_{\eps_I\le\delta} W_1(\mu_\om,\mu_{\oo})\asymp_I\Psi(\delta)
 \qquad(\delta\downarrow0).
\]
In particular $\om\mapsto F_\om|_I$ is a homeomorphism onto its image.
\end{corollary}
\end{samepage}

\section{From minors to Smith counts}\label{sec:arith}
Write $\mathcal U_{\Z}(k)$ for the vectors in \eqref{eq:plan} obtained with integral $x_{IJ}$. All weights refer to split diagonal tori. We take coefficients in independent diagonal variables, also in positive characteristic. By the monoid law the weight projections are pairwise orthogonal idempotents. Their images are direct summands and commute with base change.

Straightening bounds the number of independent directions that can survive a precision cutoff. For the lower bound in Theorem~\ref{pr:smith}, a single coefficient of low valuation would give only one visible factor. We construct a large space on which a product of minors acts as a scalar. Its dimension comes from multiplicities in the restriction along $g\mapsto g\otimes I_n$. Grouping the minors into flags lets us realize their product as a highest weight coefficient.

\begin{samepage}
\begin{theorem}\label{pr:smith}
Let $X$ be a nonzero finite free $R$-module with a homogeneous polynomial representation $\rho$ of the matrix monoid of size $dn$, of degree $n$. Assume either the fraction field has characteristic zero or the representation is obtained by base change from such a representation on a finite free $\Z$-module. Use the same weight block as in Section~\ref{sec:introarith}, with $\rho$ in place of $S_\lambda$. Set
\[
 W(k)=\max_{\nu\in\mathcal U_\Z(k)}\rank X_\nu,\qquad \max\varnothing=0 .
\]
Then
\begin{equation}\label{eq:poly}
 (n+1)^{-C_d}W(k)\le\mathsf N(k)\le(n+1)^{C_d}W(k).
\end{equation}
Feasibility over the reals, feasibility over the integers and positivity of the count are equivalent. In particular the smallest Smith valuation is exactly
\begin{equation}\label{eq:minimal}
 \min_{\substack{h_{ij}\in\Z_{\ge0}\\ \sum_j h_{ij}=\beta_i,\ \sum_i h_{ij}=\alpha_j}}
      \sum_{i,j}h_{ij}\,v(B_{ij}),
\end{equation}
where $B_{ij}$ is the entry in position $(i,j)$ and $0\cdot\infty=0$. The minimum valuation of a zero block is $+\infty$. In the Schur case a finite minimum is attained by at least $f^\lambda$ Smith factors, where $f^\lambda$ counts standard tableaux of shape $\lambda$.
\end{theorem}
\end{samepage}

This covers every polynomial highest weight of $\GL_{dn}$ of degree $n$ in the Schur and Weyl models. Over $\Z$ our Schur module is the image of column alternation followed by row multiplication,
\[
 \bigotimes_c\bigwedge^{\lambda'_c}U\longrightarrow
 \bigotimes_b\operatorname{Sym}^{\lambda_b}U,\qquad U=\Z^d\otimes\Z^n .
\]
The semistandard basis theorems of Akin, Buchsbaum and Weyman \cite[Theorems~II.2.16 and II.3.16]{ABW} give freeness and compatibility with base change for the two models. In their notation our Schur module is $L_{\lambda'}(U)$ and the Weyl module of the same highest weight is $K_\lambda(U)$. For nonsingular $B$ one may twist by $\det^a$, $a\in\Z$. Add $na$ to each weight coordinate and $na\,v(\det B)$ to each finite Smith valuation, allowing fractional lattices. Indeed $\det(B\otimes I_n)=\det(B)^n$.

The repeated action and the hypothesis on the representation matter. On $\operatorname{Sym}^2(R^2)$ with just one auxiliary letter, $B=\left(\begin{smallmatrix}1&1\\1&-1\end{smallmatrix}\right)$ gives the zero map on the middle block, despite an available unit product and a unit determinant at every odd prime. Over $\mathbb F_p[[\pi]]$ the Frobenius twist of the standard module of $\GL_{2p}$ has degree $p$ and no weight $(p-1,1)$. With all entries of $B$ equal to one, that diagonal block is zero although the plan of single entries is feasible and $X_{(p,0)}$ is nonzero.

\medskip
\noindent\emph{The first visible factors.}
We first prove \eqref{eq:minimal} and its multiplicity bound directly for Schur functors. Every monomial in a matrix entry has the prescribed row and column totals by torus equivariance. Its valuation is therefore at least the minimum $s_*$ in \eqref{eq:minimal}. If $s_*=\infty$, the block vanishes. Otherwise restrict to auxiliary multidegree $(1,\ldots,1)$, a direct summand preserved by the map. Order the alphabet first by auxiliary index. Each basis tableau is then a standard tableau with a free choice of one color at each auxiliary index. Changing these colors preserves standardness. In the resulting basis this summand is a direct sum of $f^\lambda$ copies of
\[
 \left[\prod_{a=1}^n B_{i_a j_a}\right]_{
 \operatorname{cont}(\boldsymbol i)=\beta,\
 \operatorname{cont}(\boldsymbol j)=\alpha},
\]
where the content of a word records its color counts. Every transportation table in \eqref{eq:minimal} is realized by such a pair of words, by listing each $(i,j)$ exactly $h_{ij}$ times. After division by $\pi^{s_*}$ each copy thus has positive rank modulo $\pi$. This proves the claim. To control the whole count up to polynomial factors we must also account for the other auxiliary multidegrees.

\subsection{The upper bound by straightening}\label{sec:upper}
Use a generic $d\times d$ matrix $Z$. A product of minors has shape $\nu$ when $\nu_a$ counts its columns of height at least $a$, a column meaning one minor with height its order. By integral straightening \cite[\S\S1--3]{DEP}, in the conventions of \cite[Theorem~1.1(i)--(ii)]{Tange}, standard bideterminants form an integral basis. Straightening preserves both contents and produces only shapes dominated by the initial shape. Here $\eta$ dominates $\nu$ if all initial sums for $\eta$ are at least those for $\nu$.

Expand the generic block and truncate its evaluation using standard products $P$ of contents $\beta,\alpha$.
\[
 \pi_\beta\rho(Z\otimes I_n)|_{X_\alpha}=\sum_P P(Z)C_P,\qquad
 M_{\le k}=\sum_{v(P(B))\le k} P(B)C_P\equiv M\pmod{\pi^{k+1}}.
\]
Every retained shape belongs to $\mathcal U_\Z(k)$. Over the characteristic-zero fraction field of the original model (over $\Q$ in the base change case), decompose the restricted representation into irreducibles of highest weights $\eta$. Use the same decomposition for the two weight projections. On each copy all entries of its action are combinations of products of shape $\eta$, since the copy is a summand of $\bigotimes_j\bigwedge^{\eta'_j}$, as seen from the tensor of leading wedges. By uniqueness and straightening, $C_P$ for shape $\nu$ acts separately on these copies and is zero unless $\eta$ dominates $\nu$.

Each such copy contains weight $\nu$ by the dominance criterion for Kostka numbers \cite[Ch.~I, \S7, Example~9(b)]{Mac}. Indeed, starting at $\eta$, transfer a unit from the first coordinate in excess of $\nu$ to the first deficient one. Initial sums still dominate those of $\nu$, and the donor exceeds the recipient since $\nu$ is decreasing. The corresponding lowering operator is injective on the current weight space by the $\mathfrak{sl}_2$ weight strings. Iterate to reach $\nu$.

Thus at most $\rank X_\nu$ copies contribute to $C_P$, each of dimension at most $(n+1)^{C_d}$ by the Weyl dimension formula. These rank bounds persist under specialization by vanishing of minors of the integral coefficient matrices. Counting multiplicities of the finitely many minor types bounds the number of products by $(n+1)^{C_d}$. The reductions of $M$ and $M_{\le k}$ modulo $\pi^{k+1}$ have the same image. By Smith form its minimum number of generators is at most the fraction-field rank of $M_{\le k}$. Thus
\[
 \mathsf N(k)\le\rank M_{\le k}\le\sum_{v(P(B))\le k}\rank C_P\le (n+1)^{C_d}W(k).
\]

\subsection{Multiplicity at a prescribed highest weight}\label{sec:ballot}
In this subsection all representations are polynomial over a field of characteristic zero. Descend the finitely many representation coefficients to a finitely generated field over $\Q$ and embed it in $\mathbb C$. Weight and highest-weight dimensions are unchanged, being nullities of finite linear systems. We first record a dimension estimate for dividing an alphabet.

\begin{lemma}\label{lem:split}
In a homogeneous polynomial representation of $\GL_n(\mathbb C)$ of degree $l\le n$ let $v_a$ be the dimension where a specified set of $R$ letters occurs $a$ times. For fixed $C_0$, if
\[
 \max(0,l-n+R)\le a\le\min(l,R),\qquad |a-Rl/n|\le C_0,
\]
then $v_a\ge(n+1)^{-C(C_0)}\sum_i v_i$.
\end{lemma}
\begin{proof}
Use a $U(n)$-invariant inner product inherited from a sum of tensor powers. Let $D_i$ be the sum of squared Hilbert--Schmidt norms on layer $i$ of the operators $E_{uv}$ moving an outside letter $v$ to an inside letter $u$. Taking the trace on layer $i$ of the sum of $[E_{vu},E_{uv}]=E_{vv}-E_{uu}$ and using $E_{uv}^*=E_{vu}$ gives
\[
 D_i-D_{i-1}=\big(R(l-i)-(n-R)i\big)v_i=(Rl-ni)v_i,\qquad D_{-1}=D_l=0.
\]
Each operator has norm at most $l$ on tensor powers. Thus $D_i\le n^4\min(v_i,v_{i+1})$. Summing separately below and above $a_0=\lfloor Rl/n\rfloor$ gives $\sum v_i\le(1+2n^4)v_{a_0}$. Indeed the two sums are bounded by $D_{a_0-1}$ and $D_{a_0}$ since each noncentral coefficient has absolute value at least one. The index $a_0$ is within the stated interval.

For $i<\min(l,R)$ the joint forward map is injective. Indeed a nontrivial kernel would contain a vector $z\ne0$ of complete weight $\alpha$ by torus invariance. There exist an unused inside letter $u$ and a used outside letter $v$. The identity
\[
 \|E_{uv}z\|^2-\|E_{vu}z\|^2=(\alpha_v-\alpha_u)\|z\|^2
\]
contradicts the kernel condition. Thus $v_i\le n^2 v_{i+1}$. Interchanging the two sets gives the reverse comparison for adjacent indices within the interval. Boundedly many steps prove the lemma.
\end{proof}

For the next lemma, sample a diagonal weight $X=(X_1,\dots,X_q)$ of a nonzero homogeneous polynomial $\GL_q$-module of degree $l$, with probability proportional to its dimension. Its law is exchangeable. Conditioning on the sums in disjoint blocks gives another such law on each block, since its general linear group acts on the conditioned space. This observation also applies after fixing all coordinates outside the block.

\begin{lemma}\label{lem:prefix}
Write $S(a)=\sum_{b\le a}X_b$ and $x_a=l\min(a,q-a)/q$. For $l\le q/2$ and any sufficiently large fixed $A$, with probability at least $(q+1)^{-C_A}$ one has simultaneously
\begin{equation}\label{eq:corr}
 -2A\sqrt{x_a}-C_A\le S(a)-la/q\le -(A/3)\sqrt{x_a}+C_A
 \qquad(0\le a\le q).
\end{equation}
\end{lemma}
\begin{proof}
We give the probability estimates since the law need not be multinomial. First, for $l\le q$,
\begin{equation}\label{eq:bridge}
 \E\sum_b X_b^2\le3l,\qquad
 \Pr\{\max_a|S(a)-la/q|>B\sqrt l\}\le1/2
\end{equation}
for an absolute $B$. For $q>1$ let $T$ denote normalized trace and $E_{ij}$ the infinitesimal action of a matrix unit. Trace invariance gives
$T(E_{ij}E_{ji})=T(E_{ii}^2)-T(E_{ii}E_{jj})$ for $i\ne j$, by commuting $E_{ii}$ past $E_{ij}$. Since $\sum E_{ii}=lI$,
\[
 (q+1)\E\sum_b X_b^2=l^2+T\left(\sum_{ij}E_{ij}E_{ji}\right)\le l^2+ql+l(l-1).
\]
Indeed on tensor powers the operator in parentheses is $qlI$ plus twice the sum of all transpositions of tensor slots. Every irreducible in question occurs there. Exchangeability gives
$\operatorname{Var} S(a)=a(q-a)\operatorname{Var}(X_1)/(q-1)\le 3l$.
Up to $\lfloor q/2\rfloor$, $(S(a)-la/q)/(q-a)$ is a martingale by exchangeability of the remaining terms. The terminal second moment is at most $12l/q^2$. Thus Doob's $L^2$ inequality bounds the probability of a deviation exceeding $B\sqrt{l}$ in this half by $48/B^2$ for $l>0$. Reverse the order for the other half. The case $q=1$ is immediate.

\emph{A split near the middle.}
For $l\le3q/4$ sufficiently large, $r=\lfloor q/2\rfloor$, and fixed $D,\epsilon>0$, we claim
\begin{equation}\label{eq:splitprob}
 \Pr\{|S(r)-rl/q-z|\le\epsilon\sqrt l\}\ge c_{D,\epsilon}>0
 \qquad(|z|\le D\sqrt l).
\end{equation}
With probability at least $3/4$ the sum of squares is at most $12l$, by \eqref{eq:bridge}. Fix such a multiset. Entries above $24$ carry at most half the total mass. Hence at least $l/48$ entries belong to $[1,24]$, and at least $q/4$ are zero since $l\le3q/4$. Pair the entries uniformly at random, leaving one unpaired if $q$ is odd. Any two given entries are paired with probability at least $1/q$. The number $Z$ of pairs joining the two sets satisfies $Z\le l$, so conditionally on the multiset,
\[
 \frac{l}{192}\le \E Z
 \le \frac{l}{384}+l\Pr\{Z\ge l/384\},
 \qquad
 \Pr\{Z\ge l/384\}\ge\frac1{384}.
\]
On this event some type $(0,b)$, $1\le b\le24$, occurs at least $l/(384\cdot24)$ times.

Independently orient the pairs by fair coin tosses to select the first $r$ entries. Conditional on the pairing, their expected sum differs from $rl/q$ by $O(\sqrt l)$, since the omitted entry, if any, is at most $\sqrt{12l}$. Outside the selected type the centered contribution has variance at most $6l$, so its absolute value is $O(\sqrt l)$ with probability at least $1/2$. Fix these orientations. The remaining random contribution is $b$ times a fair binomial with between $cl$ and $l$ trials. The target interval now lies within $O_{D,\epsilon}(\sqrt l)$ of its mean. For large $l$ it contains at least $c_\epsilon\sqrt l$ lattice points since $b\le24$. Stirling's bounds give mass at least $c_{D,\epsilon}'/\sqrt l$ at each, proving \eqref{eq:splitprob}.

\emph{Dyadic cuts.}
Assume $l$ large in terms of $A$. Split at $\lfloor q/2\rfloor$ and then repeatedly halve the two end blocks, retaining the outer $\lfloor m/2\rfloor$ letters of an end block of length $m$. For each outer length $r$ put $y_r=lr/q$. Require its sum to be within $\sqrt{y_r}$ of $y_r-A\sqrt{y_r}$ at the left end and $y_r+A\sqrt{y_r}$ at the right end. At the first cut use half this tolerance on the left. The right requirement follows by complementation since the two means differ by at most one. On each side stop before making a cut with $y_r<L_A$, chosen sufficiently large compared with $(A+1)^2$.

At every subsequent cut the parent degree is $y_m+O((A+1)\sqrt{y_m})$, hence at most $3m/4$ and comparable to $y_m$. The required center differs from the conditional mean by $O_A(\sqrt{y_m})$ and the tolerance is at least a fixed multiple of the square root of the parent degree. Thus \eqref{eq:splitprob} costs a constant factor per cut, also at the first cut. We may condition on exact preceding sums and then average.

Every intervening block between consecutive cuts on one side has mean mass $y_m-y_r$ and actual degree $y_m-y_r+O_A(\sqrt{y_m})$, at most twice its mean mass and at most its length. Condition on all exact cut sums. For each intervening block impose the maximal bound in \eqref{eq:bridge} relative to its chord, at cost at most a factor two per block. Even after fixing the full patterns in preceding blocks, the general linear group of the current block preserves the conditioned space.

On an intervening block of degree $l'$, we have $l'\le 2(y_m-y_r)\le 4y_r$ since $y_m\le3y_r$. Thus the fluctuation from the chord is at most $2B\sqrt{y_r}$, independently of $A$. Linear interpolation between the two square roots is between $1/\sqrt3$ and $1$ times the square root of the interpolated argument. The chord errors and the fluctuations in \eqref{eq:bridge} together are bounded by an absolute constant times that square root. Taking $A$ large proves \eqref{eq:corr} there, absorbing the at most one unit difference at the middle into $C_A$. The two uncut ends have degree $O_A(1)$, so increasing $C_A$ covers these and bounded $l$. There were $O(\log(q+1))$ conditions, proving the claim.
\end{proof}

\begin{lemma}\label{lem:rotate}
Let $X$ be a homogeneous polynomial representation of $\GL_{dn}$ of degree $n$. Restrict it by $g\mapsto g\otimes I_n$ to $\GL_d$. For every partition $\nu$ of $n$ of length at most $d$, the multiplicity of highest weight $\nu$ is at least $(n+1)^{-C_d}\dim X_\nu$.
\end{lemma}
\begin{proof}
Assume $X_\nu\ne0$ and sample the complete diagonal weight $(X_{ia})$ in $X_\nu$ with probability proportional to dimension. Row sums are $\nu_i$. Put $S_i(a)=\sum_{b\le a}X_{ib}$. We seek arrays satisfying
\begin{equation}\label{eq:ballot}
 S_i(a-1)\ge S_{i+1}(a)\qquad(i<d,\ 1\le a\le n).
\end{equation}
We count branching paths to show that the multiplicity is at least the sum of the weight dimensions of these arrays. Restrict first to the product of the $n$ copies of $\GL_d$ acting on the individual auxiliary letters, then couple them successively. Suppose the current partition is $\eta$ and the next factor has shape $\xi$ and chosen weight $x$. By \eqref{eq:ballot}, $\eta_i\ge\eta_{i+1}+x_{i+1}$ for $i<d$. Thus the rows of $(\eta+x)/\eta$ occupy disjoint columns. With $h_j$ the complete symmetric function, Young's rule \cite[Ch.~I, \S\S5--7]{Mac} gives
\[
 s_{(\eta+x)/\eta}=\prod_i h_{x_i},\qquad
 c^{\eta+x}_{\eta,\xi}=[s_\xi]\prod_i h_{x_i}=[y^x]s_\xi(y_1,\ldots,y_d).
\]
The last coefficient is the dimension of weight $x$ in this factor. The intermediate partitions recover the array by successive differences. Thus summing over paths and tensor summands counts these dimensions without overlap. The weight vectors themselves need not be highest vectors.

First we prove \eqref{eq:ballot} with a bounded deficit $K_d$. In row one a cyclic rotation starting after a minimum of the centered partial sums gives $S_1(a)\ge a\nu_1/n$ with probability at least $1/n$. For $i\ge2$, $\nu_i\le n/2$, so impose \eqref{eq:corr} with constants $A_i$ sufficiently large and $A_{i+1}\ge6A_i$. These events cost only a polynomial factor together, by conditioning on complete rows in order. The other row groups still act. Put $A_1=0$, $u=\nu_i a/n$, $v=\nu_{i+1}a/n$ and $x_j=\nu_j\min(a,n-a)/n$. Since $0\le x_i-x_{i+1}\le u-v$ and $A_{i+1}/3\ge2A_i$,
\[
 S_i(a)-S_{i+1}(a)\ge u-v-2A_i\sqrt{u-v}-C_d\ge -A_i^2-C_d .
\]
Evaluating the lower envelope for row $i$ one step earlier costs at most $1+2A_i$. This proves the deficit assertion with a fixed positive integer $K_d$.

To remove the deficit set $b=(d-1)K_d$, $r_i=\min(b,\nu_i)$ and reserve $R=\sum_i r_i$ auxiliary letters. Impose exactly $r_i$ occurrences there in row $i$. Lemma~\ref{lem:split} applies successively, since $\nu_i-r_i\le n-R$ and $R=O_d(1)$. Among the boundedly many complete patterns on the reserved letters, choose one of largest dimension. In any row, moving a unit from a repeated coordinate to an unused one cannot decrease dimension by the root-operator argument of Lemma~\ref{lem:split}. Repeat until every entry is at most one. Independent permutations within the rows now place the occurrences on any prescribed disjoint sets of reserved letters, one per letter overall.

Begin with $(d-i)K_d$ singletons in each row $i$ with $\nu_i\ge b$, in increasing row order. If $R<n$, fix only the reserved letters' complete weights in the ambient module $X$. The resulting $\GL_{d(n-R)}$-module on the middle letters has degree $n-R$. Its weight space for the partition $((\nu_i-b)_+)_i$ is precisely the slice selected in $X_\nu$. Apply the bounded-deficit construction there. Adjacent active rows start with a buffer of $K_d$, and inactive rows have zero middle mass. If $R=n$ there is no middle step.

Append the remaining reserved singletons in increasing row order. Each preceding row is complete before the next is filled. This gives \eqref{eq:ballot} with only polynomial loss.
\end{proof}

\medskip\noindent\emph{A Schur coefficient formulation.}
Write $nZ$ for the union of $n$ copies of an alphabet $Z$, and write $\preceq_s$ for coefficientwise comparison in the Schur basis. Equivalently, Lemma~\ref{lem:rotate} says that for $\nu\vdash n$ of length at most $d$,
\[
 s_\nu[nZ]\ \preceq_s\ \prod_{i=1}^d h_{\nu_i}[nZ]\
 \preceq_s\ (n+1)^{C_d}s_\nu[nZ].
\]
Indeed, for $Y=(y_1,\ldots,y_d)$ and $Z$ with at least $n$ letters, Cauchy's identity gives
\[
 \sum_\lambda s_\lambda(Z)s_\lambda[nY]
 =\prod_{z\in Z,\,y\in Y}(1-zy)^{-n}
 =\sum_\eta s_\eta[nZ]s_\eta(Y).
\]
Extract $s_\nu(Y)$ or $y^\nu$, respectively. For $\lambda\vdash n$ the coefficients of $s_\lambda(Z)$ in the two expressions being compared are the multiplicity of highest weight $\nu$ and the dimension of weight $\nu$ in the restricted Schur module. Each copy contributes a highest line. Lemma~\ref{lem:rotate} gives the reverse bound, and semisimplicity in characteristic zero recovers the general case. The classical formula for the first coefficient is $\sum_{\rho\vdash n} g_{\lambda\rho\nu}s_\rho(1^n)$ with $g$ a Kronecker coefficient \cite[\S4]{FJK}.

\subsection{Choosing compatible minors at a fixed budget}
A flag is a pair of permutations of the rows and columns. Its minor of order $r$ uses the first $r$ indices of each. Only the index sets matter. The next lemma lets us use the highest coefficient formula, which requires nested minors. All error bounds in the lemma depend only on $d$.

\begin{lemma}\label{lem:flag}
Given any real feasible choice with vector $u$, there is an integral feasible choice with vector $\nu$ and $\|\nu-u\|_1=O_d(1)$. Its minors can be grouped into $O_d(1)$ flags. If group $g$ has shape $\nu^g$ and size $n_g=\sum_i\nu_i^g$, then
\begin{equation}\label{eq:prop}
 \sum_g\nu^g=\nu,\qquad
 |\nu^g_i-(n_g/n)\nu_i|=O_d(1).
\end{equation}
\end{lemma}
\begin{proof}
Fix the total amount $m_r=u_r-u_{r+1}$ of each order, where $u_{d+1}=0$. Minimize the cost in \eqref{eq:plan} over real choices with these totals and margins. For row and column prices $p,q$, put $p(I)=\sum_{i\in I}p_i$, $q(J)=\sum_{j\in J}q_j$ and
\[
 c_r(B;p,q)=\min_{|I|=|J|=r}\big\{v(B_{IJ})-p(I)-q(J)\big\},\qquad c_0(B;p,q)=0.
\]
Linear programming duality supplies prices for which every minor used in an optimal plan attains the minimum of its order. Indeed the dual variable for that order bounds each adjusted cost below, with equality on the support.

For any fixed prices a single flag attains all these minima up to the rank. This is the nesting property for valuated bimatroids \cite{Murota} under a modular change of weights. We give a direct proof. In the fraction field choose a pivot $(i,j)$ of adjusted cost $b=c_1(B;p,q)$. To clear entry $(h,j)$, $h\ne i$, subtract a multiple of row $i$ from row $h$. The multiplier has valuation at least $p_h-p_i$. In a minor containing $h$ but not $i$, the new term replaces $h$ by $i$, changing the row price by $p_i-p_h$. These changes cancel in the lower bound for the adjusted cost. All other minors are unchanged. Thus no minimum decreases, and the inverse operation gives equality. The same argument applies to clearing the pivot row by column operations.

Delete the cleared pivot row and column to obtain $B'$, with restricted prices $p',q'$. We claim
\[
 c_r(B;p,q)=b+c_{r-1}(B';p',q')\qquad(1\le r\le\rank B).
\]
Indeed every remaining entry has adjusted cost at least $b$. Expanding along one row gives the right side as a lower bound for the adjusted cost of any minor avoiding both pivot indices. A minor using just one pivot index vanishes. Adjoining the pivot to a minimizing minor of $B'$ gives equality. All determinants containing both pivot indices were unchanged by clearing, so induction gives the desired flag for $B$.

For $m_r>0$ let $P_r$ be the convex hull of the incidence pairs $(\mathbf1_I,\mathbf1_J)$ of minimizing minors of order $r$. Then $(\beta,\alpha)\in\sum_r m_r P_r$. A linear functional exposing a vertex of this sum has a unique maximizer in each summand. Add a sufficiently small positive multiple of the functional to the prices. By finiteness the selected pairs become the unique minimizers at the used orders, so they lie on one flag. Both margins have fixed sums. Carath\'eodory's theorem therefore gives flags with index sets $I_{gr},J_{gr}$ such that
\[
 (\beta,\alpha)=\sum_{g=1}^G\theta_g\sum_{r:m_r>0}m_r
    (\mathbf1_{I_{gr}},\mathbf1_{J_{gr}}),\qquad
 G\le2d-1,\quad \theta_g\ge0,\quad\sum_g\theta_g=1.
\]
The dual equalities show that this plan still has minimum cost.

Use $\lfloor\theta_g m_r\rfloor$ copies of each minor. The residual margins are integral and have common total
\[
 \sum_{g,r}r\big(\theta_g m_r-\lfloor\theta_g m_r\rfloor\big)
 \le (2d-1)d(d+1)/2 .
\]
In the fractional remainder, split each minor into the entries of a nonzero determinant term of least valuation. The ultrametric inequality ensures that the cost does not increase. The resulting transportation table can be made integral at no higher cost \cite{HK}. Indeed the graph of nonintegral entries has no vertex of degree one. If nonempty it contains an even cycle. Move alternately along the cycle in a nonincreasing cost direction until another entry is integral, staying between the respective floors and ceilings. Repeat.

Use the resulting entries as singleton groups. For each original group, $\nu_i^g=\theta_g u_i+O_d(1)$ and $n_g=\theta_g n+O_d(1)$. Since the singletons have bounded total size, $\|\nu-u\|_1=O_d(1)$ and \eqref{eq:prop} follows.
\end{proof}

The bounded change of shape is necessary. Take $n=2$, $\alpha=\beta=(1,1)$, $k=1$ and $B=\left(\begin{smallmatrix}1&1\\1&1+\pi^2\end{smallmatrix}\right)$. Half a determinant and half of each diagonal entry give $u=(3/2,1/2)$ at cost one. An integral choice cannot use the determinant.

\begin{proof}[Lower bound in Theorem~\ref{pr:smith}]
If no real plan is feasible, the upper bound gives zero. Otherwise Lemma~\ref{lem:flag} gives an integral plan. Take one attaining $W(k)$, of shape $\xi$, and apply the lemma to this plan. The new shape $\nu$ differs from $\xi$ by $O_d(1)$ unit transfers.

Each transfer costs at most a factor $n^2$ in dimension. Indeed, in characteristic zero the joint kernel of the $n^2$ root operators from the source row to the target row must vanish. Otherwise it contains a nonzero complete weight vector. Since the source row has positive weight and the total is $n$, we can choose a used source letter and an unused target letter, contradicting the norm identity in Lemma~\ref{lem:split}. Weight ranks commute with base change. Hence every composition has positive weight rank, by starting at any nonzero weight space, and $\rank X_\nu\ge(n+1)^{-C_d}W(k)$.

Split the auxiliary letters into groups of sizes $n_g$, omitting empty groups. In $X_\nu$ impose the joint weights $\nu^g$ by cutting off one group at a time, row by row. Before each cut in row $i$, the group $\GL_N$ on its $N$ remaining letters preserves their total $l$ and every previously fixed count. By \eqref{eq:prop}, $l=(N/n)\nu_i+O_d(1)$ and hence
\[
 \nu_i^g=\frac{n_g}{N}l+O_d(1),\qquad
 \nu_i^g\le n_g,\qquad l-\nu_i^g\le N-n_g .
\]
The inequalities follow from the group sizes. Lemma~\ref{lem:split} applies at every cut, so the total loss is polynomial.

Now retain only the group totals $(n_g)_g$ in $X$. This space is stable under $\prod_g\GL_{dn_g}$, and its joint weight space at $(\nu^g)_g$ is the space just estimated. Over the characteristic-zero field, let $H$ be the space of joint highest vectors of these weights for $\prod_g\GL_d$. Apply Lemma~\ref{lem:rotate} to the factors of each irreducible tensor summand.

Work over $R$ and its fraction field if the latter has characteristic zero, and over $\Z$ and $\Q$ before base change otherwise. In the joint weight lattice $U_*$ we obtain
\[
 L=U_*\cap H,\qquad
 \rank L=\dim H\ge(n+1)^{-C_d}\rank X_\nu\ge(n+1)^{-C'_d}W(k),
\]
where both constants depend only on $d$. Clearing denominators gives the rank equality. The lattice $L$ is saturated, so it admits a retraction $r_L:U_*\to L$.

Let $E$ be the joint weight projection. In each group use the permutations $S_g,T_g$ taking the standard order to the column and row orders of its flag, respectively. Write $S,T$ for the induced actions on $X$. The margins give $S(U_*)\subset X_\alpha$ and $ET^{-1}\pi_\beta=ET^{-1}$. For $i=S|_L$ and $q=r_L ET^{-1}|_{X_\beta}$ we claim
\begin{equation}\label{eq:block}
 qMi=\pm\left(\prod_{I,J} B_{IJ}^{\,x'_{IJ}}\right)\operatorname{id}_L,
\end{equation}
where $x'$ is the new integral plan and the product is over its support. On an irreducible of shape $\nu^g$ the highest coefficient is the product of leading minors, with order $r$ repeated $\nu^g_r-\nu^g_{r+1}$ times, where $\nu^g_{d+1}=0$. This follows by taking the tensor of leading wedges. In group $g$ the color matrix before projection is $T_g^{-1}BS_g$. Its leading minors are the flag minors up to sign. Each irreducible summand is invariant, so projection back to its highest line gives the same scalar on every copy.

Taking $B$ indeterminate proves \eqref{eq:block} over the characteristic-zero field. Both sides have coefficients in the lattice ring, so the identity holds there and specializes to any $B$ over $R$. Only the splitting of a saturated submodule over a principal ideal domain is used. The retraction need not be equivariant.

Write bars for reduction modulo $\pi^{k+1}$ and $g(Y)$ for the minimum number of generators of a finite length $R$-module $Y$. This number equals both the residue-field dimension of $Y/\pi Y$ and that of the subspace killed by $\pi$. Thus it cannot increase on taking quotients or submodules. The scalar in \eqref{eq:block} has valuation at most $k$, so the reduced composite has image a direct sum of $\rank L$ nonzero cyclic modules. This image is a subquotient of $\operatorname{im}\overline M$. Consequently,
\[
 \mathsf N(k)=g(\operatorname{im}\overline M)
 \ge g(\operatorname{im}\overline{qMi})=\rank L\ge(n+1)^{-C_d}W(k).
\]
This proves the lower bound and, by positivity of the weight ranks, the feasibility assertion. Splitting each minor into a least-cost determinant term as in Lemma~\ref{lem:flag} reduces the first feasible budget to \eqref{eq:minimal}.
\end{proof}

\subsection{Binary blocks and the precision parameter}\label{sec:binary}
For binary readings all integral shapes have at most two parts, and $w_j$ is nondecreasing for $j\le n/2$ by the $\GL_2$ character formula. Thus \eqref{eq:poly} proves \eqref{eq:bin}. For $d=2$ the upper bound improves to $\mathsf N(k)\le w_{j_*}$. Indeed every copy contributing to the entire truncated matrix in Section~\ref{sec:upper} contains weight $(n-j_*,j_*)$ and all its weight spaces have dimension one. For the integral model all minors of order $w_{j_*}+1$ of $\sum_P Y_P C_P$ over the retained products vanish identically over $\Q[Y]$, hence over $\Z[Y]$ and after specialization.

For the notation of \eqref{eq:clock}, take $0^0=1$. A product with $j$ determinants has the form
\[
 T(\det B)^j(af)^i(bc)^{m-j-i},\qquad
 0\le j\le m,\quad 0\le i\le m-j .
\]
This lists all choices by solving the two-by-two margin equations after removing $j$ from each margin. If $m=0$, the sole product is $T$, of cost $v(T)$. Assume now $m>0$. Feasibility at some precision is equivalent to $T\ne0$ and $\tau<\infty$. In this case $e\ge0$ by the ultrametric inequality and the minimum cost at $j$ is $v(T)+(m-j)\tau+jv(\det B)=s+ej$, with $0\cdot\infty=0$. Consequently for $k\ge s$,
\[
 j_*=\begin{cases}
 m & e=0,\\
 \min\{m,\lfloor(k-s)/e\rfloor\}&0<e<\infty,\\
 0 & e=\infty .
 \end{cases}
\]
In particular a fixed block at $e=0$ can show no further change on the normalized logarithmic scale beyond $O(\log(n+1)/n)$. For $B=I_2$ and $h=l$ the count is exactly constant. At positive finite slope, normalization at $s$ replaces $D_\lambda$ by a factor within polynomial bounds of it.

For comparison, the original balanced example admits the explicit bound $w_j/(36n^{16})\le\mathsf N(k)\le w_j$ with $j=\min(k,\lfloor n/2\rfloor)$. Here is a verification of the constant. Use the two diagonal entries for the residual singletons of counts $t_1=n-\lfloor n/2\rfloor-j$, $t_2=\lfloor n/2\rfloor-j$. If $t_1+t_2>0$, assign to group one the nearest integer $j_1$ to $jt_1/(t_1+t_2)$ determinants and the rest to group two. For $n_1=t_1+2j_1$ the discrepancy $|j_1-jn_1/n|\le1/2$. When the residual is zero use one group. By Lemma~\ref{lem:split} each row costs at most $n^2(1+2n^4)\le3n^6$.

In a group of size $q$ with second weight $b>0$, independent permutations of the two rows put zeros at the last letter of both with probability at least $b(q-b)/q^2\ge1/(2q)$. A common cyclic rotation of the first $q-1$ letters after a minimum of the prefix differences makes these differences nonnegative, since their final value is $q-2b\ge0$. The rotation succeeds with conditional probability at least $1/(q-1)$ by averaging. Shift the second row cyclically one place right on all $q$ letters. Its new sum through $a$ is the old sum through $a-1$ since the last entry was zero. This fixed permutation preserves the original law. Thus \eqref{eq:ballot} holds with probability at least $1/(2q(q-1))$. For $b=0$ there is no loss. The two splits and at most two groups cost at most $(3n^6)^2(2n^2)^2=36n^{16}$. Now use \eqref{eq:block} with scalar $p^j(1+p)^{t_2}$.

\noindent\emph{What the multilinear summand misses.}
For $B=A_p$ and equal weights $\alpha=\beta=(n-h,h)$, put $E=\mathbb F_p^n$. Modulo $p$ the map $B\otimes I_n$ factors as $\iota m$, where $m:E^2\to E$ is addition and $\iota:E\to E^2$ is diagonal inclusion. Set $J=\pi_\alpha S_\lambda(\iota)$ and $K=S_\lambda(m)|_{V_\alpha}$ over the residue field. The reduced block is $JK$, while coefficient extraction in a formal variable gives
\[
 KJ=[z^h]S_\lambda\big(m\,\diag(I_n,zI_n)\,\iota\big)
    =\binom nh\operatorname{id}_{S_\lambda(E)} .
\]
Thus $\mathsf N(0)=D_\lambda$ whenever $p\nmid\binom nh$. This holds for every $h$ if $n=p^a-1$ with $a\ge1$, since $(1+z)^{p^a}=1+z^{p^a}$ modulo $p$. In particular for $\lambda=(n)$ and balanced weights the multilinear summand reduces to an all-ones matrix of rank one, whereas the full rank on this subsequence is $\binom{2n-1}n$.

\section{Entropy and finite recovery}\label{sec:dim}
\subsection{Weight dimensions}
Let $H_d(t)=-\sum_a t_a\log t_a$ and $Q(t)=1-\sum_a t_a^2$ on the probability simplex. Write $D_\eta=s_\eta(1^n)$, $f^\eta$ for the number of standard tableaux and $C(\eta)=\sum_{(i,j)\in\eta}(j-i)$ for total content. For a shape of size $l\le n$ let $W^\eta(k)$ be the dimension of weight $k=(k_1,\ldots,k_d)$ with the same auxiliary dimension $n$. For $Z=(z_1,\ldots,z_d)$,
\[
 W^\lambda(j)=[z^j]s_\lambda[nZ]
   =\sum_{\substack{a_{ib}\ge0\\\sum_{i=1}^n a_{ib}=j_b\ (1\le b\le d)}} K_{\lambda,\mathbf a},
\]
where $K_{\lambda,\mathbf a}$ is the Kostka number for the $dn$ individual letters with integral content $\mathbf a=(a_{ib})$. We will show
\begin{equation}\label{eq:weight}
 \big|\log(W^\lambda(j)/D_\lambda)-nF^{(d)}_{\oml}(j/n)\big|
       \le C_d\sqrt{n\log(n+1)}\qquad\left(\sum_a j_a=n\right).
\end{equation}
All implicit constants in this comparison may depend on $d$.

\begin{lemma}\label{lem:insert}
Add a row of length $L$ to $\eta$ by sorted union, or add a column by $\eta+(1^L)$. Write $\widehat\eta$ for the result, $M=|\eta|+L\le n$, and $B_+(L)=\binom{n+L-1}L$, $B_-(L)=\binom nL$. For $L>0$,
\[
 \log\frac{D_{\widehat\eta}}{D_\eta B_\pm(L)}
 \ge-C(1+M/L)\log(n+1).
\]
\end{lemma}
\begin{proof}
Consider insertion of a row below $q$ rows, where $q\le M/L$. In each row above it, the affected hook lengths are at least $L,\ldots,1$, respectively. Their product increases by a factor of at most $\prod_{j=1}^L(1+1/j)=L+1$. Hooks below it are unchanged. If $u_j$ cells lie below the new cell at position $j$, the extra logarithm relative to $L!$ is at most
$\sum_{j=1}^L u_j/(L-j+1)\le(M/L)\sum_{j=1}^L1/j$ since $u_j$ decreases while $1/(L-j+1)$ increases. Transposition gives the same hook bounds for columns.

In the numerator of the hook-content formula the new row contributes at least $(2n)^{-q}$ times the isolated row numerator, by canceling overlapping factors in $\prod_{j=1}^L(n+j-1-q)/(n+j-1)$. For shifted cells in column one the ratios telescope to at least $1/n$. For every other shifted cell its new row index is at most $n/2$, giving logarithmic loss at most $2/n$. For column insertion the numerator of the inserted column relative to the isolated one and the shifted numerators can only increase. This proves the estimate.
\end{proof}

\begin{lemma}\label{lem:core}
Suppose $\rho$ has size $l$ and width and height at most $T\le n/2$. For $l>0$ put $v=k/l$. Then
\begin{equation}\label{eq:core}
 \log(W^\rho(k)/D_\rho)=lH_d(v)-C(\rho)Q(v)/n
             +O\big(\log(n+1)+lT^2/n^2\big).
\end{equation}
Use zero main term for the empty diagram.
\end{lemma}
\begin{proof}
Give tuples $\boldsymbol\alpha=(\alpha^a)_{a=1}^d$ of sizes $k_a$ probabilities
$c^\rho_{\boldsymbol\alpha}\prod_a f^{\alpha^a}/f^\rho$, where $c$ denotes the iterated Littlewood--Richardson coefficient. These sum to one by symmetric group restriction. The Schur direct sum rule and the hook-content formula \cite[Ch.~I, \S\S3, 5]{Mac} give
\[
 \frac{W^\rho(k)}{D_\rho}=\binom l{k_1,\ldots,k_d}
 \E\exp\left(\frac{\sum_a C(\alpha^a)-C(\rho)}{n}
                    +O(lT^2/n^2)\right),
\]
since each subdiagram lies in $\rho$. We estimate the marginals separately and then apply H\"older's inequality.

By successive symmetric group branching, the marginal of size $t$ is the law of $\rho_t$ under corner deletions from $\rho_l=\rho$ with transition probabilities $f^{\rho_i-u}/f^{\rho_i}$. The sum of transpositions acts by total content \cite{VO}. Taking normalized traces of a transposition under restriction gives
$\E[C(\rho_{i-1})\mid\rho_i]=(i-2)C(\rho_i)/i$ for $i\ge3$. For $t\ge2$ the process
\[
 Y_i=\frac{t(t-1)}{i(i-1)}C(\rho_i),\quad i=l,l-1,\ldots,t
\]
is a martingale in this order. If the deleted cell has content $c$, its increment is
\[
 \frac{t(t-1)}{(i-1)(i-2)}(2C(\rho_i)/i-c).
\]
Since $|c|\le T$ and $|C(\rho_i)|\le iT$, the increments satisfy
\[
 |Y_{i-1}-Y_i|\le b_i:=\frac{3Tt(t-1)}{(i-1)(i-2)},\qquad
 \sum_{i=t+1}^l b_i^2\le CT^2t^4\sum_{i>t}i^{-4}\le C'tT^2.
\]
A conditionally centered increment bounded by $b$ in absolute value has conditional exponential moment at most $\cosh(sb)\le e^{s^2b^2/2}$ by convexity. Iterating gives a centered log moment generating function bounded by $Cs^2tT^2$. Sizes zero and one have zero content. For the centered contents $Z_a$, Jensen and H\"older give
\[
  0\le\log\E e^{\sum_a Z_a/n}
  \le d^{-1}\sum_a\log\E e^{d Z_a/n}\le C_d lT^2/n^2 .
\]
For $l\ge2$ the mean of $\sum_a C(\alpha^a)$ equals
$C(\rho)\sum_a k_a(k_a-1)/(l(l-1))$. Replacing $\sum_a k_a(k_a-1)/(l(l-1))$ by $\sum_a v_a^2$ costs $O(T/n)$ in the logarithm. Stirling's bounds now give \eqref{eq:core}, with $l=1$ immediate.
\end{proof}

\subsection{Assembly of the diagram}
\begin{figure}[ht]
\centering\small
\begin{tikzpicture}[x=.44cm,y=.44cm]
 \foreach \j/\len in {1/10,2/8,3/5,4/4,5/2,6/1}{
  \foreach \i in {1,...,\len}{
   \ifnum\i<3 \def\piece{legcol!27}\else
      \ifnum\j<3 \def\piece{rowcol!25}\else \def\piece{ink!10}\fi
   \fi
   \draw[draw=ink,fill=\piece,line width=.4pt] (\i-1,1-\j) rectangle (\i,-\j);
  }
 }
 \draw[legcol,line width=.9pt] (2,0)--(2,-5);
 \draw[rowcol,line width=.9pt] (2,-2)--(5,-2);
 \foreach \y/\cc/\name/\sz in {-.65/legcol!27/{Two columns}/{6+5=11},-2.15/rowcol!25/{Two rows}/{8+6=14},-3.65/ink!10/{Core $\rho=(3,2)$}/{3+2=5}}{
   \draw[ink,fill=\cc,thin] (12.1,\y-.35) rectangle (12.8,\y+.35);
   \node[anchor=west,ink] at (13.1,\y) {\name};
   \node[anchor=west,ink] at (21.4,\y) {$\sz$};
 }
 \draw[grayline] (12.1,-4.46)--(26.7,-4.46);
 \node[anchor=west,ink] at (13.1,-5.28) {Total size};
 \node[anchor=west,ink] at (21.4,-5.28) {$n=30$};
\end{tikzpicture}%
\caption{For $\lambda=(10,8,5,4,2,1)$ and $T=4$, removing the tall columns first shortens the two long rows from $10,8$ to $8,6$. }
\label{fig:strip}
\end{figure}
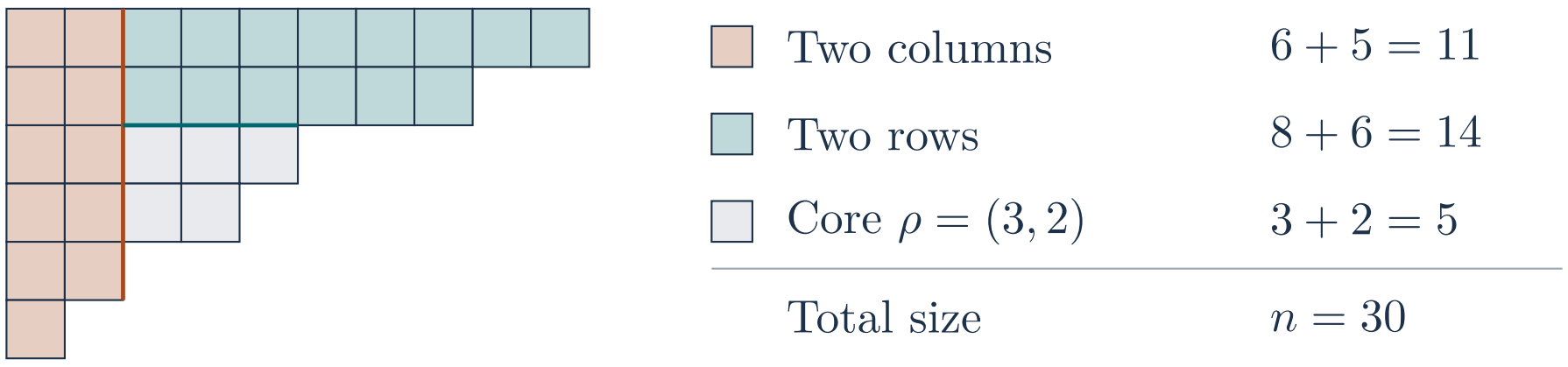

Set $T=\lceil n^{3/4}\log^{1/4}(n+1)\rceil$ and assume $n$ sufficiently large that $2T\le n/2$. Remove all columns higher than $T$ from the left, then all remaining rows longer than $T$ from the top. Let $\rho$ be the remaining diagram, of size $l$, and write $L_i$ for the lengths of the removed strips in reverse order, with signs $\sigma_i$ as in \eqref{eq:curve}. Their number $K$ is at most $n/T$. The reverse operations are sorted row union followed by column addition. Put
\[
 D_*=D_\rho\prod_{i=1}^K B_{\sigma_i}(L_i).
\]
Define an intermediate boundary point $\widetilde\om$ using the masses $L_i/n$ and the signed modified Frobenius coordinates of $\rho$ divided by $n$, using the original degree for every piece. These masses sum to one by diagonal hook decomposition. Figure~\ref{fig:strip} shows why the order of removal matters.

\emph{One allocation for the lower bound.} Allocate the vector $j$ among the core and the strips, with nonnegative integer vectors $k$ and $a_i$ of sums $l$ and $L_i$, respectively. Write $B_i=B_{\sigma_i}$. Restrict a semistandard tableau to all pieces and ignore seam conditions, ordering its $dn$ letters by group. This gives
\begin{equation}\label{eq:upperstrip}
 W^\lambda(j)\le\sum_{k+\sum_i a_i=j} W^\rho(k)\prod_{i,b} B_i(a_{ib}).
\end{equation}
For the converse fix \emph{one} allocation. In the direct sum branching rule for $\rho$ take $\alpha^b$ of size $k_b$. Apply each reverse operation to these shapes with lengths $a_{ib}$, producing $\widehat\alpha^b$. The inequalities for row union and column addition in Gutschwager \cite[Theorem 2.1]{Gut} imply
$c^\lambda_{\widehat{\boldsymbol\alpha}}\ge c^\rho_{\boldsymbol\alpha}$.
Indeed expand the iterated coefficient along a binary tree. If the children receive lengths $a,b$, insert length $a+b$ at the parent. For columns this uses $c^{\gamma+(1^{a+b})}_{\alpha+(1^a),\beta+(1^b)}\ge c^\gamma_{\alpha,\beta}$, and conjugation gives the row inequality. Removing the prescribed strip recovers the old shape at every node. The same injectivity on the leaves gives
\begin{equation}\label{eq:lowerstrip}
 W^\lambda(j)\ge\sum_{\boldsymbol\alpha} c^\rho_{\boldsymbol\alpha}
                 \prod_b D_{\widehat\alpha^b}.
\end{equation}
Different allocations need not give disjoint terms. For example, with $\lambda=(3,3)$ and cutoff $2$, both rows are removed. For the weight $(3,3)$ the four allocations produce $((3),(3))$ twice and $((2,1),(2,1))$ twice. By the Littlewood--Richardson rule at auxiliary dimension six we have $w_3=56^2+70^2=8036$. Adding all four lower bounds would give $16072$.

\emph{The contribution of the core.} The small masses $u_i\le T/n$ of the core have total $l/n$. At fractions $v$ its optimal contribution is
\begin{equation}\label{eq:small}
 \frac ln H_d(v)-\frac{Q(v)}2\sum_i\sigma_i u_i^2+O(lT^2/n^3).
\end{equation}
In fact at fractions $p$ a single term is $uH_d(p)-\sigma u^2 Q(p)/2+O(u^3)$ for $u\le1/2$, uniformly in $p$. The proportional allocation gives the lower estimate. For a competing allocation with fractions $p_i$, strong concavity bounds its entropy deficit below by $\frac12\sum u_i\|p_i-v\|_2^2$. The change of the quadratic term is at most $\sum u_i^2\|p_i-v\|_2$, absorbed by this deficit plus $O(\sum u_i^3)$. Along diagonal hooks the difference of squared modified arm and leg lengths is twice their total content. Thus $\sum\sigma_i u_i^2=2C(\rho)/n^2$. After multiplication by $n$, \eqref{eq:small} agrees with Lemma~\ref{lem:core} up to its error.

Stirling's formula gives $\log B_\sigma(a)=n\phi_\sigma(a/n)+O(\log(n+1))$ uniformly up to the endpoints. Inequality \eqref{eq:upperstrip}, with at most $(n+1)^{d(K+1)}$ allocations, now gives the upper half of
\begin{equation}\label{eq:intermed}
 \log(W^\lambda(j)/D_*)=nF^{(d)}_{\widetilde\om}(j/n)+
 O\big(T^2/n+(1+n/T)^2\log(n+1)\big).
\end{equation}

\emph{Rounding an optimizer.} Fix a maximizing allocation for $\widetilde\om$ with margins $j/n$. Omit zero margins. For two or more active groups every positive mass splits positively. Otherwise mixing with the proportional split gives infinite positive directional derivative at a zero entry, with no infinite negative contribution. The multiplier equations give common $\theta_b>0$ of sum one and numbers $t_i>0$ such that
\[
 \frac{y_{ib}}{1+\sigma_i y_{ib}}=t_i\theta_b .
\]
This includes the small masses in the core. For a row of mass $u$ we have $u/2\le t_i\le u$, and for a column of mass at most $1/2$ we have $u\le t_i\le2u$. Thus $u\theta_b/2\le y_{ib}\le2u\theta_b$. For a larger column $t_i\ge u$ gives $y_{ib}\ge u\theta_b/(1+u\theta_b)\ge u\theta_b/2$. This exceptional column, if present, is inserted last. With one active margin the allocation bounds hold directly with its $\theta_b=1$.

Aggregate the core, multiply by $n$ and round the table to integers between the respective floors and ceilings, keeping every margin by the cycle argument of Lemma~\ref{lem:flag}. By the modulus of $v\log v$ the change for all long strips is $O((K+1)\log(n+1))$ in extensive entropy. For the core a change of at most one in each count costs $O(\log(n+1))$ in $lH_d(k/l)$ and $O(T/n)$ in the content correction. Omit the core if $l=0$. Before rounding the core allocation is optimal at its own margin. Thus \eqref{eq:small}, Lemma~\ref{lem:core} and Stirling's estimate give, for this one rounded allocation,
\[
 P=W^\rho(k)\prod_{i,b} B_i(a_{ib}),\qquad
 \log(P/D_*)=nF^{(d)}_{\widetilde\om}(j/n)+O\big((K+1)\log(n+1)+lT^2/n^2\big).
\]
For an insertion of length $L'>0$ in group $b$ we have $T\theta_b\le2(L'+1)\le4L'$. The preceding shape has size at most $2n\theta_b+K+1$ by the allocation bounds and rounding, since the exceptional column is inserted last. Hence
\[
 M/L'\le1+(2n\theta_b+K+1)/L'\le2+9n/T .
\]
This holds for every core tuple. Apply Lemma~\ref{lem:insert} at most $dK$ times in each summand of \eqref{eq:lowerstrip}. Factoring out the common lower bound gives
$W^\lambda(j)\ge \exp\{-C_dK(1+n/T)\log(n+1)\}\,P$.
This proves \eqref{eq:intermed}. At $j=(n,0,\ldots,0)$ the dimension is $D_\lambda$ and the entropy vanishes, so subtraction replaces $D_*$ by $D_\lambda$.

\emph{Restoring the original coordinates.}
For finite mass lists the pressure at $s\in\R^d$ is the maximum of $F^{(d)}(t)+s\cdot t$. It separates over the masses. The entropy is closed and concave by compactness and mixing allocations, so the infimum of the pressure minus $s\cdot t$ recovers it, including on faces. Remove the common contribution $\log\sum_b e^{s_b}$ from the pressure, subtracting $u\log\sum_b e^{s_b}$ at each mass. The residual for mass $u$ and sign $\sigma=\pm1$ is
\[
 g_\sigma(u,s)=\max_{p}\left\{
 u\left(H_d(p)+s\cdot p-\log\sum_b e^{s_b}\right)
 +\sum_b q_\sigma(up_b)-q_\sigma(u)\right\},
\]
where $q_\sigma(v)=\sigma(1+\sigma v)\log(1+\sigma v)$ and $p$ runs over probability vectors. At the unique maximizer for $0<u<1$, the parenthesis lies in $[-C_d u,0]$. Indeed it is zero at the normalized exponentials and $|q_\sigma(v)-v|\le Cv^2$. The envelope derivative is this parenthesis plus
$\sum_b p_b\log(1+\sigma up_b)-\log(1+\sigma u)$.
Thus $|\partial_u g_\sigma|\le C_d u$ for $u\le1/2$ and $|\partial_u g_\sigma|\le C_d(1+|\log(1-u)|)$ in general, uniformly in $s$. By continuity at the endpoints, integrating the latter bound over any interval of length $h>0$ costs at most $C_d h\log(e/h)$, even at $u=1$.

Suppose $c$ columns and $h$ rows were removed. The deleted lengths are $\lambda'_i$ and $\lambda_i-c$, respectively. Their normalized values differ from the corresponding first $c$ column and first $h$ row coordinates by at most $(K+1)/n$ each. The derivative bounds give a total pressure error $O(K(K+1)\log(n+1)/n)$. For the tails use $\rho_i=(\lambda_{i+h}-c)_+$ and $\rho'_i=(\lambda'_{i+c}-h)_+$. For example, the paired row coordinates are $(\lambda_{i+h}-i-h+1/2)_+/n$ and $(\lambda_{i+h}-i-c+1/2)_+/n$. Each modified coordinate changes by at most $K/n$, and both values are at most $(T+K)/n$. Hence the cost per pair $u,\widetilde u$ is $O((K/n)(u+\widetilde u))$, summing to $O(K/n)$. Taking infima proves \eqref{eq:weight} with our choice of $T$. Enlarge the constant for bounded $n$.

\begin{proof}[Proof of Theorem~\ref{th:arith}]
Combine Theorem~\ref{pr:smith} and \eqref{eq:weight} first for integral choices. For a real choice use Lemma~\ref{lem:flag} to change its normalized vector by $O_d(1/n)$ in $\ell^1$. Move the excess to the deficient columns within the rows of a maximizing allocation in \eqref{eq:multi}, moving total mass $O_d(1/n)$. There are at most $2n$ masses. By $|\phi_\sigma(x)-\phi_\sigma(y)|\le C h\log(e/h)$ for $h=|x-y|$ and Jensen's inequality the change costs $O_d(\log(n+1)/n)$. The same argument gives continuity and hence attainment. This proves \eqref{eq:rate}. Finally \eqref{eq:bin}, \eqref{eq:clock} and \eqref{eq:weight} yield \eqref{eq:clip}, since rounding costs at most $2H(1/n)$ by Lemma~\ref{lem:mod} for $n\ge2$.
\end{proof}

\subsection{A sharper estimate for separated rows}\label{sec:short}
The uniform estimate \eqref{eq:rate} suffices for the upper risk bound. For the lower bound we must preserve a common observation history after rounding. The required diagrams have few, well separated rows. In this case a determinant calculation gives a smaller error.

\begin{lemma}\label{lem:short}
Fix $A,c,C>0$. Suppose $\lambda\vdash n$ has $M$ rows with $u_i=\lambda_i/n$ and
\begin{equation}\label{eq:sep}
 M\le A\frac{\log n}{\log\log n},\quad
 c/M\le u_i\le C/M\ (1\le i\le M),\quad u_i-u_{i+1}\ge c/M^2\ (1\le i<M).
\end{equation}
Write $F^{(d)}_u$ for the entropy of these rows with no dust. Thus $u$ denotes the normalized row lengths, before passage to modified Frobenius coordinates. For any weight $j$ permute the colors so $j_1=\max_b j_b$. Uniformly as $n\to\infty$,
\begin{equation}\label{eq:short}
 \log(W^\lambda(j)/D_\lambda)
 =nF^{(d)}_u(j/n)-\tfrac12\sum_{b=2}^d\log(1+j_b)+O_{A,c,C,d}(M).
\end{equation}
\end{lemma}
\begin{proof}
\emph{Coefficient and saddle.}
Set $v_1=1$ and $V(x)=\prod_{i<k}(1-x_k/x_i)$. Jacobi--Trudi gives
\[
 W^\lambda(j)=[x^\lambda v_2^{j_2}\cdots v_d^{j_d}]\,
 V(x)\prod_{i,b}(1-v_bx_i)^{-n}.
\]
Indeed $V(x)=\det(x_i^{i-k})_{i,k=1}^M$, giving complete symmetric functions of indices $\lambda_i-i+k$ \cite[Ch.~I, \S3]{Mac}. Take constant terms in all zero-margin colors first. At the positive optimum the multiplier equations in the proof of \eqref{eq:intermed}, rescaled to $z_1=1$, give
\[
 m_{ib}=\frac{n z_b r_i}{1-z_b r_i},\qquad \sum_b m_{ib}=\lambda_i,\quad \sum_i m_{ib}=j_b.
\]
Set $z_b=0$ at a zero margin. If only the first margin is positive, take $r_i=u_i/(1+u_i)$ directly. The ordering of the column totals is the ordering of the $z_b$, hence $0\le z_b\le1$. As a function of $u_i$, the radius $r_i=r_z(u_i)$ lies between $u_i/(2d)$ and $u_i/(1+u_i)$. Thus $m_{ib}\asymp j_b/M$ for active colors and $m_{i1}\asymp\lambda_i\asymp n/M$. With $0^0=1$ put
\[
 E_j=\prod_b z_b^{-j_b}\prod_i r_i^{-\lambda_i}\prod_{i,b}(1-z_br_i)^{-n}.
\]
Substitution gives $\log E_j=n\sum_{i,b}\phi_+(m_{ib}/n)$. With $j^0=(n,0,\ldots,0)$ this gives $\log(E_j/E_{j^0})=nF^{(d)}_u(j/n)$.

The derivative $r_z'(u)$ lies between positive constants on $[0,1]$ and equals $(\sum_b z_b)^{-1}+O_d(u)$ uniformly, by implicit differentiation. Comparing its averages on $[u_k,u_i]$ and $[0,u_i]$ gives
\[
 1-r_k/r_i=\frac{u_i-u_k}{u_i}\exp(O_d(u_i))\ge c_1(k-i)/M\qquad(i<k).
\]
Thus with $r^0$ the radii at $j^0$,
\begin{equation}\label{eq:vdm}
 \log(V(r)/V(r^0))=O_d(M),\qquad V(r)\ge\exp(-C_V M^2).
\end{equation}
Use $\sum_{i<k}u_i\le M$ for the first estimate and $\sum_{h=1}^M\log(M/h)\le M$ for the second.

\emph{The positive coefficient.}
Let $X_{ib}$ be independent negative binomial variables of shape $n$ and means $m_{ib}$. The law of mean $a$ has masses
$p_a(k)=\binom{n+k-1}{k}(1-\rho)^n\rho^k$ with $\rho=a/(n+a)$, including a point mass at zero for $a=0$. Let $U(t,s)$ be the joint characteristic function of all centered row sums and the centered column sums with $b\ge2$. With normalized Haar measure on the angle torus put
\[
 P_j=\int U=\mathbb P\{X\text{ has margins }\lambda,j\},\qquad
 S_j=\prod_{b\ge2}(1+j_b)^{-1/2}\prod_i\lambda_i^{-1/2}.
\]
We claim
\begin{equation}\label{eq:nb}
 c_2^M S_j\le P_j\le\int |U|\le C_2^M S_j.
\end{equation}
For $0\le a\le n$ the modulus of the characteristic function of $p_a$ is
\[
 (1+2(a/n)(1+a/n)(1-\cos t))^{-n/2}\le e^{-c_3a|t|_{\mathbb T}^2},
\]
where $|t|_{\mathbb T}$ is distance to $2\pi\Z$. Set $s_1=0$. Then $|U|$ is the product of these moduli at $t_i+s_b$. For fixed $t_i$ use H\"older with exponents $M$ in each $s_b$, $b\ge2$, on factors at $t_i+s_b$. The integral for that column is bounded by
$\prod_i(C_3/\sqrt{1+Mm_{ib}})^{1/M}\le C_4/\sqrt{1+j_b}$. Integrating the first-column factors proves the upper bound.

For $1\le a\le n$ and $|k-a|\le D\sqrt a$ one has $p_a(k)\ge c_D/\sqrt{1+a}$ for each fixed $D$ and integer $k\ge0$. Indeed for large $a$ the Stirling prefactor is comparable to $a^{-1/2}$ and the exponent
$n\phi_+(k/n)+n\log(1-\rho)+k\log\rho$ is stationary with value zero at $a$ and second derivative $-n/[k(n+k)]$. For $0\le a\le A_0$ and $0\le k\le K_0$ the mass formula gives
\[
 p_a(k)\ge \frac{e^{-A_0}}{K_0!(1+A_0)^{K_0}} a^k,
\]
using $\binom{n+k-1}{k}\ge n^k/k!$ and $(1+a/n)^{-n}\ge e^{-a}$. This also covers arbitrarily small positive means.

For each $b\ge2$ write $h=j_b/M$. When $h$ exceeds a large fixed constant, round the $m_{ib}$ to integers of sum $j_b$ within one. Perturb by integers of sum zero in $[-R,R]$, $R=\lfloor\sqrt h\rfloor$. Every resulting entry is nonnegative and the probability of each assignment is at least $c_4^M h^{-M/2}$. There are at least $(2R+1)^M/(2MR+1)$ assignments since the convolution of the centered discrete uniforms is symmetric unimodal. Thus the column contributes at least $c_5^M(1+j_b)^{-1/2}$, absorbing a factor $\sqrt M$ into the exponential. For bounded $h>0$ distribute $j_b$ as evenly as possible. The probability is at least $c_6^M h^{j_b}\ge c_7^M$ since $h\log h\ge-1/e$. A zero column is forced. For every combination of these assignments, fill the first column by the row remainders. Each differs from $m_{i1}$ by $O_{c,C,d}(1+\sqrt{n/M})=O_{c,C,d}(\sqrt{m_{i1}})$ and is nonnegative for large $n$. Their sum is automatically $j_1$, and their probability contributes at least $c_8^M\prod_i\lambda_i^{-1/2}$. This proves \eqref{eq:nb}.

\emph{Restoring the determinant.}
Fourier inversion on the circles of radii $r_i$ and $z_b$ for the active variables gives
\[
 \frac{W^\lambda(j)}{E_j V(r)}=\int U(t,s)\frac{V((r_i e^{\mathrm i t_i})_i)}{V(r)} .
\]
On $\max_i|t_i|_{\mathbb T}\le n^{-1/3}$ each factor of the quotient differs from one by at most $C'n^{-1/3}M/(k-i)$. The sum of these bounds is $O(n^{-1/3}M^2\log(2M))=o(1)$, so the product differs from one by the same order. By \eqref{eq:nb} the integrated error relative to $P_j$ is at most
\[
 O\big(n^{-1/3}M^2\log(2M)(C_2/c_2)^M\big)=o(1).
\]
On the complement the characteristic function of some $X_{i1}$ has modulus at most $\exp(-c_9n^{1/3}/M)$. Since $|V((r_i e^{\mathrm i t_i})_i)|\le 2^{\binom M2}$, \eqref{eq:vdm} and \eqref{eq:nb} bound the relative error there by
$\exp(-c_9n^{1/3}/M+O(M^2+M\log n))=o(1)$.
Both limits are uniform since $M=O(\log n/\log\log n)$ gives $(C_2/c_2)^M=n^{o(1)}$. Hence $W^\lambda(j)=E_jV(r)P_j(1+o(1))$. In the ratio with $j^0$, \eqref{eq:nb} cancels the factors $\prod_i\lambda_i^{-1/2}$ up to $\exp(O(M))$, leaving $\prod_{b\ge2}(1+j_b)^{-1/2}$. Together with \eqref{eq:vdm} this proves \eqref{eq:short}.
\end{proof}

The separation in \eqref{eq:sep} matters for the determinant approximation. For $\lambda=(L,L-1)$ with $L\ge2$, $n=2L-1$, write $h_d=\binom{n+d-1}d$. At $j=0$,
\[
 \frac{w_0}{h_L h_{L-1}}
 =1-\frac{h_{L+1}h_{L-2}}{h_L h_{L-1}}
 =\frac{2(n-1)}{(n+L-2)(L+1)},\qquad V(r^0)=\frac{n}{L(n+L-1)}.
\]
Their ratio tends to two. For a single row $w_j=h_jh_{n-j}$, so Stirling's formula confirms the logarithmic term in \eqref{eq:short}.

\subsection{Transfer of the recovery rate to partitions}\label{sec:transfer}
\begin{proof}[Proof of Corollaries~\ref{cor:binary} and \ref{cor:window}]
In the variable-weight model choose a nonzero two-by-two minor $\Delta$ and reorder its rows and columns so the top left entry $a$ is nonzero. Given $t\in[0,1/2]$, put $j=\lfloor nt\rfloor$. Assign both pairs of weights $(n-j,j)$ in those orders, zero elsewhere, and set
\[
 k=(n-2j)v(a)+jv(\Delta).
\]
The product $a^{n-2j}\Delta^j$ is feasible. Each minor of order two uses one unit of the second weight, so $j_*=j$. Equations \eqref{eq:bin} and \eqref{eq:weight} with Lemma~\ref{lem:mod} give a reading within $C_d\sqrt{\log(n+1)/n}$ of $F_{\oml}(t)$ before noise. For the fixed block the same bound holds on $I$ by \eqref{eq:clip} and the grid condition, which allows at most one extra mesh length.

Let $\mathcal T_N$ be the first $N$ points of the design in Theorem~\ref{th:global}. Choose $\widehat\lambda\vdash n$ to minimize the maximum residual of the limiting curve on $\mathcal T_N$. As $\delta\ge1/n$, the true and fitted curves satisfy
\[
 \max_{t\in\mathcal T_N}|F_{\oml}(t)-F_{\omega_{\widehat\lambda}}(t)|
 \le 2\left(\delta+C_d\sqrt{\frac{\log(n+1)}n}\right)
 \le A_d\delta^{1/3}.
\]
Apply Proposition~\ref{pr:grid} to the completed dyadic grids with this tolerance. Since $\Psi(A_d\delta^{1/3})\asymp\Psi(\delta)$, we obtain the upper bound in \eqref{eq:window}. A diameter bound covers bounded grid orders.

\emph{Rounding the lower-bound examples.}
For diagrams in \eqref{eq:sep}, \eqref{eq:bin} and Lemma~\ref{lem:short} give
\begin{equation}\label{eq:floor}
 \left|\frac1n\log\frac{\mathsf N(k)}{D_\lambda}-F_u(j_*/n)\right|
     \le C_d''\,\frac{\log(n+1)}{n}
\end{equation}
uniformly for every feasible binary probe, with dependence also on the constants of \eqref{eq:sep}. Here $w_0=D_\lambda$. For \eqref{eq:finite} the same estimate holds relative to $F_u(t)$ on $I$ by subtracting the estimate at $s$ and using Lemma~\ref{lem:mod}. The balanced example shows that the full-interval floor error is genuine. At $t=1/(2n)$ the reading in \eqref{eq:finite} is zero, while proportional allocation gives $F_u(t)\ge H(t)-t\log 2$ by $1\le ((1+x)\log(1+x))'\le1+\log 2$ on $[0,1]$.

Take unit-sum row lists $x$ from the box \eqref{eq:box}, written in decreasing order, with $M=O(\log n/\log\log n)$. Round the $nx_i$ down and raise entries with the largest fractional parts until the sum is $n$. The normalized rows $u_i=\lambda_i/n$ differ from $x_i$ by at most $1/n$. Since $1/(2M)\le x_i\le 2/M$ and
\[
 u_i-u_{i+1}\ge 1/(4M^2)-2/n\ge 1/(8M^2)
\]
for large $n$, \eqref{eq:sep} holds with fixed constants. By \eqref{eq:gx} and pressure duality, $\|F_x-F_u\|_\infty\le CM/n$. Both noiseless readings therefore differ from $F_x$ at their respective arguments by $O_d(\log(n+1)/n)$.

Write $a_i,b_i$ for the modified coordinates of $\lambda$. We have $|a_i-x_i|\le(M+1)/n$ and $b_i\le M/n$. For $\Lip(f)\le1$ and $f(0)=0$ we have $|a f(a)-x f(x)|\le(a+x)|a-x|$ for $a,x\ge0$ and $|b f(-b)|\le b^2$. Hence
\[
 W_1(\mu_x,\mu_{\oml})
 \le \sum_i(a_i+x_i)|a_i-x_i|+\sum_i b_i^2
 \le \frac{2(M+1)+M}{n}.
\]

\emph{Common histories.}
The argument of the limiting curve is determined by the query alone. It is $j_*/n$ in the variable-weight model and $t$ in the fixed-block model. Put $\Lambda=\log(1/\delta)$ and $L=\Lambda/\log\Lambda$. Use
\[
 M=\begin{cases}
 2(N+1),&N\le L,\\
 2(\lceil 2L\rceil+1),&N>L,
 \end{cases}
 \qquad\text{so that}\qquad M\le 4L+4\le \frac{8\log n}{\log\log n}.
\]
The last bound holds for large $n$ by \eqref{eq:window}, since $\Lambda\le\log n$ and $x/\log x$ increases for $x>e$. Choose $C_d'$ in \eqref{eq:window} large enough that each noiseless reading for the rounded diagram differs from the corresponding curve value by at most $\delta/2$.

If $N\le L$, give the rule the exact answers of the center in Section~\ref{sec:adlow}. Its rounded diagram makes every prefix admissible. Once the queries are fixed, the alternative constructed there gives the same answers, so its rounded diagram also fits the history.

If $N>L$, use the pair \eqref{eq:smallpair} from Section~\ref{sec:noiselow}. The curves differ by at most $\delta/2$ everywhere, so their midpoint incurs an additional error of at most $\delta/4$ per query. Both rounded diagrams again fit the same history.

In both cases the separation is at least $cM^{-2}$ before rounding. Rounding costs $O(M/n)=o(M^{-2})$ since $M^3/n=o(1)$. This proves the lower bound because $M^{-2}\asymp (N+1)^{-2}+L^{-2}$.

Finally, at rank one every feasible reading relative to $D_\lambda$ is $O_d(\log(n+1)/n)$ by \eqref{eq:bin} with $j_*=0$. Zero answers are admissible throughout the window for a large enough constant. A single row and a single column have limiting spectra $\delta_1$ and $\delta_{-1}$ and hence remain separated.
\end{proof}

\subsection{Recovery by varying only the precision}\label{sec:double}
\begin{proof}[Proof of Corollary~\ref{cor:double}]
Fix $0\le t\le T$. For any plan at budget $s+ent$ with vector $u$, the margin constraints and \eqref{eq:price} give
\[
 \begin{aligned}
 e\sum_{a>r}u_a
 &=e\sum_{I,J}x_{IJ}(|I|-r)_+ \\
 &\le \sum_{I,J}x_{IJ}\big(v(B_{IJ})-p(I)-q(J)\big)
 =\sum_{I,J}x_{IJ}v(B_{IJ})-s\le ent .
 \end{aligned}
\]
Put $z=n^{-1}\sum_{a>r}u_a$. Averaging within each half gives $u(z)$ and by concavity and symmetry cannot decrease the entropy. The function $z\mapsto F_\om^{(2r)}(u(z)/n)$ is nondecreasing on $[0,1/2]$ by the same argument. Since $z\le t$, its value at $t$ is an upper bound. Interpolating the two endpoint plans proves feasibility of $u(t)$. Thus
\[
 \max_{u\in\mathcal U(s+ent)}F_\om^{(2r)}(u/n)
 = F_\om^{(2r)}(u(t)/n).
\]

At $u(t)/n$ we may also average the allocations in \eqref{eq:multi} within each half. If a mass $x$ sends $y$ to the second half, its contribution relative to $t=0$ is $rG_\sigma(x/r,y/r)$. Conversely, concavity allows the $r$ copies to share $y$ equally. For dust the same formula follows from $rG_0(x/r,y/r)=G_0(x,y)$. Hence
\[
 F^{(2r)}_\om(u(t)/n)-F^{(2r)}_\om(u(0)/n)=F_{\mathcal D_r\om}(t).
\]
Apply Theorem~\ref{th:arith} at $\lfloor nt\rfloor/n$ and at zero. Both budgets are integral, and the interpolated real plans guarantee positive counts even when $u(\lfloor nt\rfloor/n)$ is nonintegral. Subtraction cancels $D_\lambda$, and Lemma~\ref{lem:mod} controls the floor error. This proves \eqref{eq:repeat}. The upper bound follows by fitting $F_{\mathcal D_r\oml}$ on the same grids as before, since the dilation divides $W_1$ by exactly $r$.

For the lower bound, first apply Lemma~\ref{lem:short} to the rounded, separated rows $u_i=\lambda_i/n$ of Section~\ref{sec:transfer}. Its logarithmic correction is $O_d(\log(n+1))$ uniformly in the weight, including on faces. At both budgets, Theorem~\ref{pr:smith} gives the comparison with the largest attainable weight dimension. Lemma~\ref{lem:flag} and the mass transfer in the proof of Theorem~\ref{th:arith} allow real plans at a further normalized cost $O_d(\log(n+1)/n)$. Only now do we split the rows, using the entropy identity above. This gives \eqref{eq:repeat} with $F_{\mathcal D_r u}$ in place of $F_{\mathcal D_r\oml}$ and error $O_d(\log(n+1)/n)$.

For exact common histories in the box, replace $\sum_i g(x_i,w)$ by $r\sum_i g(x_i/r,w)$ in Section~\ref{sec:adlow}. The gradient entries become $\ell(x_i/r,w)$, so Lemma~\ref{lem:trace} still applies. For noisy histories, splitting multiplies every power sum of degree $j$ by $r^{1-j}$, preserving the moment matches used in Section~\ref{sec:noiselow}. The same Taylor estimate applies, and rounding has the same cost by \eqref{eq:gx}. The argument of Section~\ref{sec:transfer} now proves the lower bound.

In the block diagonal example take zero prices. Each nonzero minor uses equal row and column counts in every pair. It pays $e$ for each pair used twice, proving \eqref{eq:price}. At any $t\le T$ take amount $nt/r$ of the full determinant. Each residual pair has equal remaining totals on the two sides, namely $n(1-2t)/r$, with nonnegative margins. Couple these margins by a two-by-two table. When the common total is positive, normalize each table, take their product distribution, then multiply by that total. This supplies order-$r$ unit minors choosing one entry from each pair with precisely the residual margins. At zero total only the determinant is needed. The resulting vector is $u(t)$ and the cost is $ent$.

For a dense example over $\Z_7$ let $X$ have rows $(1,i)$, $0\le i\le3$, and take $B=XX^{\mathsf T}+7^e I_4$, $e\ge1$. For instance, if $10\mid n$ one can use
\[
 T=1/5,\qquad \alpha=(n/10)(4,3,2,1),\qquad \beta=(n/10)(2,3,3,2).
\]
Every minor of order two is a unit by the Vandermonde formula modulo $7$. In a minor of order $a>2$ every nonvanishing term in the column expansion uses at least $a-2$ columns of $7^e I_4$. This gives \eqref{eq:price} with zero prices and $r=2$, and $v(\det B)=2e$ since $\det(X^{\mathsf T}X)=20$ and $\det B=7^{2e}\det(7^e I_2+X^{\mathsf T}X)$.

More generally, fix $0<T\le1/2$ and take any two margins whose entries lie in $[nT/2,n(1-T)/2]$. Use $nt/2$ full determinants at $t\le T$. Each residual margin lies coordinatewise in $[0,n(1-2t)/2]$ and sums to $n(1-2t)$. When $t<1/2$, dividing by $n(1-2t)/2$ gives a convex combination of indicators of pairs. Indeed a vertex of the unit cube cut by the sum-two hyperplane cannot have a single fractional coordinate, and two fractional coordinates allow a perturbation of opposite signs. Coupling the two combinations by their product, then restoring the scale, supplies the required two-minors. At $t=1/2$ the determinant alone suffices.
\end{proof}

\subsection{Allowing every weight block}\label{sec:all}
\begin{proof}[Proof of Corollary~\ref{cor:all}]
The upper bounds follow by choosing binary readings. For each feasible query $Q=(B,\alpha,\beta,k)$ define a continuous observation on normalized positive row lists $x$ by
\[
 G_Q(x)=\max_{\nu\in\mathcal U_\Z(k)}F_x^{(d)}(\nu/n).
\]
For fixed $Q$ the maximum is over a finite set. On the trace face the pressure derivative bound in Section~\ref{sec:dim} gives $|G_Q(x)-G_Q(x')|\le C_d\|x-x'\|_1$ when all rows have size at most $1/2$. This holds in \eqref{eq:box} and after rounding for $8\le M\le 8\log n/\log\log n$ and large $n$. For the rounded partition $\lambda$ of $x$, Theorem~\ref{pr:smith}, Lemma~\ref{lem:short} and Section~\ref{sec:transfer} yield
\[
 \sup_Q\left|\frac1n\log\frac{\mathsf N_Q(k)}{D_\lambda}-G_Q(x)\right|
 \le C_d\frac{\log(n+1)}n,\qquad
 W_1(\mu_x,\mu_{\oml})\le C\frac Mn ,
\]
where $\mathsf N_Q(k)$ denotes the count for the probe $Q$.

\emph{Noise, simultaneously for all queries.}
Take the pair in \eqref{eq:smallpair} with $\alpha=1$, $s=\lceil2L\rceil$ and $L=\log(1/\delta)/\log\log(1/\delta)$. We show that their $d$-variable entropies differ by $o(\delta)$ uniformly on the simplex. Normalize dual prices so that their exponentials $\theta_b$ sum to one. For a row of size $u$, the derivative of its normalized pressure with respect to $u$ is
\[
 \log\frac{u}{(1+u)r},\qquad
 u=\sum_b\frac{r\theta_b}{1-r\theta_b}.
\]
Indeed the multiplier for the split is $-\log r$ and one subtracts $\phi_+'(u)$. The right side of the implicit equation is holomorphic for $|r|<1$ and equals $r+O(|r|^2)$ uniformly over the closed price simplex. On $|r|=1/8$ the difference from $r$ has modulus at most $|r|^2/(1-|r|)=1/56$. For $|u|<1/16$, Rouch\'e's theorem therefore gives a unique simple inverse in this disk for every $\theta$. Thus $r/u=1+O(u)$ there, with uniform constants, and the indicated logarithm is bounded and holomorphic on a smaller fixed disk, using the branch vanishing at zero. Integrate from zero. The resulting Taylor coefficients are bounded by $C_d^{j+1}$ in degree $j$. The two lists $x,x'$ agree in power sums through $s+1$, have unit total mass and have largest entry $O(1/s)$. Only powers of degree at least $s+2$ remain. Summing their tails uniformly in the prices and taking the dual infimum at each margin gives
\[
 \sup_Q|G_Q(x)-G_Q(x')|
 \le \sup_t|F_x^{(d)}(t)-F_{x'}^{(d)}(t)|
 \le (C_d'/s)^{s+1}=o(\delta).
\]
Choose $\delta_0$ small enough that the last bound is at most $\delta/2$. At the midpoint of the two ideal readings the error for either rounded diagram is at most $\delta/4+\delta/2$, uniformly in the query. Their separation remains at least $cL^{-2}$.

\emph{Finitely many readings.}
Let $q=N+1$ for predetermined queries and $q=2^N$ for adaptive queries. It suffices to consider $q\le L$, by the preceding noise bound. Set $M=4q$. Choose $2q$ linear forms on $\R^q$, any $q$ independent, for instance Vandermonde rows. By compactness, some $\epsilon>0$ ensures that at every $z\in S^{q-1}$ at least $q$ forms have modulus at least $\epsilon$. Divide their values (all $2q$ forms) by $\epsilon$ and clip to $[-1,1]$ to obtain continuous odd functions $y_i(z)$. In \eqref{eq:box} take
\[
 x_{2i-1}(z)=v_{2i-1}+a_M y_i(z),\qquad
 x_{2i}(z)=v_{2i}-a_M y_i(z).
\]
The trace is one. Opposite points differ by $2a_M$ in at least $M/2$ coordinates, carrying total mass at least $1/4$ on each side. All other intervals are at distance at least $2a_M$ from those endpoints. Testing by distance to the opposite support gives $W_1\ge a_M/2$.

For a fixed design apply Borsuk--Ulam on $S^N$ to the vector of $G_Q(x(z))$. For a deterministic adaptive design apply Ullrich's adaptive Borsuk--Ulam theorem \cite[Theorem~1]{Ullrich}. Its dimension condition is $2^N\le q$ in the ambient space $\R^q$. Each scalar functional is continuous in $z$ at a fixed history. Pad early stops and unreachable histories with constants. Each scalar function $f$ on the sphere extends continuously by $\|z\|f(z/\|z\|)$ off zero and zero at the origin. Each such ideal history is feasible at the rounded diagram by the uniform approximation, so a rule defined only on feasible histories suffices. In either case two antipodal points have identical histories. Rounding costs $O(M/n)=o(M^{-2})$ in separation and at most $\delta/2$ in each reading. This proves the asserted bounds.
\end{proof}

\section{When finitely many positions are present}\label{sec:count}

In proving Theorem~\ref{th:sampling} we count distinct positive points after folding by $t\mapsto\min(t,1-t)$. We retain the original queries in the history and fold only the points at which we compare the two curves.

\subsection{Counting intersections}
We first prove the two upper bounds. The fixed design only needs a bound on the number of intersections of distinct curves. For the adaptive design we also need a sharper bound when the ordered multiplicities are prescribed.

For $x\ne0$ let $A_\om(x)$ count the positions on its half-axis of modulus
at least $|x|$, including multiplicities. Put $B(x)=x\Delta A(x)$, with $B(0)=0$.
Subtracting the dust contribution in \eqref{eq:L} and integrating each
position from zero gives
\begin{align*}
 D(w):=\frac{\Delta L(w)}w
  &=\int_{-1}^1\left(\frac{1+x}{\sqrt{1+X(x)w}}-1\right)\Delta A(x)\D x ,\\
 D'(w)&=-\int_{-1}^1\frac{(1+x)(2+x)B(x)}{2(1+X(x)w)^{3/2}}\D x .
\end{align*}
Here $0<w<1$. A positive position contributes the integral from zero to that position, and a negative one the integral from that position to zero. Since $1+X(x)w=(1-w)+w(1+x)^2$, the ratio in the first integrand is at most two and tends to one almost everywhere as $w\uparrow1$. The multiplicities are finite, so dominated convergence gives $D(1)=0$.

Suppose the curves agree at $q$ distinct points of $(0,1/2]$. Since $\Delta F(0)=0$, Rolle's theorem gives $q$ distinct zeros $t_i$ of $\Delta F'$ in $(0,1/2)$. Lemma~\ref{lem:dual} gives
\[
 s_i=s_\om(t_i)=s_{\oo}(t_i),\qquad
 P_\om'(s_i)=P_{\oo}'(s_i)=t_i,\qquad
 D\big(\tanh^2(s_i/2)\big)=0.
\]
The $s_i$ are distinct and negative. Including the zero of $D$ at $1$ and applying Rolle's theorem again, we find $q$ distinct zeros $w_1,\ldots,w_q$ of $D'$ in $(0,1)$.

Each zero gives an orthogonality relation
\[
 \int_{-1}^1 h_i(x)(1+x)(2+x)B(x)\D x=0,
 \qquad h_i(x)=(1+w_iX(x))^{-3/2}.
\]
For $j\le q$ the determinant of the first $j$ functions $h_i$ at $j$ increasing points in $(-1,1)$ never vanishes, by Lemma~\ref{lem:zeros} with $\alpha=3/2$ and the strict increase of $X$. Its sign is therefore constant. If $B$ has only $j-1<q$ sign changes, take one point at each change, choosing it in the intervening zero interval or at the common endpoint. Use these points for the first $j-1$ columns of the determinant and a variable $x$ for the last. Reordering the columns shows that this linear combination of the $h_i$ changes sign exactly where $B$ does. The orthogonality relations now force $B=0$ almost everywhere, which identifies the spectra.

For distinct spectra, $q$ is thus at most the number of sign changes of $B$. On each half-axis the number of nonzero steps of $\Delta A$ is bounded by the total number of distinct positions there in the two spectra. This gives at most $2r-1$ sign changes across both halves. Hence any $2r$ distinct points of $(0,1/2]$ determine the spectrum.

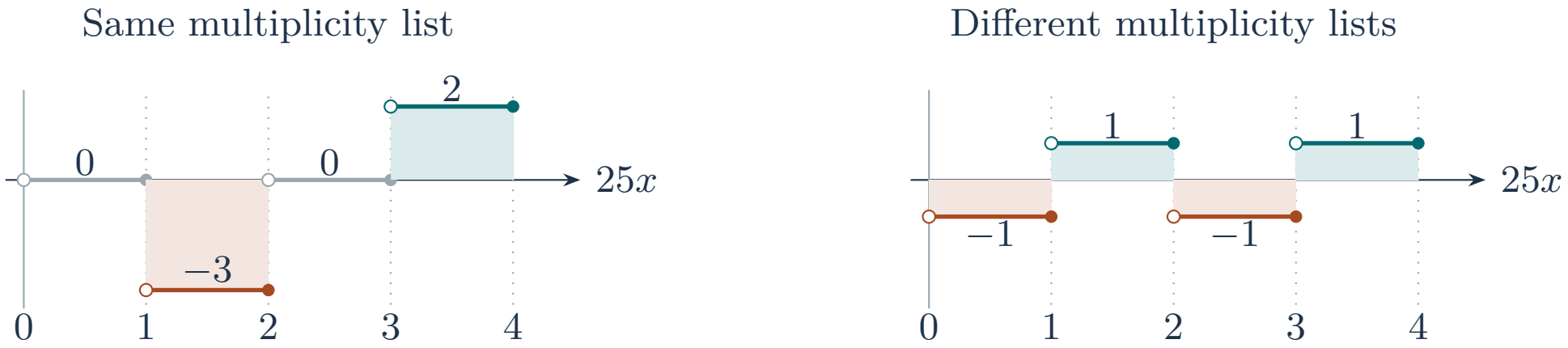
\begin{figure}[ht]
\centering\small
\begin{tikzpicture}[x=1.00cm,y=.30cm,font=\footnotesize]
 \foreach \s/\name in {0/{Same multiplicity list},7.4/{Different multiplicity lists}}{
  \begin{scope}[shift={(\s,0)}]
   \node[ink] at (2,4.2) {\name};
   \draw[axis] (-.15,0)--(4.55,0) node[right] {$25x$};
   \draw[grayline] (0,-3.5)--(0,2.45);
   \foreach \i in {1,2,3,4}{
    \draw[grayline,dotted] (\i,-3.4)--(\i,2.4);
    \node[below,ink] at (\i,-3.25) {$\i$};
   }
   \node[below,ink] at (0,-3.25) {$0$};
  \end{scope}
 }
 \foreach \a/\v in {0/0,1/-3,2/0,3/2,7.4/-1,8.4/1,9.4/-1,10.4/1}{
  \ifnum\v<0 \def\cc{legcol}\else\def\cc{rowcol}\fi
  \ifnum\v=0 \def\cc{grayline}\fi
  \fill[\cc!14] (\a,0) rectangle (\a+1,\v);
  \draw[\cc,line width=1pt] (\a,\v)--(\a+1,\v);
  \draw[\cc,fill=white] (\a,\v) circle[radius=1.45pt];
  \fill[\cc] (\a+1,\v) circle[radius=1.45pt];
  \ifnum\v=-1
   \node[below,ink,inner sep=1pt] at (\a+.5,\v) {$\v$};
  \else
   \node[above,ink,inner sep=1pt] at (\a+.5,\v) {$\v$};
  \fi
 }
\end{tikzpicture}%
\caption{In units of $1/25$, compare rows $(4,4,1,1,1)$ and $(3,3,2,2,2)$ on the left, $(4,2,2)$ and $(3,3,1,1)$ on the right. The balance is dust. Ignoring zeros, $\Delta A$ changes sign once and three times, respectively. }
\label{fig:switch}
\end{figure}

Now fix on each half-axis the list of multiplicities ordered by modulus. Pairing positions of the same rank expresses $\Delta A$ as a sum of at most $r$ weighted oriented intervals. Oppositely oriented intervals on the same side have disjoint interiors by ordering. Thus $B$ has at most $r-1$ sign changes (Figure~\ref{fig:switch}), and $r$ distinct positive sample points suffice within each list. There are countably many lists, so the first $r$ readings leave at most countably many candidates. Each distinct pair excludes at most $2r-1$ positive points for the last query. The union of these exceptional sets is countable.

\subsection{Choosing the last point with noisy data}
The class $\Omega_r$ is compact since $r+1$ distinct nonzero positions in a limit would persist nearby. The continuous injection $\om\mapsto\mu_\om$ therefore identifies its topology with the $W_1$ topology. For any $2r$ distinct positive sample points in $I$, the observation map is continuous by Lemma~\ref{lem:dual} and has a uniformly continuous inverse on its image. The observation vectors of a minimum-residual fit and the true spectrum differ by at most $2\delta$ in the sup norm. This proves uniform consistency for the fixed design.

For the adaptive design, fix $r$ distinct points $t_1,\ldots,t_r$ in $I\cap(0,1/2]$ and a disjoint closed interval $K\subset I\cap(0,1/2)$ of positive length. We choose the last point in $K$ using only the first $r$ answers. Clip these answers to the box $Q=[0,2\log 2]^r$, which contains all exact observation vectors by Lemma~\ref{lem:mod}. For the resulting vector $Y\in Q$ let
\[
 \mathcal F_r(\om)=\big(F_\om(t_i)\big)_{i=1}^r,\qquad
 \mathcal C_\rho(Y)=\{\om\in\Omega_r:\|\mathcal F_r(\om)-Y\|_\infty\le\rho\}.
\]
A point is unsuitable at accuracy $\eta>0$ and noise level $\rho$ if two candidates at distance at least $\eta$ could give the same noisy answer there. These points form the set
\[
 E_{\eta,\rho}(Y)=
 \left\{t\in K:
 \begin{array}{l}
 \text{there exist }\om,\oo\in\mathcal C_\rho(Y)\text{ with }
 W_1(\mu_\om,\mu_{\oo})\ge\eta\\
 \text{and }\ |F_\om(t)-F_{\oo}(t)|\le 2\rho
 \end{array}\right\}.
\]
For each fixed $\eta>0$ we claim that
\[
 \lim_{\rho\downarrow0}\ \sup_{Y\in Q}|E_{\eta,\rho}(Y)|=0,
\]
where $|\cdot|$ denotes length. Indeed, the graph is compact by projection of the closed constraints in $Q\times K\times\Omega_r^2$. For fixed $Y$, compactness gives $\bigcap_{n\ge1}E_{\eta,1/n}(Y)=E_{\eta,0}(Y)$, a subset of the countable exceptional set found above. Thus the lengths decrease to zero. Any open neighborhood of a section contains all nearby sections by compactness of the graph. Outer regularity gives upper semicontinuity of the section lengths. For each $\eps>0$ the increasing open sets $\{Y:|E_{\eta,1/n}(Y)|<\eps\}$ cover $Q$, so one already covers it.

Choose $\rho_j\downarrow0$ so that $E_j(Y)=E_{2^{-j},\rho_j}(Y)$ has length less than $2^{-j-1}|K|$ for every $Y$ and $j\ge1$. Then $B(Y)=K\setminus\bigcup_j E_j(Y)$ has length at least $|K|/2$. To select a point of $B(Y)$ measurably, start with $K_0=K$. At step $j$, take the first closed interval $K_j$ with rational endpoints in a fixed enumeration such that
\[
 K_j\subset\operatorname{int}K_{j-1},\qquad |K_j|\le2^{-j},\qquad
 K_j\cap E_j(Y)=\varnothing,\qquad |K_j\cap B(Y)|>0 .
\]
The intervals satisfying the first three conditions cover $B(Y)\cap\operatorname{int}K_{j-1}$ since $E_j(Y)$ is closed. By countability at least one meets the last condition. The tests are Borel by compact projection and integration of the jointly Borel indicator of $B(Y)$. The common point $t_*(Y)$ is a Borel function of $Y$ as the limit of the midpoints. It avoids every $E_j(Y)$ and is independent of $\delta$.

Minimize the maximum residual using $Y$ and the answer at $t_*(Y)$. For a Borel fit, use nested finite compact covers of vanishing mesh and choose the first child retaining the minimum at each step. Each minimum is Borel by evaluation on a countable dense subset. Clipping cannot increase the error, so the true spectrum $\om$ and the fit $\widehat\om$ both have residual at most $\delta$. Hence for every $j$,
\[
 \delta\le\rho_j\quad\Longrightarrow\quad
 W_1(\mu_\om,\mu_{\widehat\om})<2^{-j},
\]
since otherwise $t_*(Y)\in E_j(Y)$. This proves uniform consistency and, at $\delta=0$, exact recovery.

\subsection{Collisions at prescribed points}\label{sec:forced}
We next construct pairs that no shorter rule can separate. A direct implicit function argument on the sample values would degenerate at repeated points. Divided differences remove this degeneracy, and a rescaling will give one choice of the perturbation size for all knot configurations.

Use rows $\sqrt{1+hy_i}-1$ with bounded positive $y_i$, fixed multiplicities and small $h>0$. Fill the remaining mass with dust. Put $D_k=\sum_i c_i y_i^k$, with $c_i$ the signed multiplicity differences. After subtracting the displaced dust, a single row contributes $\sqrt{1+hy_i w}-1-w(\sqrt{1+hy_i}-1)$ to $L$. Thus
\[
 \Delta L(w)=\sum_{k\ge2}\binom{1/2}k h^k D_k(w^k-w).
\]
Integrating
$\partial_w\Delta P=\Delta L/(2w(1-w))$ from $1$ yields
\[
 \Delta P(w)=\sum_{k\ge2}\binom{1/2}k h^k D_k A_k(w),
 \qquad A_k(w)=\tfrac12\sum_{\nu=1}^{k-1}(1-w^\nu)/\nu .
\]
Set $P_\theta=P_{\oo}+\theta\Delta P$ and $L_\theta=L_{\oo}+\theta\Delta L$ for $0\le\theta\le1$.
Put $v=(1-2t)^2$ and $t(v)=(1-\sqrt v)/2$. For $0<t<1/2$, differentiating the dual minimum with respect to $\theta$ gives
\[
 \Delta F(t(v))=\int_0^1\Delta P(w_\theta(v))\D\theta,\qquad
 v=w_\theta(v)\left(\frac{L_\theta(w_\theta(v))}{w_\theta(v)}\right)^2.
\]
Indeed $2t-1=L_\theta(w)/z$ with $z=-\sqrt w$, and $L_\theta(w)>0$ for $w>0$ fixes the sign after squaring.

Let $D_{k,\theta}$ interpolate the two power sums of the $y_i$ with their respective positive multiplicities, using the same weights as $L_\theta$. On a fixed convex complex neighborhood of $[0,1]$,
\[
 \frac{L_\theta(w)}w-1
 =\sum_{k\ge2}\binom{1/2}k h^k D_{k,\theta}(w^{k-1}-1)
 =O_{C^1}(h^2).
\]
Thus $w(L_\theta(w)/w)^2=w+H_\theta(w)$ with $\|H_\theta\|_{C^1}=O(h^2)$ uniformly in $\theta$. On a smaller neighborhood the iteration $w\mapsto v-H_\theta(w)$ contracts a disk of fixed radius about each $v$ into itself. Uniform convergence gives an inverse $w_\theta(v)$ jointly analytic in $v,h$ and the row parameters, uniformly in $\theta$. It fixes 0 and 1. The formula for $\Delta F$ extends to both endpoints by continuity, even though at $t=0$ the dual minimum has no finite minimizer. The quotient $(1-w_\theta(v))/(1-v)$ is regular at 1. Consequently $A_k(w_\theta(v))/(1-v)$ is holomorphic with at most exponential growth in $k$, and the series for the normalized difference converges normally for small $h$.

At $l$ knots $v_i=(1-2t_i)^2$ take the prefix divided differences
$[v_1,\ldots,v_i]$ of $\Delta F/(1-v)$, using their continuous extensions at repetitions.
Their vector is
\begin{equation}\label{eq:finiteprefix}
 C\diag(h^2,\ldots,h^{l+1})(D_2,\ldots,D_{l+1})^{\rm T}+h^{l+2}R .
\end{equation}
More explicitly, for $2\le k\le l+1$,
\[
 C_{i,k-1}=\binom{1/2}k[v_1,\ldots,v_i]
 \left(\frac{\int_0^1 A_k(w_\theta(v))\,\D\theta}{1-v}\right).
\]
The terms $k\ge l+2$ define $h^{l+2}R$. For a fixed contour $\Gamma$ enclosing $[0,1]$ in the smaller neighborhood, the contour formula for divided differences \cite{deBoor} gives
\[
 [v_1,\ldots,v_i]f=\frac1{2\pi\mathrm i}
 \oint_\Gamma\frac{f(z)\D z}{\prod_{a=1}^i(z-v_a)} .
\]
Thus $C,R$ are jointly analytic in $h$, the free parameters and the knots, even at coincidences. At $h=0$ we have $w_\theta(v)=v$ and
$A_k(v)/(1-v)=\frac12\sum_{\nu=1}^{k-1}\nu^{-1}\sum_{a=0}^{\nu-1}v^a$. The columns thus come from polynomials of degrees $0,\ldots,l-1$ with leading coefficients
$\kappa_k=\binom{1/2}k/(2(k-1))$, $2\le k\le l+1$.
Hence $C(0)$ is upper triangular with this nonzero diagonal, and $C$ is uniformly invertible near the knot cube. To prescribe $h^{l+1}\kappa_{l+1}\tau e_l$, first multiply by $C^{-1}$ and then divide row $i$ by $h^{i+1}$. This gives
\begin{equation}\label{eq:scaled}
 D_{i+1}+h^{l+1-i}(C^{-1}R)_i
   = h^{l-i}\kappa_{l+1}\tau(C^{-1})_{il},\qquad 1\le i\le l .
\end{equation}
All powers are nonnegative. At $h=0$ the first $l-1$ right sides vanish and the last equals $\tau$ since $(C(0)^{-1})_{ll}=1/\kappa_{l+1}$. Thus $D_k=0$ for $2\le k\le l$ and $D_{l+1}=\tau$, independently of the knots.

\pagebreak[3]
Write $G(y,h,V)$ for the difference of the two sides of \eqref{eq:scaled}, with $l$ free variables $y$ and knot vector $V=(v_1,\ldots,v_l)$. Let $y_*$ be a nonsingular solution at $h=0$. Both $y_*$ and the Jacobian $J_0=\partial_y G(y_*,0,V)$ are independent of $V$ by the limiting equations above. Put $\Phi_{h,V}(y)=y-J_0^{-1}G(y,h,V)$. By compactness we can choose $\rho>0$ and then $h_0>0$ such that, for $0\le h\le h_0$ and every $V\in[0,1]^l$,
\[
 \sup_{\|y-y_*\|\le\rho}\|\partial_y\Phi_{h,V}(y)\|\le\tfrac12,
 \qquad \|\Phi_{h,V}(y_*)-y_*\|\le\tfrac12\rho .
\]
Thus the ball maps into itself and the unique fixed point depends continuously on $V$. Newton interpolation gives
\[
 \left.\frac{\Delta F(t(v))}{1-v}\right|_{v=v_j}=
 h^{l+1}\kappa_{l+1}\tau\,\mathbf 1_{\{j=l\}}\prod_{i<l}(v_j-v_i)
 \qquad(1\le j\le l)
\]
also for repeated knots, using the regular extension at $v_j=1$.

\emph{Fixed and continuous rules.}
Take $l=2r-1$, $\tau=0$. We use a Hobby--Rice sign function for $x,\ldots,x^l$ \cite{HR} and need all $l$ switches. Minimize $\int_0^1 x|P(x)|\D x$ over monic
polynomials of degree $l$. A minimizer exists by equivalence of norms.
Variation gives $\int_0^1 x^j\sgn P(x)\D x=0$ for $1\le j\le l$.
There must be $l$ switches in $(0,1)$, since otherwise the product of the
linear factors at the switches is an admissible variation with nonzero
derivative. Take the ordered roots as $y_1,\ldots,y_l$, append $y_{l+1}=1$
and use $c_{l+1}=1$, $c_i=2(-1)^{l+1-i}$ for $i\le l$. The signed tail count $\sum_{i:y_i\ge x}c_i$ equals $\sgn P(x)$ almost everywhere on $(0,1)$. Consequently
\[
 D_k=\sum_{i=1}^{l+1}c_i y_i^k
     =k\int_0^1 x^{k-1}\sgn P(x)\D x=0
 \qquad (2\le k\le l+1).
\]
The Jacobian with respect to the $l$ free nodes has determinant
\[
 \Big(\prod_{k=2}^{l+1}k\Big)\Big(\prod_{i=1}^l c_i y_i\Big)
 \prod_{i<j\le l}(y_j-y_i)\ne0 .
\]
Splitting by sign and using \eqref{eq:finiteprefix} yields two spectra
with $r$ positions each, continuous in $T=(t_i)_{i\le l}\in[0,1/2]^l$,
uniformly separated and agreeing at $T$. Indeed, fix $h$ small enough that the parameter gaps persist on the cube. An unmatched row then has both mass and distance to the opposite support at least $ch$, giving $W_1\ge c^2 h^2$.

Suppose a continuous rule using at most $l$ queries has worst-case error less than half this separation on exact histories. We construct nonempty closed subsets of the knot cube on which the prescribed queries agree with the rule. Set
\[
 S_0=[0,1/2]^l,\qquad S_j=\{T\in S_{j-1}:t_j=q_j(T)\},\qquad 1\le j\le l,
\]
where $q_j(T)$ is the folded next query. Indeed, on $S_{j-1}$ the two inputs have given the same answers at the first $j-1$ prescribed points. Stopping would violate the error bound. By induction the original queries and the common answers depend continuously on $T$ on this set. Thus $q_j$ is continuous on $S_{j-1}$ and $S_j$ is closed.

Extend $q_j$ to a continuous map $\widetilde q_j:S_0\to[0,1/2]$ by Tietze's theorem. A Brouwer fixed point of $(\widetilde q_1,\ldots,\widetilde q_j,0,\ldots,0)$ belongs to $S_j$. In fact, starting with $T\in S_0$, membership in $S_{i-1}$ gives $t_i=\widetilde q_i(T)=q_i(T)$, hence $T\in S_i$ for $i\le j$. Thus $S_l$ is nonempty and the two full histories coincide there, a contradiction.

\newpage
\emph{Arbitrary rules.}
Take $l=r$ and fix a baseline of $r-1$ distinct parameters $a_i>2$.
Compare it with $r-1$ nearby parameters $y_i$ and one more $u\in(0,1)$
of multiplicity $b=1$ or $2$, so
$D_k=\sum_{i<r}(y_i^k-a_i^k)+bu^k$.
At $h=0$ solve $D_k=0$ for $2\le k\le r$ near $y_i=a_i$ by the Vandermonde Jacobian. Then
\[
 D_{r+1}=(-1)^{r-1}\tfrac{r+1}2 b\Big(\prod_{i<r}a_i\Big)u^2+O(u^3).
\]
Indeed, let $Q(0)=0$ and $Q'(x)=(r+1)x\prod_{i<r}(x-a_i)$. The lower moment equations imply $y_i=a_i+O(u^2)$ and, since $Q^\prime(a_i)=0$,
\[
 D_{r+1}=\sum_{i<r}\big(Q(y_i)-Q(a_i)\big)+bQ(u)=bQ(u)+O(u^4).
\]
Inverting the analytic function $u\mapsto u\sqrt{|D_{r+1}/u^2|}$ at zero gives, for small $\tau$ of the indicated sign, distinct positive solutions
$u_b=(2|\tau|/((r+1)b\prod_{i<r}a_i))^{1/2}+O(|\tau|)$, including $r=1$ with the empty product. Both full Jacobians are nonsingular weighted Vandermonde matrices.

Fix $\tau$ first and then take a common $h>0$ small enough to preserve the gap between $u_1$ and $u_2$ throughout the knot cube. Run the rule on the baseline $\om^{(0)}$, padding any early stop to $r$ queries. At the resulting knots impose the same target in \eqref{eq:finiteprefix} on both alternatives $\om^{(1)},\om^{(2)}$. Newton interpolation gives
\[
 \begin{aligned}
 F_{\om^{(1)}}(t_j)&=F_{\om^{(2)}}(t_j)=F_{\om^{(0)}}(t_j) &&(1\le j<r),\\
 F_{\om^{(1)}}(t_r)&=F_{\om^{(2)}}(t_r).
 \end{aligned}
\]
The last equality holds because the target and knots are common to both alternatives. It also holds for a repeated knot or $t_r=0$. Agreement with the baseline through query $r-1$ forces the same next query or stop on both inputs. The last answers need only agree with each other. The extra row has mass and distance from the opposite support at least $c_\tau h$, giving a separation of at least $c_\tau^2h^2$.

Both constructions give bounds independent of the rule. Since exact responses are admissible at every noise level, fewer queries preclude uniform consistency even for rules depending on the noise bound.

\medskip
\noindent\emph{Open question.} What is the optimal worst-case error for three adaptive entropy queries on $\Omega_2$ as $\delta\downarrow0$ when the integer multiplicities are unknown? Theorem~\ref{th:sampling} gives uniform consistency without a rate.

\section*{Acknowledgements}
The author used ChatGPT (OpenAI) to assist with the derivation and verification of the integral scalar block identity, the uniform saddle-point estimates for separated rows, and the divided-difference construction for adaptive sampling lower bounds, as well as manuscript preparation. The author takes full responsibility for the final manuscript.

\clearpage
\renewcommand{\bibliofont}{\small}


\begin{thebibliography}{99}
\setlength{\itemsep}{1pt}
\raggedright
\bibitem{ABDR} J. Acevedo, G. Blekherman, S. Debus and C. Riener, The wonderful geometry of the Vandermonde map, \emph{Found. Comput. Math.} \textbf{26} (2026), \href{https://doi.org/10.1007/s10208-025-09718-6}{2005--2051}.
\bibitem{ABW} K. Akin, D. A. Buchsbaum and J. Weyman, Schur functors and Schur complexes, \emph{Adv. Math.} \textbf{44} (1982), 207--278.
\bibitem{Baker} T. H. Baker, \emph{Symmetric Functions and Infinite-Dimensional Algebras}, Ph.D. thesis, University of Tasmania, Hobart (1994).
\bibitem{BGH} S. Belinschi, A. Guionnet and J. Huang, Large deviation principles via spherical integrals, \emph{Probab. Math. Phys.} \textbf{3} (2022), 543--625.
\bibitem{BJMMR} R. Bhattacharjee, R. Jayaram, C. Musco, C. Musco and A. Ray, Improved spectral density estimation via explicit and implicit deflation, in \emph{Proc. 2025 ACM--SIAM Symposium on Discrete Algorithms} (SIAM, Philadelphia, 2025), \href{https://doi.org/10.1137/1.9781611978322.88}{2693--2754}.
\bibitem{BOdiff} A. Borodin and G. Olshanski, Infinite-dimensional diffusions as limits of random walks on partitions, \emph{Probab. Theory Related Fields} \textbf{144} (2009), 281--318.
\bibitem{BO} A. Borodin and G. Olshanski, \emph{Representations of the Infinite Symmetric Group} (Cambridge University Press, Cambridge, 2017).
\bibitem{Brenti} F. Brenti, A class of $q$-symmetric functions arising from plethysm, \emph{J. Combin. Theory Ser. A} \textbf{91} (2000), \href{https://doi.org/10.1006/jcta.2000.3092}{137--170}.
\bibitem{Chapuy} G. Chapuy, The asymptotic number of $12\ldots d$-avoiding words with $r$ occurrences of each letter $1,2,\ldots,n$, preprint (2014), \href{https://arxiv.org/abs/1412.6070}{arXiv:1412.6070}.
\bibitem{deBoor} C. de Boor, Divided differences, \emph{Surv. Approx. Theory} \textbf{1} (2005), \href{https://arxiv.org/abs/math/0502036}{46--69}.
\bibitem{DEP} C. De Concini, D. Eisenbud and C. Procesi, Young diagrams and determinantal varieties, \emph{Invent. Math.} \textbf{56} (1980), \href{https://doi.org/10.1007/BF01392548}{129--165}.
\bibitem{DKS} I. Diakonikolas, D. M. Kane and A. Stewart, Properly learning Poisson binomial distributions in almost polynomial time, \emph{Proc. Mach. Learn. Res.} \textbf{49} (2016), \href{https://proceedings.mlr.press/v49/diakonikolas16b.html}{850--878}.
\bibitem{Ducey} J. E. Ducey, L. Engelthaler, J. Gathje, B. Jones, I. Pfaff and J. Plute, Integer diagonal forms for subset intersection relations, \emph{Algebr. Comb.} \textbf{8} (2025), 29--57.
\bibitem{FL} Z. Fan and J. Li, Efficient algorithms for sparse moment problems without separation, \emph{Proc. Mach. Learn. Res.} \textbf{195} (2023), \href{https://proceedings.mlr.press/v195/fan23b.html}{3510--3565}.
\bibitem{FJK} B. Fauser, P. D. Jarvis and R. C. King, Plethysms, replicated Schur functions and series, with applications to vertex operators, \emph{J. Phys. A Math. Theor.} \textbf{43} (2010), 405202.
\bibitem{Gates} A. J. Gates, Finite-resolution information from collision statistics, \emph{Entropy} \textbf{28} (2026), \href{https://doi.org/10.3390/e28080882}{882}.
\bibitem{GK} R. Gohm and C. K\"ostler, Noncommutative independence from characters of the infinite symmetric group $\mathbb S_\infty$, preprint (2010), \href{https://arxiv.org/abs/1005.5726}{arXiv:1005.5726}.
\bibitem{GM} L. A. Gonz\'alez-Serrano and E. A. Maximenko, Bialternant formula for Schur polynomials with repeating variables, \emph{Linear Multilinear Algebra} \textbf{73} (2025), 2613--2647.
\bibitem{GP} V. Gorin and G. Panova, Asymptotics of symmetric polynomials with applications to statistical mechanics and representation theory, \emph{Ann. Probab.} \textbf{43} (2015), \href{https://doi.org/10.1214/14-AOP955}{3052--3132}.
\bibitem{GH} A. Guionnet and J. Huang, Asymptotics of symmetric polynomials: a dynamical point of view, \emph{Commun. Math. Phys.} \textbf{407} (2026), \href{https://doi.org/10.1007/s00220-026-05639-9}{article 135}.
\bibitem{Gut} C. Gutschwager, Generalised stretched Littlewood--Richardson coefficients, \emph{J. Combin. Theory Ser. A} \textbf{118} (2011), 1829--1842.
\bibitem{HR} C. R. Hobby and J. R. Rice, A moment problem in $L_1$ approximation, \emph{Proc. Amer. Math. Soc.} \textbf{16} (1965), 665--670.
\bibitem{HK} A. J. Hoffman and J. B. Kruskal, Integral boundary points of convex polyhedra, in \emph{Linear Inequalities and Related Systems}, H. W. Kuhn and A. W. Tucker, eds., Ann. of Math. Stud. \textbf{38} (Princeton University Press, Princeton, NJ, 1956), 223--246.
\bibitem{Jin} Y. Jin, C. Musco, A. Sidford and A. V. Singh, Moments, random walks, and limits for spectrum approximation, \emph{Proc. Mach. Learn. Res.} \textbf{195} (2023), \href{https://proceedings.mlr.press/v195/jin23a.html}{5373--5394}.
\bibitem{KS} S. Karlin and W. J. Studden, \emph{Tchebycheff Systems: With Applications in Analysis and Statistics} (Interscience, New York, 1966).
\bibitem{KOO} S. Kerov, A. Okounkov and G. Olshanski, The boundary of the Young graph with Jack edge multiplicities, \emph{Int. Math. Res. Not.} \textbf{1998} (1998), no.~4, \href{https://doi.org/10.1155/S1073792898000154}{173--199}.
\bibitem{KV} W. Kong and G. Valiant, Spectrum estimation from samples, \emph{Ann. Statist.} \textbf{45} (2017), 2218--2247.
\bibitem{KNPU} D. Krieg, E. Novak, L. Plaskota and M. Ullrich, Noisy nonlinear information and entropy numbers, \emph{J. Fourier Anal. Appl.} \textbf{32} (2026), \href{https://doi.org/10.1007/s00041-026-10249-z}{article 36}.
\bibitem{KNU} D. Krieg, E. Novak and M. Ullrich, On the power of adaption and randomization, \emph{Forum Math. Sigma} \textbf{13} (2025), \href{https://doi.org/10.1017/fms.2025.10101}{e152}, 23 pp.
\bibitem{KNUvec} D. Krieg, E. Novak and M. Ullrich, How many continuous measurements are needed to learn a vector? \emph{Proc. Amer. Math. Soc.} \textbf{155} (2027), \href{https://doi.org/10.1090/proc/17901}{673--684}. Published online in 2026.
\bibitem{LZ} J. Leake and Z. Zhang, Bounding and approximating Kostka numbers, preprint (2026), \href{https://arxiv.org/abs/2611.14322}{arXiv:2611.14322}.
\bibitem{Mac} I. G. Macdonald, \emph{Symmetric Functions and Hall Polynomials}, 2nd ed. (Oxford University Press, Oxford, 1995).
\bibitem{MN} P.-L. M\'eliot and A. Nikeghbali, Asymptotics of the major index of a random standard tableau, preprint (2022), \href{https://arxiv.org/abs/2210.13022}{arXiv:2210.13022}.
\bibitem{MSW} H. Mel\'anov\'a, B. Sturmfels and R. Winter, Recovery from power sums, \emph{Exp. Math.} \textbf{33} (2024), \href{https://doi.org/10.1080/10586458.2022.2061650}{225--234}.
\bibitem{MMRS} C. Musco, C. Musco, L. Rosenblatt and A. V. Singh, Sharper bounds for Chebyshev moment matching, with applications, \emph{Proc. Mach. Learn. Res.} \textbf{291} (2025), \href{https://proceedings.mlr.press/v291/musco25a.html}{4309--4358}.
\bibitem{Murota} K. Murota, Finding optimal minors of valuated bimatroids, \emph{Appl. Math. Lett.} \textbf{8} (1995), no.~4, \href{https://doi.org/10.1016/0893-9659(95)00043-P}{37--41}.
\bibitem{Oko} A. Okounkov, On representations of the infinite symmetric group, \emph{J. Math. Sci. (N.Y.)} \textbf{96} (1999), \href{https://arxiv.org/abs/math/9803037}{3550--3589}.
\bibitem{PT} C. Panraksa and A. Tangboonduangjit, Chebyshev fibers at the five rational cosine values: uniform factorization and arithmetic consequences, \emph{RAIRO Theor. Inform. Appl.} \textbf{60} (2026), \href{https://doi.org/10.1051/ita/2026041}{article 41}.
\bibitem{RW} P. Rigollet and J. Weed, Uncoupled isotonic regression via minimum Wasserstein deconvolution, \emph{Inf. Inference} \textbf{8} (2019), \href{https://doi.org/10.1093/imaiai/iaz006}{691--717}. Numbering follows \href{https://arxiv.org/abs/1806.10648}{arXiv:1806.10648}.
\bibitem{RS} J. Ross and H. S\"u\ss, Diagonalizations of denormalized volume polynomials, preprint (2025), \href{https://arxiv.org/abs/2502.13305}{arXiv:2502.13305}.
\bibitem{Schwarz} J. H. Schwarz, The generalized Stieltjes transform and its inverse, \emph{J. Math. Phys.} \textbf{46} (2005), \href{https://doi.org/10.1063/1.1825077}{013501}.
\bibitem{Shesh} K. Sheshadri, Coefficient-space computation and arithmetic tensor complexity: deterministic algorithms, integral descent, and smoothability, preprint (2026), \href{https://arxiv.org/abs/2612.00999}{arXiv:2612.00999}.
\bibitem{Sokal} A. D. Sokal, Real-variables characterization of generalized Stieltjes functions, \emph{Expo. Math.} \textbf{28} (2010), 179--185.
\bibitem{Sontag} E. D. Sontag, For differential equations with $r$ parameters, $2r+1$ experiments are enough for identification, \emph{J. Nonlinear Sci.} \textbf{12} (2002), 553--583.
\bibitem{Stanley} R. P. Stanley, The Smith normal form of a specialized Jacobi--Trudi matrix, \emph{Eur. J. Combin.} \textbf{62} (2017), 178--182.
\bibitem{Tange} R. H. Tange, A bideterminant basis for a reductive monoid, \emph{J. Pure Appl. Algebra} \textbf{216} (2012), \href{https://doi.org/10.1016/j.jpaa.2011.10.029}{1207--1221}.
\bibitem{TZ} T. Tate and S. Zelditch, Lattice path combinatorics and asymptotics of multiplicities of weights in tensor powers, \emph{J. Funct. Anal.} \textbf{217} (2004), 402--447.
\bibitem{Thoma} E. Thoma, Die unzerlegbaren, positiv-definiten Klassenfunktionen der abz\"ahlbar unendlichen, symmetrischen Gruppe, \emph{Math. Z.} \textbf{85} (1964), 40--61.
\bibitem{Ullrich} M. Ullrich, A Borsuk--Ulam theorem for adaptive continuous measurements, preprint (2026), \href{https://arxiv.org/abs/2610.33781}{arXiv:2610.33781}.
\bibitem{Vallender} S. S. Vallender, Calculation of the Wasserstein distance between probability distributions on the line, \emph{Theory Probab. Appl.} \textbf{18} (1974), \href{https://doi.org/10.1137/1118101}{784--786}.
\bibitem{VK} A. M. Vershik and S. V. Kerov, Asymptotic theory of characters of the symmetric group, \emph{Funct. Anal. Appl.} \textbf{15} (1981), \href{https://doi.org/10.1007/BF01106153}{246--255}.
\bibitem{VO} A. M. Vershik and A. Yu. Okounkov, A new approach to the representation theory of the symmetric groups. II, \emph{J. Math. Sci. (N.Y.)} \textbf{131} (2005), 5471--5494.
\bibitem{WY} Y. Wu and P. Yang, Optimal estimation of Gaussian mixtures via denoised method of moments, \emph{Ann. Statist.} \textbf{48} (2020), \href{https://doi.org/10.1214/19-AOS1873}{1981--2007}. Numbering follows \href{https://arxiv.org/abs/1807.07237}{arXiv:1807.07237}.
\bibitem{WYS} Y. Wu and P. Yang, Polynomial methods in statistical inference: theory and practice, \emph{Found. Trends Commun. Inf. Theory} \textbf{17} (2020), no.~4, \href{https://doi.org/10.1561/0100000095}{402--586}. Numbering follows \href{https://arxiv.org/abs/2104.07317}{arXiv:2104.07317} (2021).
\end{thebibliography}
\end{document}